\documentclass[11pt,reqno,oneside]{amsart}
\usepackage[a4paper,textwidth=16.9cm,textheight=24.9cm,centering,headsep=16pt,headheight=14pt]{geometry}
\usepackage{amssymb,mathtools,microtype,booktabs,needspace,tikz,graphicx}
\ifdefined\UseProjectBibliography
\usepackage[backend=biber,style=alphabetic,sorting=anyt,
  maxbibnames=99,maxalphanames=4,giveninits=true,isbn=false,url=false,doi=false]{biblatex}
\newbibmacro{linktitle}[1]{\iffieldundef{doi}
    {\iffieldundef{eprint}
      {\iffieldundef{url}{#1}{\href{\thefield{url}}{#1}}}
      {\href{https://arxiv.org/abs/\thefield{eprint}}{#1}}}
    {\href{https://doi.org/\thefield{doi}}{#1}}}
\DeclareFieldFormat*{title}{\usebibmacro{linktitle}{\mkbibemph{#1}}}
\DeclareFieldFormat[article]{volume}{\mkbibbold{#1}}
\DeclareFieldFormat{pages}{#1}
\AtEveryBibitem{\ifentrytype{article}{\clearfield{number}}{}}
\renewbibmacro{in:}{\ifentrytype{article}{}{\printtext{\bibstring{in}\intitlepunct}}}
\appto{\bibsetup}{\emergencystretch=1em\interlinepenalty=10000}
\fi
\usepackage[pdfencoding=auto,bookmarksnumbered=true,bookmarksopen=true,bookmarksopenlevel=1,
 pdfstartview=FitH,pdfpagemode=UseNone,colorlinks=true]{hyperref}
\usetikzlibrary{calc,arrows.meta,angles,quotes,patterns,positioning,intersections,decorations.pathreplacing,decorations.markings,backgrounds}
\definecolor{navy}{HTML}{183959}
\definecolor{linkblue}{HTML}{135776}
\definecolor{sea}{HTML}{006D68}
\definecolor{rust}{HTML}{A34623}
\hypersetup{linkcolor=linkblue,urlcolor=linkblue,citecolor=linkblue,
 pdfauthor={Sergio Conti and Francesco Maggi},
 pdftitle={Sharp energy estimates for the elastic confinement problem},
 pdfsubject={The logarithmic energy law}}
\colorlet{sitecolor}{sea}
\colorlet{dualcolor}{rust}
\colorlet{gridcolor}{navy}

\newcommand{\sym}{\operatorname{sym}}
\newcommand{\skw}{\operatorname{skew}}
\newcommand{\sgn}{\operatorname{sgn}}

\newcommand{\para}[1]{\par\smallskip\noindent\emph{#1}\enspace\ignorespaces}
\numberwithin{equation}{section}
\numberwithin{figure}{section}

\newtheorem{theorem}{Theorem}[section]
\newtheorem{lemma}[theorem]{Lemma}

\newtheorem{corollary}[theorem]{Corollary}
\theoremstyle{definition}

\newcommand{\R}{\mathbb{R}}

\newcommand{\Z}{\mathbb{Z}}

\newcommand{\B}{\mathcal B}

\newcommand{\E}{\mathcal{E}}

\newcommand{\K}{\mathcal{K}}

\newcommand{\Sc}{\mathcal S}

\newcommand{\p}{\mathbf{p}}
\newcommand{\pp}{\mathbf{p}}

\renewcommand{\S}{\Sigma}

\renewcommand{\a}{\alpha}

\renewcommand{\k}{\kappa}

\newcommand{\s}{\sigma}

\renewcommand{\t}{\mathbf{\theta}}

\newcommand{\ov}{\overline}

\newcommand\restr[2]{{
  \left.\kern-\nulldelimiterspace 
  #1 
  \right|_{#2} 
  }}

\newcommand{\pa}{\partial}

\newcommand{\ee}{\mathrm{e}}

\newcommand{\Lip}{{\rm Lip}}

\newcommand{\dist}{{\rm dist}}

\newcommand{\mmin}{\mathfrak{m}}

\allowdisplaybreaks[1]
\hypersetup{bookmarksdepth=3}
\makeatletter
\def\ps@reading{\let\@oddfoot\@empty\let\@evenfoot\@empty
\def\@oddhead{\normalfont\footnotesize\color{navy}\vbox{\hbox to\textwidth{%
\textsc{S. Conti and F. Maggi}\hfil\textsc{Elastic confinement problem}\hfil\hbox to 60pt{\hfil\thepage}}\vskip3pt\hrule height.35pt}}
\let\@evenhead\@oddhead}
\def\@settitle{\begin{center}\color{navy}\large\bfseries\baselineskip=19pt
\@title\end{center}}
\newcommand{\topicbreak}{\space}
\newcommand{\headingref}[1]{\ref*{#1}}
\def\section{\@startsection{section}{1}\z@{11pt plus 3pt minus 2pt}{8pt plus 2pt}{\normalfont\centering\large\bfseries\color{navy}\let\headingref\ref\let\topicbreak\\}}
\makeatother
\begin{document}
\begingroup\setbox0=\hbox{$x$}\endgroup

\title[Elastic confinement problem]{Sharp energy estimates for the elastic confinement problem}
\author[S. Conti and F. Maggi]{Sergio Conti and Francesco Maggi}
\address[S. Conti]{Institut f\"ur Angewandte Mathematik, Universit\"at Bonn, 53115 Bonn, Germany}
\address[F. Maggi]{Department of Mathematics, The University of Texas at Austin, 2515 Speedway, Stop C1200, Austin TX 78712-1202, United States of America}
\date{31 December 2026}
\begin{abstract}
We construct smooth embedded disks of radius $r_0$ and thickness $2h$ confined in a ball of radius
$\eta r_0$, for every $0<\eta<1$ and all sufficiently small $h/r_0$,
with stretching at most $C(\eta)h^2$ and bending at most $C(\eta)\log(r_0/h)$.
Hence the energy per unit thickness is at most of order $h^2\log(r_0/h)$,
which disproves our conjecture of 2008 that it is of order $h^{5/3}$ for small $\eta$.
Together with the lower bound of Conti and Dondl this gives the optimal energy scaling in the two-
and three-dimensional confinement problems. 
The construction rests on a solution of the von K\'arm\'an membrane equation with prescribed mean
compression, periodic height and distributional Hessian in weak $L^2$.  The interactions with large language models that led to this construction are described
in the introduction.
\end{abstract}
\maketitle
\thispagestyle{plain}
\section{Introduction}

\subsection{The energy of confinement}
We determine the scaling of the minimum energy per unit thickness needed to confine an elastic disk
of radius $r_0$ and thickness $2h$ in a ball of radius $\eta r_0$.
In the classical picture of crumpling, the energy concentrates along stretching ridges joining pairs
of vertices~\cite{LobkovskyEtAl1995,CerdaChaiebMeloMahadevan1999,DiDonnaWittenVenkataramaniKramer2002}.
At a fixed folding angle, a ridge of length $\ell$ carries an energy of order
$\ell^{1/3}h^{5/3}$~\cite{WittenLi1993,Lobkovsky1996,Kramer1997,LobkovskyWitten1997,DiDonnaWitten2001,DiDonna2002}.
For boundary data forcing a single fold, Venkataramani~\cite{Venkataramani2003,Venkataramani2004}
proved this scaling in the F\"oppl--von K\'arm\'an theory and we proved it in nonlinear
elasticity~\cite[Section~6]{ContiMaggi2008}.
Taking the typical ridge length to be comparable to $\eta r_0$,
Kramer and Witten~\cite{KramerWitten1997} predicted an energy of order $r_0^{1/3}h^{5/3}$ for the
whole sheet at fixed $\eta$.
Venkataramani~\cite[Section~7]{Venkataramani2003} asked whether this cost is unavoidable under confinement alone.
In~\cite[Section~1.4]{ContiMaggi2008} we proved the upper bound for free disks and conjectured the
matching lower bound for sufficiently small $\eta$.
Here we disprove this conjecture.
Together with the lower bound of Conti and Dondl~\cite{ContiDondl2026confined},
our construction shows that for every fixed $\eta\in(0,1)$ the minimum energy is of order
$h^2\log(r_0/h)$ as $h/r_0\to0$, even for embedded disks with room for their thickness.

Let $D_s\subset\R^2$ and $B_s\subset\R^3$ denote the open balls of radius $s>0$ centered at the origin.
We set $D=D_{r_0}$, $0<h<r_0$, and, for $u\in W^{2,2}(D;\R^3)$, let
\begin{equation}\label{energy}
 \E_h(u)=\Sc(u)+h^2\B(u),\qquad
 \Sc(u)=\int_D |s[u]|^2,\qquad \B(u)=\int_D|\nabla^2u|^2,
\end{equation}
where $s[u]=g[u]-\mathrm{Id}_2$ and $g[u]=(\nabla u)^\top\nabla u$.
We call $\Sc$ the stretching and $\B$ the bending.
A smooth embedding $u$ of a neighborhood of $\ov D$ into $\R^3$ is a \emph{physical disk of thickness $2h$} if
\begin{equation}\label{physical}
 2h\big|\nu[u](x)\cdot(u(y)-u(x))\big|\le |u(y)-u(x)|^2
 \qquad\forall x,y\in\ov D,\qquad
 \nu[u]=\frac{\pa_1u\times\pa_2u}{|\pa_1u\times\pa_2u|}.
\end{equation}
Equivalently, the two open tangent balls of radius $h$ at each $u(x)$ do not intersect $\S_u=u(\ov D)$.

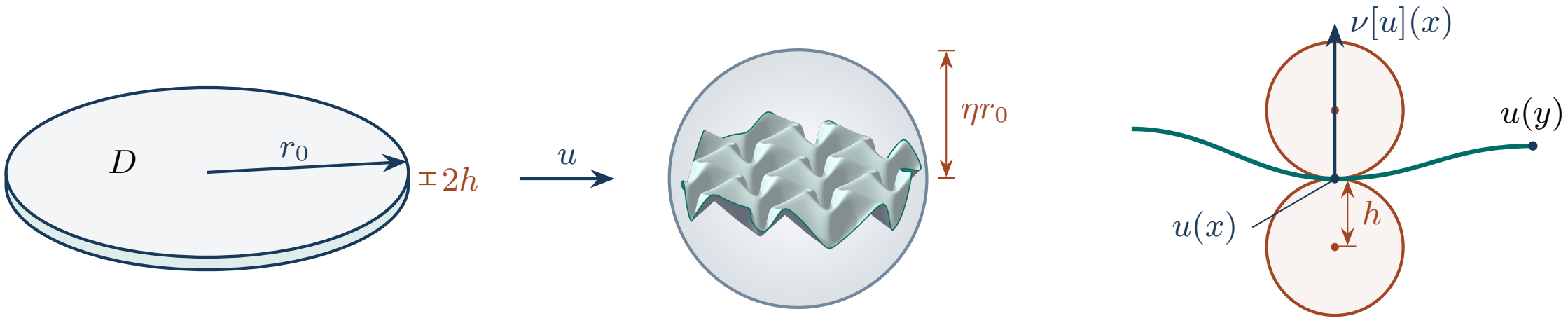
\begin{figure}[!ht]
\centering
\begin{tikzpicture}[x=1cm,y=1cm,font=\footnotesize,>=Stealth,thick,line join=round]
\begin{scope}[xshift=-5.2cm]
\def\diskh{.06}
\fill[sea!13] (-1.9,\diskh) arc(180:360:1.9 and .80)--(1.9,-\diskh) arc(360:180:1.9 and .80)--cycle;
\draw[navy] (-1.9,\diskh)--(-1.9,-\diskh) arc(180:360:1.9 and .80)--(1.9,\diskh);
\draw[navy,fill=navy!5] (0,\diskh) ellipse(1.9 and .80);
\draw[navy,->] (0,\diskh)--(1.885,{\diskh+.1}) node[pos=.44,above,inner sep=1.5pt] {$r_0$};
\draw[rust,thin,|-|] (2.08,-\diskh)--(2.08,\diskh) node[midway,right] {$2h$};
\node at (-.8,{\diskh+.1}) {$D$};
\end{scope}
\draw[->,navy] (-2.25,0)--(-1.35,0) node[midway,above] {$u$};
\begin{scope}[xshift=.38cm]
\shade[inner color=white,outer color=navy!16] (0,0) circle(1.216);
\node[inner sep=0] at (0,0) {\includegraphics[width=2.432cm]{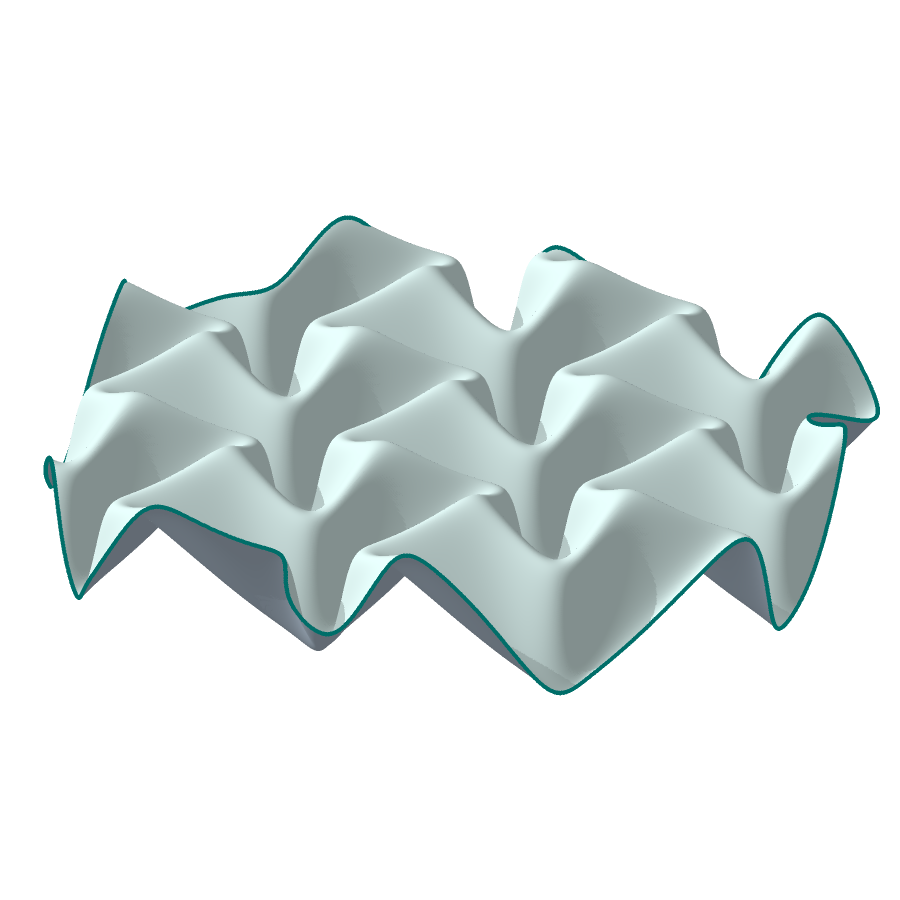}};
\draw[navy!60] (0,0) circle(1.216);
\draw[rust,thin,|<->|] (1.4,0)--(1.4,1.216) node[midway,right] {$\eta r_0$};
\end{scope}
\begin{scope}[xshift=5.45cm]
\foreach \s in {1,-1}{
\draw[rust,fill=rust!6] (0,{\s*.645}) circle(.645);
\fill[rust] (0,{\s*.645}) circle(1.1pt);
}
\draw[navy,->] (0,0)--(0,1.47) node[right] {$\nu[u](x)$};
\draw[rust,thin,|<->|] (.12,-.645)--(.12,0) node[midway,right] {$h$};
\draw[sea,very thick] (-1.92,.47) .. controls (-1.14,.47) and (-.78,0) .. (0,0) .. controls (.81,0) and (1.03,.31) .. (1.87,.31);
\fill[navy] (0,0) circle(1.25pt) (1.87,.31) circle(1.25pt);
\draw[navy,thin] (-.015,-.015)--(-.78,-.46) node[left] {$u(x)$};
\node[above] at (1.87,.31) {$u(y)$};
\end{scope}
\end{tikzpicture}
\caption{The reference disk, a confined sheet (here $\eta=0.64$) and a section of the sheet with the
two balls in~\eqref{physical}.}\label{fig:disk}
\end{figure}

Denote by $\mmin^{\rm free}_{r_0,\eta}(h)$ and $\mmin^{\rm phys}_{r_0,\eta}(h)$ the infima
of~\eqref{energy} over all $W^{2,2}$ maps (with their continuous representatives) and over all
physical disks of thickness $2h$, respectively, with $\S_u\subset B_{\eta r_0}$.
No boundary values are prescribed.

\Needspace{14\baselineskip}
\begin{theorem}[Confinement of elastic disks]\label{main}
For every $0<\eta<1$ there are $c(\eta),C(\eta)>0$ and $c_0(\eta)\in(0,1)$ such that, if $0<h<c_0(\eta)r_0$, then
\begin{equation}\label{law}
 c(\eta)h^2\log\frac{r_0}{h}
 \le \mmin^{\rm free}_{r_0,\eta}(h)
 \le \mmin^{\rm phys}_{r_0,\eta}(h)
 \le C(\eta)h^2\log\frac{r_0}{h}.
\end{equation}
More precisely, there is a physical disk $u_h$ of thickness $2h$ with
\[
 \S_{u_h}\subset B_{\eta r_0},\qquad
 \Sc(u_h)\le C(\eta)h^2,\qquad
 \B(u_h)\le C(\eta)\log\frac{r_0}{h}.
\]
For $0<h<\eta r_0$ a smooth competitor gives, with $C$ absolute,
\begin{equation}\label{free}
 \mmin^{\rm free}_{r_0,\eta}(h)\le C\,\frac{h^2}{\eta^2}
 \left(1+\log\frac{\eta r_0}{h}\right).
\end{equation}
\end{theorem}

The lower bound is due to Conti and Dondl~\cite{ContiDondl2026confined}.
For $\eta>1/2$ one can obtain the free upper bound at fixed $\eta$ by smoothing a cone near its
tip~\cite[Lemma~2.6]{ContiDondl2026confined}.
Our construction works for arbitrarily small $\eta$ and gives embeddings of the whole three-dimensional body.
All the maps $u$ we construct are short, $(\nabla u)^\top\nabla u\le\mathrm{Id}_2$.
By scaling and restriction, the same bounds hold for every bounded open set $\Omega$ with
$D\subset\Omega\subset D_{R_0}$, with constants depending also on $R_0/r_0$.
In
particular, the conjecture of~\cite{ContiMaggi2008} fails for every bounded Lipschitz domain.

Theorem~\ref{main} concerns the limit $h/r_0\to0$.
For a ridge of length $\ell$ the quotient of the two laws, $(\ell/h)^{1/3}/\log(\ell/h)$,
is between $0.9$ and $1.5$ for $10\le\ell/h\le10^3$.
In this range, which contains for example ridges of length $1$\,cm in a sheet of thickness
$0.1$\,mm, the unknown constants are decisive.

\subsection{Three-dimensional elasticity}
For $\Omega_h=D\times(-h,h)$ consider the energy per unit thickness
\[
 \E_h^{\rm 3d}(\Psi)=\frac{1}{2h}\int_{\Omega_h}\dist^2(\nabla\Psi,SO(3)).
\]
\begin{theorem}[Confinement in three dimensions]\label{threed}
Let $0<\delta<1$ and $0<\eta<1$.
\begin{itemize}
\item[(i)] If $0<h<c(\delta)\eta r_0$, there is a smooth $\Psi:\ov\Omega_h\to B_{\eta r_0}$ such that
\[
 \dist(\nabla\Psi,SO(3))\le\delta\quad\text{on }\ov\Omega_h,\qquad
 \E_h^{\rm 3d}(\Psi)\le C(\delta)\,\frac{h^2}{\eta^2}\left(1+\log\frac{\eta r_0}{h}\right).
\]
\item[(ii)] If $0<h<c(\eta,\delta)r_0$, there is a smooth embedding $\Psi_h:\ov\Omega_h\to B_{\eta r_0}$ such that
\[
 \dist(\nabla\Psi_h,SO(3))\le\delta\quad\text{on }\ov\Omega_h,\qquad
 \E_h^{\rm 3d}(\Psi_h)\le C(\eta,\delta)\,h^2\log\frac{r_0}{h}.
\]
\end{itemize}
\end{theorem}
At fixed $\eta$ the order is again optimal~\cite[Theorem~2.2 and Remark~2.4]{ContiDondl2026confined}.
The upper bounds apply to every Borel density $W:\R^{3\times3}\to[0,\infty]$ with
$W\le C\dist^2(\cdot,SO(3))$ near $SO(3)$, by decreasing $\delta$ depending on $W$.

\subsection{Reduction to the von K\'arm\'an equation}\label{intro:vk}
Write $\mathrm{id}_2(x)=x$ for $x\in\R^2$.
For smooth $V:\R^2\to\R^2$ and $F:\R^2\to\R$ the maps $u_a=(\mathrm{id}_2-\tfrac12a^2V,aF)$,
with in-plane displacement $-\tfrac12a^2V$ and height $aF$, satisfy
\[
 \tfrac12s[u_a]=\tfrac12a^2\big(\nabla F\otimes\nabla F-\sym\nabla V\big)
           +\tfrac18a^4(\nabla V)^\top\nabla V.
\]
The von K\'arm\'an strain, the coefficient of $a^2$, vanishes if and only if
\begin{equation}\label{vk}
 \sym\nabla V=\nabla F\otimes\nabla F.
\end{equation}
In direction $e$ the shortening is $\tfrac12\pa_e(V\cdot e)=\tfrac12|\pa_e F|^2$, in units of $a^2$.
For a given height the system is linear in $V$.
For smooth $F$ its compatibility condition is $\det\nabla^2F=0$,
which rules out even the sum of two nontrivial smooth periodic waves in perpendicular directions.

\para{Canceling the fourth-order term.}
We displace the reference plane and the sheet by opposite amounts,
so that the quadratic terms in $\nabla V$ in the two metrics are the same.
More precisely, set
\begin{equation}\label{XY}
 X=\tfrac12(\mathrm{id}_2+V),\qquad Y=\big(\tfrac12(\mathrm{id}_2-V),F\big),\qquad U\circ X=Y,
\end{equation}
where $U$ is defined if $X$ is injective. Then
\begin{equation}\label{defect}
 (\nabla X)^\top[(\mathrm{Id}_2-g[U])\circ X]\nabla X
 =(\nabla X)^\top\nabla X-(\nabla Y)^\top\nabla Y
 =\sym\nabla V-\nabla F\otimes\nabla F=:S(F,V).
\end{equation}
Thus a Lipschitz solution gives an \emph{exact isometry almost everywhere}, with unrestricted slopes.
Here already $S(F,V)\ge0$ implies $\sym\nabla X\ge\mathrm{Id}_2/2$,
so that $X$ is bi-Lipschitz onto $\R^2$ (see Section~\ref{secred}).

This is a special case of the Cohn-Vossen transformation~\cite[Section~5]{CohnVossen1936},
see also~\cite{EoMCohnVossen}.
The difference of two isometric surfaces is an infinitesimal bending of their mean surface.
Here one of the two surfaces is flat, and the mean surface consists of the points $(q/2,F(q)/2)$
(Figure~\ref{fig:midpoint}).

\begingroup
\setlength{\intextsep}{6pt}
\setlength{\textfloatsep}{6pt}
\setlength{\abovecaptionskip}{3pt}
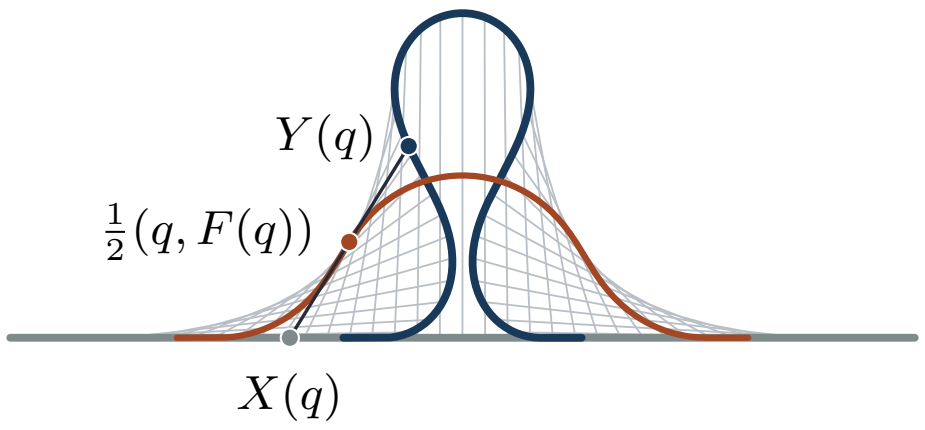
\begin{figure}[!ht]
\centering
\begin{tikzpicture}[font=\footnotesize]
\node[anchor=south west,inner sep=0] (I) at (0,0) {\includegraphics[width=6.2cm]{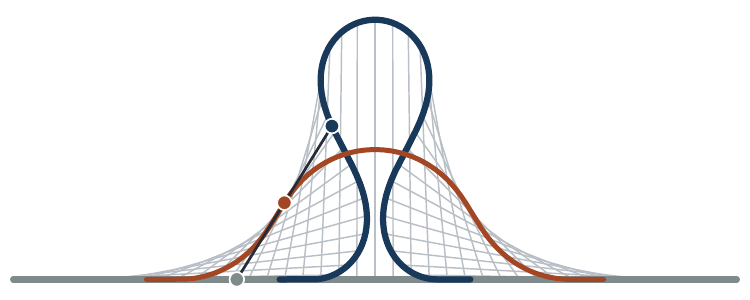}};
\begin{scope}[x={(I.south east)},y={(I.north west)}]
\node[below] at (.316,.03) {$X(q)$};
\node[left] at (.43,.60) {$Y(q)$};
\node[left] at (.365,.35) {$\tfrac12(q,F(q))$};
\end{scope}
\end{tikzpicture}
\caption{A section of a flat sheet (gray), an isometric image (dark blue) and the midpoints (red),
which are the points $(q/2,F(q)/2)$.
The slope of $F$ remains bounded even where the image is vertical or overhangs.}\label{fig:midpoint}
\end{figure}

\Needspace{9\baselineskip}
\begin{theorem}[Periodic compression]\label{fvk}
There are Lipschitz maps $F:\R^2\to\R$ and $V:\R^2\to\R^2$ satisfying~\eqref{vk} almost everywhere,
with $F$ and $V-\mathrm{id}_2$ both $\Z^2$-periodic.
The distributional Hessian $\nabla^2 F$ is a locally integrable function and
\begin{equation}\label{weakthm}
 \sup_{t>0}t^2\big|\{q\in(0,1)^2:|\nabla^2F(q)|>t\}\big|<\infty .
\end{equation}
\end{theorem}
In particular $\int_{(0,1)^2}\nabla F\otimes\nabla F=\mathrm{Id}_2$.
For any positive definite symmetric $M$, the pair $(F\circ M^{1/2},M^{1/2}(V\circ M^{1/2}))$ has
mean $M$ and periods $M^{-1/2}\Z^2$.

\begin{corollary}[Periodic isometry]\label{isometry}
There is a $\Z^2$-periodic Lipschitz map $U:\R^2\to\R^3$ with
$(\nabla U)^\top\nabla U=\mathrm{Id}_2$ almost everywhere, whose distributional Hessian $\nabla^2U$
is a locally integrable function and satisfies~\eqref{weakthm} with $U$ in place of $F$.
\end{corollary}
This follows from Theorem~\ref{fvk} by~\eqref{XY}, see Section~\ref{secred}.

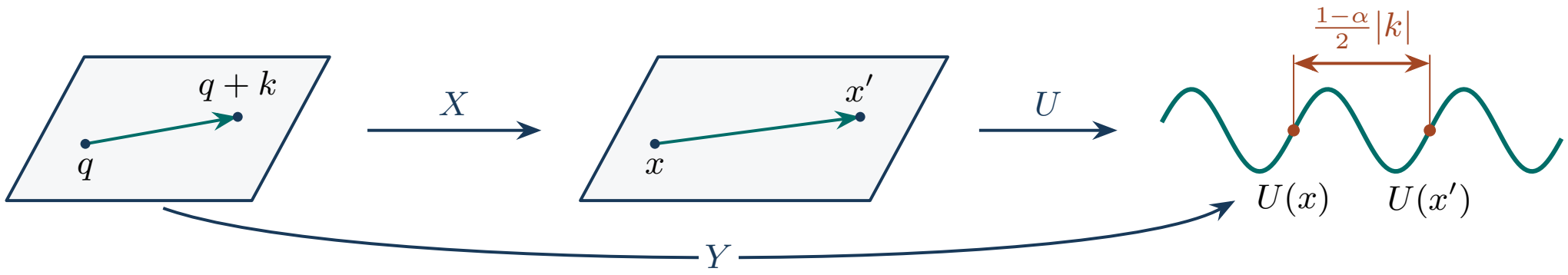
\begin{figure}[!ht]
\centering
\scalebox{.93}{\begin{tikzpicture}[>=Stealth,thick,font=\footnotesize,line join=round]
\begin{scope}[xshift=-5.7cm]
\draw[navy,fill=navy!4] (-1.45,-.65)--(.82,-.65)--(1.54,.68)--(-.73,.68)--cycle;
\draw[sea,->] (-.72,-.125)--(.69,.125);
\fill[navy] (-.72,-.125) circle(1.3pt) (.69,.125) circle(1.3pt);
\node[below] at (-.72,-.125) {$q$};\node[above] at (.69,.125) {$q+k$};
\end{scope}
\draw[navy,->] (-3.81,0)--(-2.2,0) node[midway,above] {$X$};
\draw[navy,fill=navy!4] (-1.84,-.65)--(.84,-.65)--(1.56,.68)--(-1.12,.68)--cycle;
\draw[sea,->] (-1.15,-.125)--(.75,.125);
\fill[navy] (-1.15,-.125) circle(1.3pt) (.75,.125) circle(1.3pt);
\node[below] at (-1.15,-.125) {$x$};\node[above] at (.75,.125) {$x'$};
\draw[navy,->] (1.85,0)--(3.13,0) node[midway,above] {$U$};
\begin{scope}[xshift=5.39cm]
\draw[sea,very thick,domain=-1.85:1.85,samples=140] plot (\x,{.38*sin(360*(\x+.63)/1.26)});
\foreach \x in {-.63,.63} {\fill[rust] (\x,0) circle(1.6pt);}
\draw[rust,thin] (-.63,.02)--(-.63,.7) (.63,.02)--(.63,.7);
\draw[<->,rust] (-.63,.62)--(.63,.62) node[midway,above] {$\frac{1-\alpha}{2}|k|$};
\node[below] at (-.63,-.34) {$U(x)$};\node[below] at (.63,-.34) {$U(x')$};
\end{scope}
\draw[navy,->] (-5.7,-.72) .. controls (-4,-1.33) and (3,-1.33) .. (4.22,-.65) node[pos=.5,fill=white,inner sep=1.5pt] {$Y$};
\end{tikzpicture}}
\caption{If $F,V-\alpha\,\mathrm{id}_2$ are periodic and $k$ is a period,
then $x'-x=(1+\alpha)k/2$ and $U(x')-U(x)=((1-\alpha)k/2,0)$.
The right panel shows a section for $0<\alpha<1$.}\label{fig:XY}
\end{figure}

If $F$ and $V-\alpha\,\mathrm{id}_2$ are periodic, the drift of the isometry is shown in Figure~\ref{fig:XY}.
For $\alpha=1$ the isometry is periodic and fits into any ball by rescaling.
For $\alpha<1$ its affine part is $x\mapsto((1-\alpha)x/(1+\alpha),0)$.
For physical disks we also need to separate points in the same period.
This follows from a convex constraint on $\mathrm{Id}_2-\nabla V$,
which survives both smoothing and averaging along segments (Section~\ref{secphys}).

\subsection{Related literature}\label{intro:lit}
The upper bound of order $h^{5/3}$ in~\cite{ContiMaggi2008} holds for every bounded sheet and every
ball, and maps with energy $o(h^\alpha)$ are uniformly dense in the short maps for every $\alpha<5/3$.
Vizzari~\cite{Vizzari2026} obtained the bound of order $h^{5/3}$ in the von K\'arm\'an setting,
leaving its optimality open.
For ridges between two disclinations see~\cite{GladbachOlbermann2024ridges}.
While we were completing this paper, Song~\cite{Song2026} independently made public the upper bound
$C_\varepsilon h^{2-\varepsilon}$, for every $\varepsilon>0$.

Energies of order $h^2\log(1/h)$ are typical of conical singularities.
For sheets with the boundary values of a cone see~\cite{BrandmanKohnNguyen2013,MuellerOlbermann2014,Olbermann2019,ContiDondl2026clamped},
for disclinations~\cite{Olbermann2017,KupfermanMaorPadillaGarza2026}.
Other constraints lead to other laws.
Compression prescribed on the whole boundary gives an energy of order~$h$
\cite{BenBelgacemContiDeSimoneMueller2000,BenBelgacemContiDeSimoneMueller2002}.
For wrinkles and folds under tension or gravity, or in the presence of a substrate or an obstacle,
see~\cite{KohnNguyen2013,BellaKohn2014,BellaKohn2017,Tobasco2018}.

Isometric immersions of planar domains with second derivatives in $L^2$ are developable.
The decisive step is due to Kirchheim~\cite{Kirchheim2001}, who treated solutions of
$\det\nabla^2f=0$ with $\nabla f\in W^{1,\infty}$.
Pakzad~\cite{Pakzad2004} extended the result to $W^{2,2}$ and to isometric immersions.
In particular, these cannot map a disk into a ball of smaller radius.
Corollary~\ref{isometry} shows that this rigidity is sharp.
It is lost completely if $L^2$ is replaced by weak $L^2$, since after rescaling the image of $U$ is
contained in an arbitrarily small ball.
A single cone is much more rigid.
It is developable away from its tip, and does not map a disk into a ball of less than half its radius.

The law in Theorem~\ref{main} is consistent with observations.
In simulations of confined sheets the size is at most a few thousand times the
thickness~\cite{KramerWitten1997,VliegenthartGompper2006,TallinenAstromTimonen2009},
and with suitable constants the results for elastic sheets in~\cite{TallinenAstromTimonen2009} are
compatible with both laws.
Experiments mostly measure the force as a function of the size of the crumpled
sheet~\cite{MatanWilliamsWittenNagel2002,BalankinSilvaMartinezHuerta2007,HabibiAddaBediaBonn2017,CrollTwohigElder2019},
or the acoustic emission~\cite{HouleSethna1996},
and we are not aware of precise estimates of the exponent of~$h$.
 Moreover, crumpled states depend on the way in which the sheet is compressed,
and need not be close to minimizers~\cite{Witten2007,TallinenAstromTimonen2008}.
For reviews in physics and engineering see~\cite{Wood2002,Witten2007,FokkerJanbazZadpoor2019}.

\subsection{Strategy of the proof}\label{intro:strategy}
We start from the flat sheet with the excess length to be absorbed, $(F,V)=(0,\mathrm{id}_2)$,
and modify it in four steps.

\emph{Fold.}
As in~\cite{ContiMaggi2008}, interpolation on a fine triangular mesh gives a solution of~\eqref{vk}
which is affine on each face, with sharp creases (Section~\ref{secmesh}).

\emph{Round.}
Take a crease of unit length, across which the slope jumps by one,
and round it by two cones of maximal width $\rho\ll1$ (Figure~\ref{figfold}).
On the center line the height rises and falls by order $\rho$.
By $\pa_1 V_1=(\pa_1 F)^2$ this requires a shortening of order $\rho^2$, which the flat faces do not allow.
In a ridge this conflict is resolved by stretching.

\emph{Insert strips.}
Instead, we divide each face into sectors, which move with their vertices,
and separate them by corrugated strips which store the excess length (Sections~\ref{secedge}
and~\ref{secmeet}).
Balancing the curvatures of strip and cone away from the tips prescribes the strip width $w$ and slope $\lambda$,
\begin{equation}\label{scaling}
 w\lambda^2\asymp\rho^2,\qquad\lambda/w\asymp1/\rho
 \qquad\Longrightarrow\qquad w\asymp\rho^{4/3},\quad\lambda\asymp\rho^{1/3}.
\end{equation}

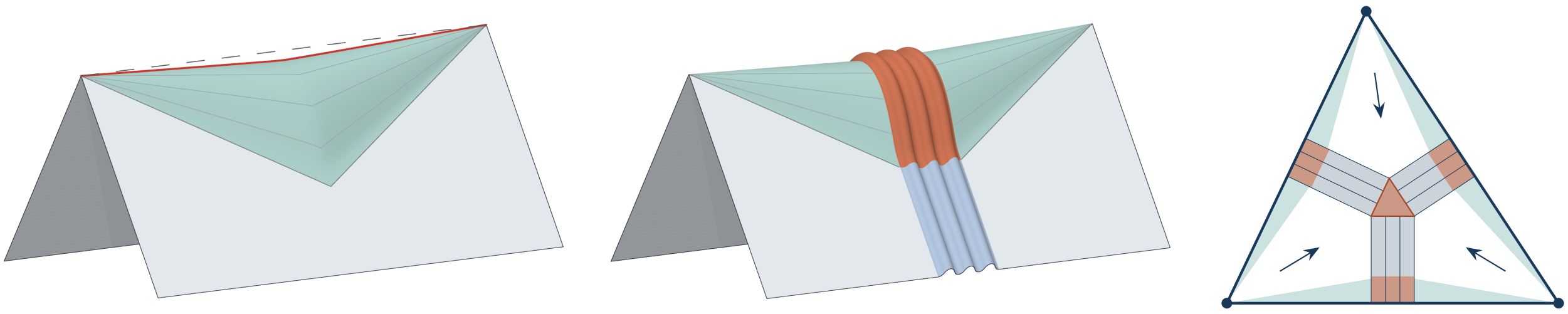
\begin{figure}[!ht]
\centering
\begin{tikzpicture}[font=\footnotesize,>=Stealth]
\node[inner sep=0] at (0,0) {\includegraphics[width=5.9cm]{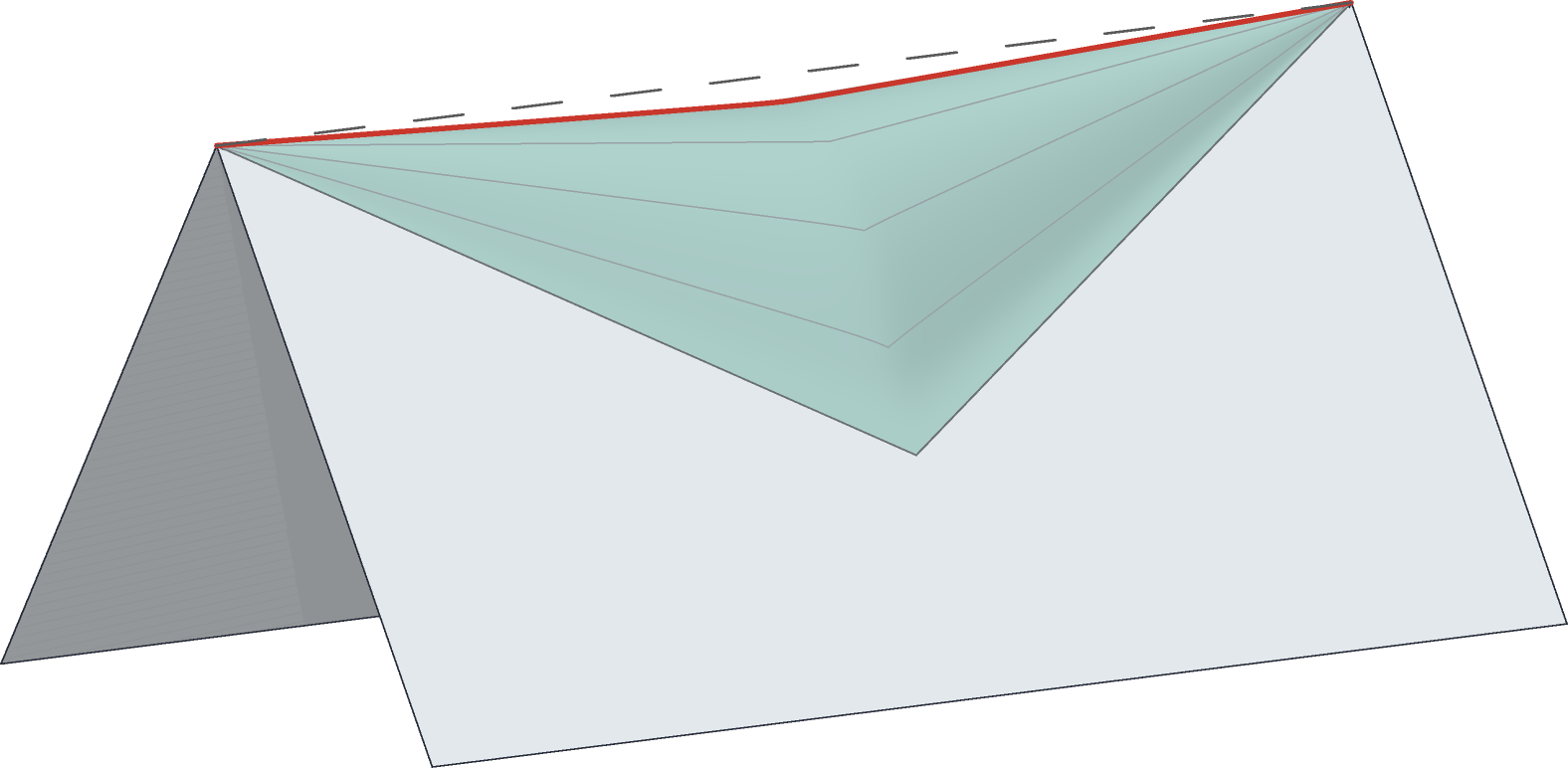}};
\node[inner sep=0] at (6.4,0) {\includegraphics[width=5.9cm]{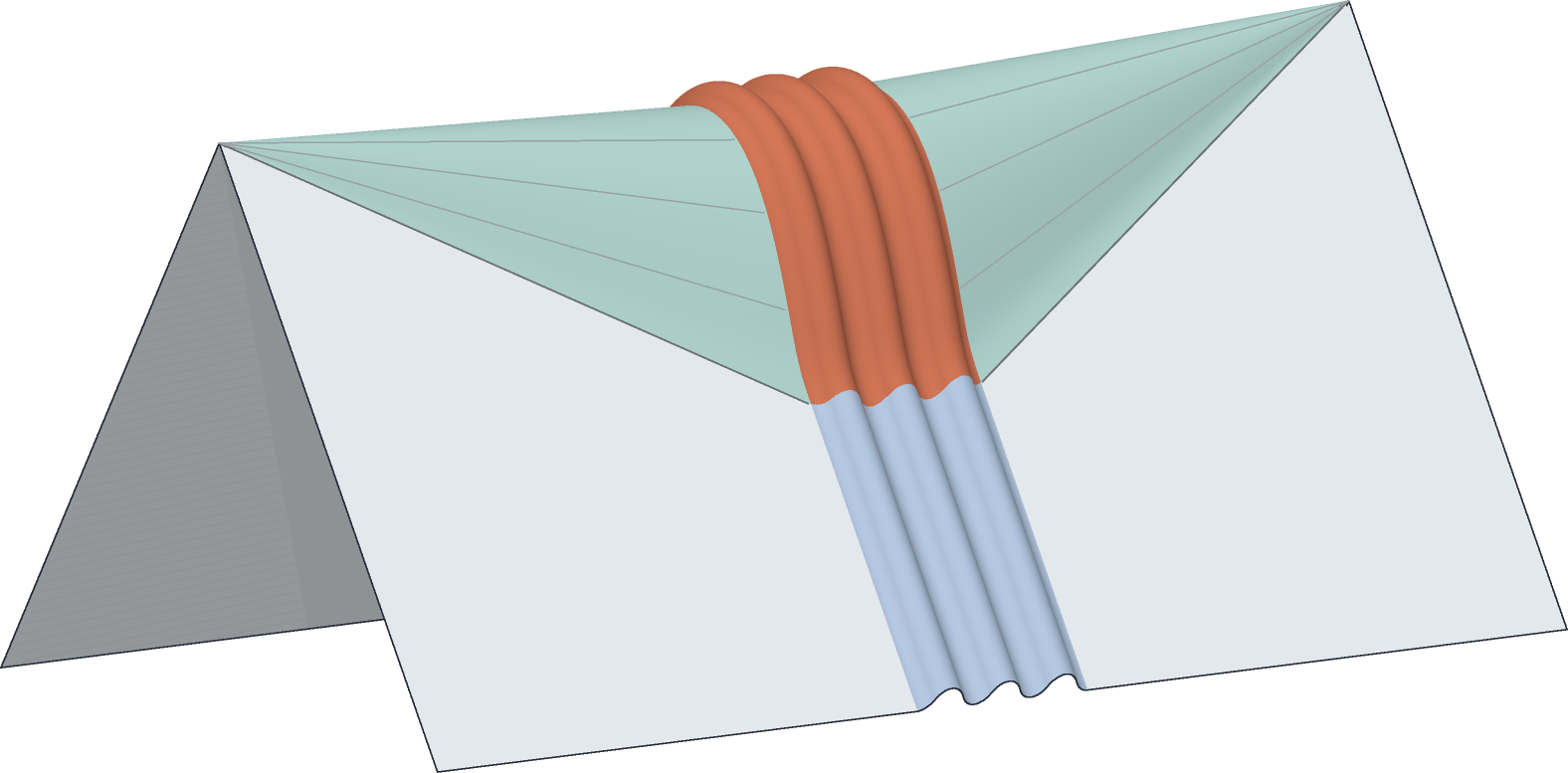}};
\begin{scope}[shift={(9.95,-1.5)},x=3.5cm,y=3.5cm]
\foreach \x/\y/\a/\s/\t in {0.5000/0.0000/0.00/0.5000/0.2624,
 0.7100/0.4400/123.39/0.5270/0.2188,
 0.2100/0.4400/-115.51/0.4875/0.2796}{
\begin{scope}[shift={(\x,\y)},rotate=\a]
\fill[sea!20] (-\s,0)--(\s,0)--(0,.085)--cycle;
\fill[navy!22] (-.13*\s,0) rectangle (.13*\s,\t);
\fill[rust!55] (-.13*\s,0) rectangle (.13*\s,.0795);
\foreach \u in {-.13,-.0433,.0433,.13} \draw[navy,very thin] (\u*\s,0)--(\u*\s,\t);
\end{scope}}
\filldraw[rust,fill=rust!55] (0.4350,0.2624)--(0.5650,0.2624)--(0.4896,0.3768)--cycle;
\draw[navy,thick] (0.0000,0.0000)--(1.0000,0.0000)--(0.4200,0.8800)--cycle;
\foreach \p in {{(0,0)},{(1,0)},{(0.42,0.88)}} \fill[navy] \p circle(1.6pt);
\draw[navy,->] (0.1600,0.0965)--(0.2799,0.1688);
\draw[navy,->] (0.8400,0.0965)--(0.7201,0.1688);
\draw[navy,->] (0.4456,0.6949)--(0.4648,0.5562);
\end{scope}
\end{tikzpicture}
\caption{Left, a crease rounded by two cones.
Its center line (red) is no longer straight, so the two tips have to come closer.
Center, a corrugated strip across the crease stores the excess length of the faces.
Both surfaces are plotted with the map $Y$ in~\eqref{XY}.
Right, a face in the simplest case.
Each of the three sectors moves with its vertex, and the strips separate the sectors.
Only the regions in red require another step.
Widths are exaggerated.}\label{figfold}
\end{figure}

\emph{Repeat.}
The equation now fails only where a strip crosses a crease, on an area of order $\rho w=\rho^{7/3}$,
and where three strips meet, on an area of order $w^2=\rho^{8/3}$.
There we choose a smooth pair with the same values and slopes at the boundary and defect close to
$\beta^2\mathrm{Id}_2$, where $\beta$ is positive inside and vanishes on the boundary (Section~\ref{seclemmas}).
So we can repeat the construction in each region separately,
with folds which become smaller and flatter toward its boundary.
The relevant quantity is the scale-invariant product of squared curvature and area.
With curvature at most $C/\rho$ this product is bounded in either case by $C\rho^{1/3}$.
For $\rho$ small the total decreases geometrically, and the sum gives~\eqref{weakthm} (Section~\ref{seciteration}).

This proves Theorem~\ref{fvk}.
For the upper bound in Theorem~\ref{main} at fixed $\eta$ we mollify $F$ and $V$ at a scale of order
$h/r_0$ and then use~\eqref{XY} (Section~\ref{secred}).
By~\eqref{weakthm} each dyadic range of $|\nabla^2F|$ contributes at most a constant to the bending,
and only the ranges up to order $r_0/h$ remain.
This gives the logarithm.
The stretching produced by the mollification is of order $h^2$.
For physical disks we use in the same way a pair with $\alpha<1$ (Section~\ref{secphys}).

\endgroup
\subsection{Use of artificial intelligence}
This paper presents some of the results we obtained in the course of a broader investigation of confinement problems in nonlinear elasticity conducted with the assistance of large
language models. The vast majority of this work was carried out through interactions with ChatGPT Astra 6.2 and 6.3
over a period of two months, involving an estimated 12.5 billion tokens across approximately 800 prompts. Part of it used Claude Opus 5.5 and 5.6.

Throughout this period, we directed the research, examined the mathematical arguments generated by the models, identified difficulties and formulated new questions and strategies for their resolution.

The proofs presented here were generated through repeated interactions with the models. The preparation of the manuscript involved the development and continuous refinement of a writing
protocol, together with several rounds of review of the machine-generated text, aimed at improving the clarity and rigor of the mathematical exposition.

\subsection{Formalization}
Theorems~\ref{main}, \ref{threed} and~\ref{fvk}, Corollary~\ref{isometry},
and the lower bound stated after Theorem~\ref{threed}, have been formalized in Lean~4 with Mathlib.
The code~\cite{LeanCodeConfinement} was written by Claude Opus~5.6 under our guidance.
It contains no \texttt{sorry}, uses only the three standard axioms,
and has been checked by the Lean kernel and by the independent proof checker Nanoda.
The statements are collected in two short files, which use only Mathlib and elementary definitions.
The lower bounds are deduced from the formalization~\cite{ContiDondl2026Lean}
of~\cite{ContiDondl2026confined}, and the results on weak derivatives are taken from the
library~\cite{Conti2026rigidity}, which builds on~\cite{ArmstrongKempe2026}.
The formal proof follows the one presented here.
It differs in some details, for example in the energy estimates of Section~\ref{secred} and in the
iteration of Section~\ref{seciteration}, and it makes explicit the regions which are described only
briefly in Section~\ref{secdisjoint}.

\medskip
\section{The upper bounds in Theorems~\headingref{main} and~\headingref{threed}}\label{sec:upper}

Throughout this section we shall assume that
\[
 r_0>0,\qquad 0<\eta<1,\qquad 0<h<\eta r_0.
\]
For Theorem~\ref{main} we smooth and rescale an isometry of the plane. Lemmas~\ref{lem:disk} and~\ref{lem:iso} reduce the two upper
bounds to solving the von K\'arm\'an equation with a weak $L^2$ bound on
the Hessian of the height. Lemmas~\ref{lem:limit} and~\ref{lem:data}
allow us to use the same iteration for two different choices of initial data.
We state the fundamental step in Lemma~\ref{lem:replace}, reduce it to
local estimates in Lemma~\ref{lem:geometry} and outline the construction
in Section~\ref{sec:why}. In Section~\ref{secthreed} we extend the resulting
maps along the normal to prove Theorem~\ref{threed}.

\subsection{From an isometry to a confined disk}\label{secred}
We denote by $\pp$ the projection onto the first two coordinates,
\[
 \pp:\R^3\to\R^2,\qquad \pp(x_1,x_2,x_3)=(x_1,x_2).
\]
We write $\pp Y=\pp\circ Y$, $\mathrm{id}_2(x)=x$ for $x\in\R^2$,
$D_s(x)=x+D_s$ for $s>0$ and $Q=(0,1)^2$.
For a matrix $P\in\R^{2\times2}$ we set
$\sym P=(P+P^\top)/2$ and $\skw P=(P-P^\top)/2$.
A map $u$ is short if $g[u]\le\mathrm{Id}_2$ a.e.

\medskip
For a measurable field $H$ on a measurable set $G\subset\R^2$ we set
\[
 \|H\|_{L^{2,\infty}(G)}^2
 =\sup_{t>0}t^2\big|\{x\in G:|H(x)|>t\}\big|.
\]
Hessians are distributional. A weak $L^2$ bound on a period cell requires
the Hessian to be locally integrable on the whole plane, also across the
cell boundaries.

\medskip
We parametrize the reference plane by $X:\R^2\to\R^2$ and the deformed
sheet by $Y:\R^2\to\R^3$. For $X$ bi-Lipschitz onto $\R^2$, the map
$U=Y\circ X^{-1}$ is an isometry a.e. if and only if $X$ and $Y$ induce
the same metric.

\medskip
The parameter $0<\alpha\le1$ determines how far the sheet translates
over one period. For the free disk we may take $\alpha=1$ throughout
the proof. We need $\alpha<1$ only for physical disks.

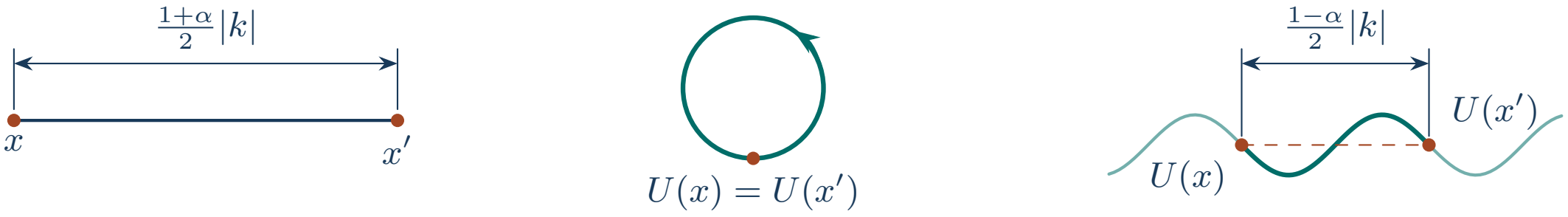
\begin{figure}[!ht]
\centering
\begin{tikzpicture}[font=\footnotesize,>=Stealth,line join=round,line cap=round]
\begin{scope}[xshift=-5.15cm]
\draw[navy,thick] (-1.72,0)--(1.72,0);
\draw[navy,thin] (-1.72,.1)--(-1.72,.64) (1.72,.1)--(1.72,.64);
\draw[navy,<->] (-1.72,.51)--(1.72,.51) node[midway,above] {$\frac{1+\alpha}{2}|k|$};
\fill[rust] (-1.72,0) circle(1.7pt) node[below,navy] {$x$};
\fill[rust] (1.72,0) circle(1.7pt) node[below,navy] {$x'$};
\end{scope}
\begin{scope}[xshift=-.24cm]
\draw[sea,very thick] (0,.29) circle(.63);
\draw[sea,thick,->] (.63,.29) arc (0:55:.63);
\fill[rust] (0,-.34) circle(1.7pt) node[below,navy] {$U(x)=U(x')$};
\end{scope}
\begin{scope}[xshift=4.98cm]
\draw[sea!55,thick,domain=-2.03:2.03,samples=90] plot (\x,{-.22+.27*sin(360*\x/1.68)});
\draw[sea,very thick,domain=-.84:.84,samples=60] plot (\x,{-.22+.27*sin(360*\x/1.68)});
\draw[rust,thin,dashed] (-.84,-.22)--(.84,-.22);
\draw[navy,thin] (-.84,-.14)--(-.84,.64) (.84,-.14)--(.84,.64);
\draw[navy,<->] (-.84,.51)--(.84,.51) node[midway,above] {$\frac{1-\alpha}{2}|k|$};
\fill[rust] (-.84,-.22) circle(1.7pt) node[below left,navy] {$U(x)$};
\fill[rust] (.84,-.22) circle(1.7pt) node[above right,navy,xshift=2pt] {$U(x')$};
\end{scope}
\end{tikzpicture}
\caption{A segment joining corresponding points in two cells (left) and its
image for $\alpha=1$ (center) and $0<\alpha<1$ (right). The curves are schematic.}
\label{fig:periods}
\end{figure}

\medskip
Suppose that $X+\pp Y=\mathrm{id}_2$ and that
$X-\frac{1+\alpha}{2}\,\mathrm{id}_2$ and $Y_3$ are $\Z^2$-periodic.
For $z\in\R^2$ and $k\in\Z^2\setminus\{0\}$ set $x=X(z)$ and $x'=X(z+k)$.
Since $\pp Y=\mathrm{id}_2-X$ and $Y_3(z+k)=Y_3(z)$, we have
\[
 x'-x=\frac{1+\alpha}{2}\,k,\qquad
 U(x')-U(x)=\big(k-(x'-x),0\big)
           =\left(\frac{1-\alpha}{2}\,k,0\right).
\]
Dividing the length of the image chord by that of the material segment
(Figure~\ref{fig:periods}), we find
\[
 \frac{|U(x')-U(x)|}{|x'-x|}=\frac{1-\alpha}{1+\alpha}.
\]
In particular, $x\mapsto U(x)-\big(\frac{1-\alpha}{1+\alpha}x,0\big)$
is periodic with lattice $\frac{1+\alpha}{2}\Z^2$.

\medskip
For a free disk we take $\alpha=1$. The image of the whole plane is then
the image of one period cell and can be rescaled to fit into any ball.

\medskip
For a physical disk we take $\alpha<1$, since otherwise points one
period apart would have the same image. Under the rescaling
$U\mapsto\ell U(\,\cdot\,/\ell)$, $\ell>0$, the oscillation of the periodic part is
multiplied by $\ell$, while the linear part is unchanged. We thus choose
$\alpha$ close enough to $1$ that $(1-\alpha)/(1+\alpha)<\eta/4$.
The linear part then contributes at most $\eta r_0/4$ on $D$.

\medskip
It remains to separate \emph{arbitrary} pairs of points. For a smooth
planar map $W$ the chord joining the images of $x$ and $y$ is given by
\[
 W(y)-W(x)=\left(\int_0^1\nabla W\big((1-t)x+ty\big)\,dt\right)(y-x).
\]
A pointwise lower bound on $|\nabla W\,e|$ for all unit vectors $e$
controls the length of the image curve. Its endpoints may nevertheless
coincide. For example, on the strip $0<x_1<1$ the map
\[
 W(x)=\ee^{x_1}(\cos x_2,\sin x_2)
 \qquad\text{satisfies}\qquad
 |\nabla W(x)e|=\ee^{x_1}|e|,\qquad W(x+2\pi e_2)=W(x).
\]
The average of $\nabla W$ over any vertical segment of length $2\pi$ is zero.

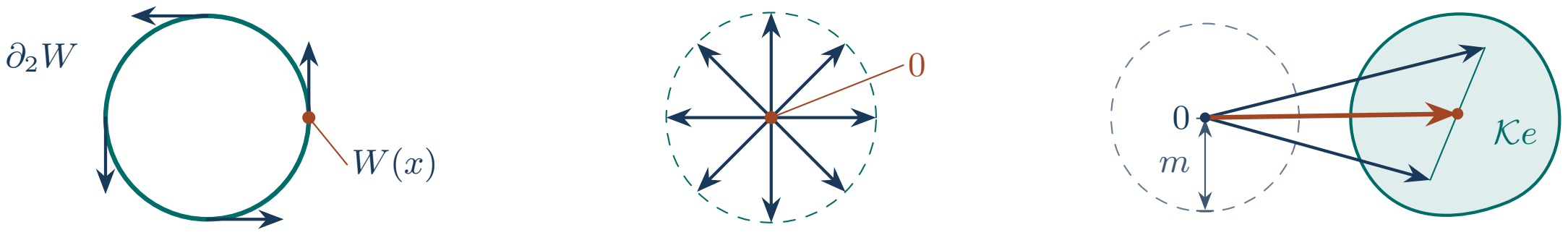
\begin{figure}[!ht]
\centering
\begin{tikzpicture}[font=\footnotesize,>=Stealth,line join=round,line cap=round]
\begin{scope}[xshift=-5.4cm]
\draw[sea,very thick] (0,0) circle(.93);
\foreach \a in {0,90,180,270}{
 \draw[navy,thick,->] (\a:.93) -- ++({\a+90}:.70);
}
\fill[rust] (.93,0) circle(1.7pt);
\draw[rust,thin] (.93,0)--(1.28,-.43);
\node[navy,anchor=west,inner sep=1pt] at (1.28,-.43) {$W(x)$};
\node[navy,anchor=east] at (-1.04,.55) {$\pa_2 W$};
\end{scope}
\begin{scope}[xshift=-.24cm]
\draw[sea,dashed] (0,0) circle(.96);
\foreach \a in {0,45,...,315}{
 \draw[navy,thick,->] (0,0)--(\a:.96);
}
\fill[rust] (0,0) circle(1.7pt);
\draw[rust,thin] (0,0)--(1.21,.48) node[right,inner sep=1pt] {$0$};
\end{scope}
\begin{scope}[xshift=3.73cm]
\draw[navy!65,dashed] (0,0) circle(.86);
\draw[navy!85,|<->|] (0,0)--(0,-.86) node[left,midway] {$m$};
\filldraw[sea,fill=sea!12,thick] (1.38,-.29) .. controls (1.58,-.87) and (2.12,-1.03) .. (2.75,-.78)
 .. controls (3.53,-.47) and (3.31,.72) .. (2.61,.91)
 .. controls (1.83,1.12) and (1.14,.42) .. (1.38,-.29)--cycle;
\draw[navy,thick,->] (0,0)--(2.56,.64);
\draw[navy,thick,->] (0,0)--(2.06,-.57);
\draw[sea] (2.56,.64)--(2.06,-.57);
\draw[rust,very thick,->] (0,0)--(2.31,.035);
\fill[rust] (2.31,.035) circle(1.5pt);
\fill[navy] (0,0) circle(1.35pt) node[left] {$0$};
\node[sea] at (2.84,-.13) {$\K e$};
\end{scope}
\end{tikzpicture}
\caption{A vertical segment maps onto a circle (left). Its tangent vectors
average to zero (center). For a unit vector $e$ the set
$\K e=\{Pe:P\in\K\}$ is convex and disjoint from $D_m$ (right).
The average of two vectors in $\K e$ is shown in red.}\label{fig:averaging}
\end{figure}

\medskip
To prevent this cancellation we require in~\eqref{eq:separation} that
$\nabla(\pp Y)$ lie a.e. in a compact convex set $\K$ of invertible
matrices. By compactness, $m=\min\{|Pe|:P\in\K,\ |e|=1\}>0$.
We use closedness and convexity twice (Figure~\ref{fig:averaging}).
If $W$ is a mollification of $\pp Y$, then $\nabla W$ takes values
in $\K$, being an average of matrices in $\K$. Its average along $[x,y]$
also belongs to $\K$. Applying the lower bound to this last matrix gives
$|W(y)-W(x)|\ge m|y-x|$ for all $x,y\in\R^2$.

\medskip
We mollify $X$ and $Y$ in their common coordinates. Fix a smooth even
probability density $\varphi$ supported in $D_1$ and set
$\varphi_\sigma(x)=\sigma^{-2}\varphi(x/\sigma)$ for $\sigma>0$.

\Needspace{22\baselineskip}
\begin{lemma}[Smoothing and confinement]\label{lem:disk}
Let $0<\alpha\le1$, $M\ge1$ and let $X:\R^2\to\R^2$ and $Y:\R^2\to\R^3$
be Lipschitz maps such that
$X-\frac{1+\alpha}{2}\mathrm{id}_2$ and $Y_3$ are $\Z^2$-periodic.
If
\begin{equation}\label{eq:coordinates}
 X+\pp Y=\mathrm{id}_2,\qquad
 (\nabla X)^\top\nabla X=(\nabla Y)^\top\nabla Y\quad\text{a.e.},\qquad
 \Lip(X)+\|\nabla^2Y_3\|_{L^{2,\infty}(Q)}\le M ,
\end{equation}
then for every $0<\sigma\le1$ the maps given by
\begin{gather}
 X_\sigma=\varphi_\sigma*X,\qquad Y_\sigma=\varphi_\sigma*Y,\qquad
 U_\sigma\circ X_\sigma=Y_\sigma ,\notag\\
 \ell=\frac{\eta r_0}{16},\qquad
 u_{\ell,\sigma}(x)=\ell\big(U_\sigma(x/\ell)-U_\sigma(0)\big),\quad x\in\R^2,
 \label{eq:scaled}
\end{gather}
are well defined. The map $X_\sigma$ is a diffeomorphism of $\R^2$ onto
itself and $U_\sigma,u_{\ell,\sigma}$ are smooth and short.

\medskip
\noindent
{\rm(i)} If $\alpha=1$, take $u_h=u_{\ell,h/\ell}$ for $h\le\ell$ and $u_h=0$ otherwise.
Then
\[
 \S_{u_h}\subset B_{\eta r_0},\qquad
 \E_h(u_h)\le C(M)\,\frac{h^2}{\eta^2}
                      \left(1+\log\frac{\eta r_0}{h}\right).
\]

\noindent
{\rm(ii)} Moreover, suppose that
\begin{equation}\label{eq:separation}
 0<\frac{1-\alpha}{1+\alpha}<\frac\eta4,\qquad
 \nabla(\pp Y)\in\K\quad\text{a.e.},\qquad
 |P e|\ge m|e|\quad\forall P\in\K,\quad\forall e\in\R^2 ,
\end{equation}
where $\K\subset\R^{2\times2}$ is compact and convex and $m>0$.
There are $\Lambda=\Lambda(M,m)\ge1$ and $c_0=c_0(\eta,M,m)>0$ such that,
if $h<c_0r_0$, then $u_h=u_{\ell,\Lambda h/\ell}$ is a physical disk of thickness $2h$ with
\[
 \S_{u_h}\subset B_{\eta r_0},\qquad
 \Sc(u_h)\le C(\eta,M,m)h^2,\qquad
 \B(u_h)\le C(\eta,M,m)\log\frac{r_0}{h}.
\]
\end{lemma}

\begin{proof}
Writing $Y=(\pp Y,Y_3)$ in~\eqref{eq:coordinates} gives
$2\sym\nabla X=\mathrm{Id}_2+\nabla Y_3\otimes\nabla Y_3$.
Thus $\sym\nabla X_\sigma\ge\mathrm{Id}_2/2$. Integrating along segments shows
that $X_\sigma$ is injective and proper. Its image is open and closed, so it
is a diffeomorphism onto $\R^2$ with $\Lip(X_\sigma^{-1})\le2$.
Since $\pp Y_\sigma=\mathrm{id}_2-X_\sigma$, the loss in the metric
is precisely the covariance of the slope of $Y_3$,
\begin{equation}\label{variance}
\begin{aligned}
 &(\nabla X_\sigma)^\top\big[(\mathrm{Id}_2-g[U_\sigma])\circ X_\sigma\big]\nabla X_\sigma\\
 &\quad=\varphi_\sigma*(\nabla Y_3\otimes\nabla Y_3)
       -\nabla(Y_\sigma)_3\otimes\nabla(Y_\sigma)_3\ge0 .
\end{aligned}
\end{equation}
In particular $U_\sigma$ is short. Mollification preserves the translations
over each period. Thus $x\mapsto U_\sigma(x)-((1-\alpha)x/(1+\alpha),0)$
is periodic with lattice $(1+\alpha)\Z^2/2$ and Lipschitz constant at most two.
By~\eqref{eq:scaled},
\begin{equation}\label{eq:space}
 |u_{\ell,\sigma}(x)|\le \frac{1-\alpha}{1+\alpha}r_0+4\ell
 \qquad\forall x\in\ov D .
\end{equation}

\medskip
To estimate both energies, consider the average in Figure~\ref{fig:covariance},
\[
 m_\sigma(x)=\frac{1}{|D_\sigma|}\int_{D_\sigma(x)}|\nabla^2Y_3|,
 \qquad x\in\R^2 .
\]
Differentiating $2\sym\nabla X$ and permuting the indices gives
$\pa_{ij}X_k=\pa_kY_3\,\pa_{ij}Y_3$ in distributions.
Thus $|\nabla^2 X|+|\nabla^2 Y|\le C(M)|\nabla^2Y_3|$.
By planar Sobolev--Poincar\'e applied to $\nabla Y_3$ in~\eqref{variance}
and by differentiating $U_\sigma\circ X_\sigma=Y_\sigma$ twice,
\[
 |s[U_\sigma]|\circ X_\sigma\le C\sigma^2m_\sigma^2,\qquad
 |\nabla^2U_\sigma|\circ X_\sigma\le C(M)m_\sigma .
\]

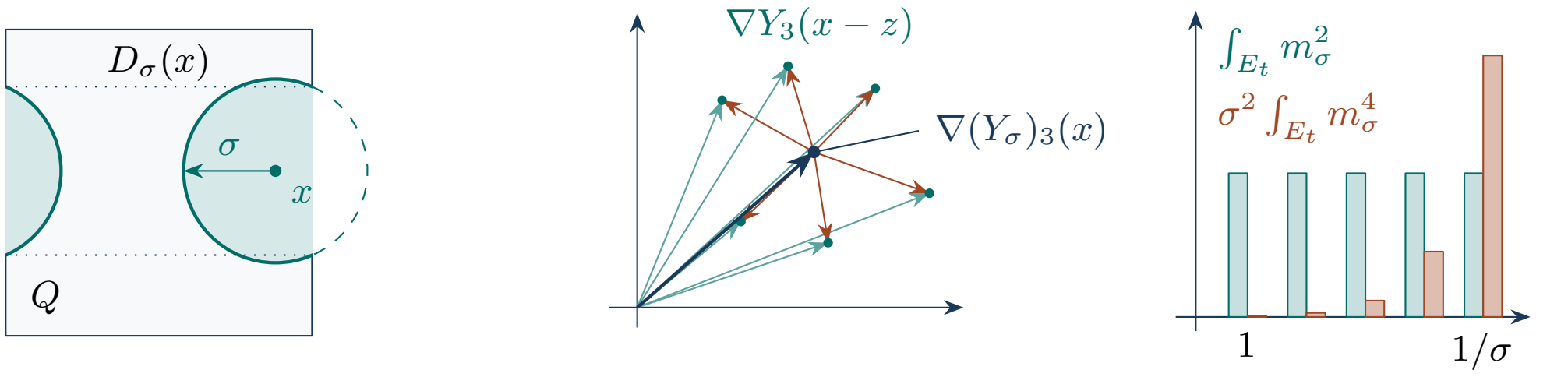
\begin{figure}[!ht]
\centering
\begin{tikzpicture}[font=\footnotesize,>=Stealth,line join=round]
\begin{scope}[xshift=-5.6cm,yshift=-1.24cm]
\draw[navy,fill=navy!3] (0,0) rectangle (2.6,2.6);
\foreach \x in {0,2.6}{
 \begin{scope}
 \clip (0,0) rectangle (2.6,2.6);
 \filldraw[sea,fill=sea!16,thick] (\x-.31,1.4) circle (.78);
 \end{scope}}
\draw[sea,dashed] (2.6,2.115) arc(66.58:-66.58:.78);
\draw[navy,dotted] (0,.685)--(2.6,.685) (0,2.115)--(2.6,2.115);
\fill[sea] (2.29,1.4) circle(1.45pt) node[below right] {$x$};
\draw[sea,->] (2.29,1.4)--(1.51,1.4) node[midway,above] {$\sigma$};
\node at (.34,.32) {$Q$};
\node at (1.3,2.32) {$D_\sigma(x)$};
\end{scope}
\begin{scope}[xshift=-.24cm,yshift=-1cm]
\draw[navy,thin,->] (-.24,0)--(2.77,0);
\draw[navy,thin,->] (0,-.17)--(0,2.5);
\foreach \x/\y in {.72/1.76,1.28/2.05,2.02/1.86,2.48/.97,1.62/.55,.88/.73}{
 \draw[sea!64,->] (0,0)--(\x,\y);
 \draw[rust,->,thin] (1.5,1.32)--(\x,\y);
 \fill[sea] (\x,\y) circle(1.15pt);}
\draw[navy,thick,->] (0,0)--(1.5,1.32);
\fill[navy] (1.5,1.32) circle(1.5pt);
\draw[navy,thin] (1.5,1.32)--(2.39,1.5) node[right] {$\nabla (Y_\sigma)_3(x)$};
\node[above,sea] at (1.55,2.1) {$\nabla Y_3(x-z)$};
\end{scope}
\begin{scope}[xshift=4.5cm,yshift=-1.08cm]
\draw[navy,->] (-.17,0)--(2.84,0);
\draw[navy,->] (0,-.12)--(0,2.6);
\foreach \i in {0,...,4}{
 \pgfmathsetmacro{\xx}{.28+.5*\i}
 \filldraw[sea,fill=sea!22] (\xx,0) rectangle (\xx+.16,1.22);
 \filldraw[rust,fill=rust!35] (\xx+.16,0) rectangle (\xx+.32,{2.22*pow(4,\i-4)});}
\node[below] at (.43,0) {$1$};\node[below] at (2.43,0) {$1/\sigma$};
\node[sea,anchor=west] at (.05,2.26) {$\int_{E_t} m_\sigma^2$};
\node[rust,anchor=west] at (.05,1.69) {$\sigma^2\int_{E_t} m_\sigma^4$};
\end{scope}
\end{tikzpicture}
\caption{Averaging across a period and the covariance in~\eqref{variance}. On the right, bounds for the integrals over $E_t=\{x\in Q:t<m_\sigma(x)\le2t\}$ at successive dyadic values of $t$, up to constants.}\label{fig:covariance}
\end{figure}

\medskip
For $H\in L^{2,\infty}(G)$ and $E\subset G$ measurable, integration of the
distribution function gives
\begin{equation}\label{eq:weakint}
 \int_E |H|\le 2|E|^{1/2}\|H\|_{L^{2,\infty}(G)} .
\end{equation}
For $H=\nabla^2Y_3$ we can take $G$ to be any translate of $Q$.
Covering $D_\sigma(x)$ by a bounded number of periods gives $m_\sigma\le C M/\sigma$.
Averaging~\eqref{eq:weakint} over translates of $E\subset Q$ gives
$\int_E m_\sigma\le 2M|E|^{1/2}$.
Thus $|\{x\in Q:m_\sigma(x)>t\}|\le4M^2/t^2$ for every $t>0$.
Integration up to $CM/\sigma$ gives
\[
 \sigma^4\int_Q m_\sigma^4\le C(M)\sigma^2,\qquad
 \int_Q m_\sigma^2\le C(M)\left(1+\log\frac1\sigma\right).
\]
The image $X_\sigma(Q)$ is a period cell of $\nabla U_\sigma$ up to null sets,
and $|\det\nabla X_\sigma|\le M^2$. Changing variables on one period and
covering $D_{r_0/\ell}$ by at most $C(r_0/\ell)^2$ square periods, we find
\begin{equation}\label{eq:energyboth}
 \Sc(u_{\ell,\sigma})\le C(M)r_0^2\sigma^2,\qquad
 \B(u_{\ell,\sigma})\le C(M)\frac{r_0^2}{\ell^2}\left(1+\log\frac1\sigma\right).
\end{equation}
This proves {\rm(i)}, since for $h>\ell$ we have $\E_h(0)=2\pi r_0^2\le Ch^2/\eta^2$.

\medskip
In {\rm(ii)}, let $x,y\in\R^2$ and set $x'=X_\sigma^{-1}(x/\ell)$,
$y'=X_\sigma^{-1}(y/\ell)$, as in Figure~\ref{fig:chord}. Then
\[
 \frac{\pp u_{\ell,\sigma}(y)-\pp u_{\ell,\sigma}(x)}{\ell}
 =\left(\int_0^1\nabla(\pp Y_\sigma)((1-t)x'+ty')\,dt\right)(y'-x').
\]
By convexity, both $\nabla(\pp Y_\sigma)$ and the matrix in parentheses
belong to $\K$. Since $|x-y|\le\ell M|x'-y'|$, we obtain
\[
 |u_{\ell,\sigma}(y)-u_{\ell,\sigma}(x)|\ge\frac{m}{M}|y-x|
 \quad\forall x,y\in\R^2,\qquad
 \|\nabla^2u_{\ell,\sigma}\|_{L^\infty(\R^2)}\le\frac{C(M)}{\ell\sigma}.
\]
\begin{figure}[!ht]
\centering
\begin{tikzpicture}[font=\footnotesize,>=Stealth,line join=round]
\begin{scope}[xshift=-5.85cm]
\draw[navy,thick] (-1.48,-.59)--(1.48,.61);
\foreach \t in {0,.2,...,1} \fill[sea] ({-1.48+2.96*\t},{-.59+1.2*\t}) circle(1.55pt);
\node[below] at (-1.48,-.59) {$x'$};
\node[above] at (1.48,.61) {$y'$};
\end{scope}
\draw[navy,->] (-4.2,0)--(-2.87,0) node[midway,above] {$\pp Y_\sigma$};
\begin{scope}[xshift=-.8cm]
\draw[sea,very thick] (-1.76,-.55) .. controls (-.94,1.31) and (-.32,.68) .. (.12,.1)
 .. controls (.5,-.4) and (.91,-.76) .. (1.77,.5);
\draw[rust,thick,->] (-1.76,-.55)--(1.77,.5);
\fill[navy] (-1.76,-.55) circle(1.55pt) node[below] {$\pp Y_\sigma(x')$};
\fill[navy] (1.77,.5) circle(1.55pt) node[above] {$\pp Y_\sigma(y')$};
\end{scope}
\begin{scope}[xshift=3.63cm,yshift=-.58cm]
\filldraw[fill=rust!5,draw=rust!80] (0,.86) circle(.86);
\draw[navy,dashed] (-1.31,0)--(2.94,0);
\draw[navy,->] (0,-.17)--(0,1.99) node[right] {$\nu$};
\fill[rust] (0,.86) circle(1.5pt);
\node[left,rust] at (0,.47) {$h$};
\draw[sea,very thick] (-1.36,.41) .. controls (-.78,.08) and (-.5,0) .. (0,0)
 .. controls (1.03,0) and (1.65,.3) .. (2.46,1.08);
\draw[rust,thick,->] (0,0)--(2.46,1.08);
\draw[navy,thin,|<->|] (2.46,0)--(2.46,1.08);
\fill[navy] (0,0) circle(1.55pt) node[below] {$u_h(x)$};
\fill[navy] (2.46,1.08) circle(1.55pt) node[above] {$u_h(y)$};
\end{scope}
\end{tikzpicture}
\caption{Averaging the planar derivative on $[x',y']$ controls the length
of the projected chord (center). The normal component of the spatial chord
(right, measured vertically) is of second order in $|y-x|$.}\label{fig:chord}
\end{figure}
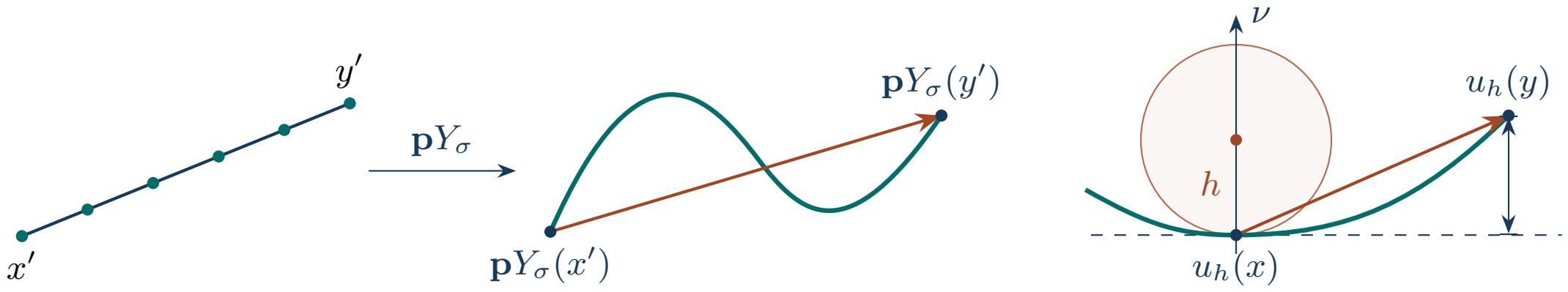

\medskip
The first bound gives a smooth embedding. Take $\sigma=\Lambda h/\ell$
with $\Lambda$ so large that $C(M)/\Lambda\le(m/M)^2$. Choose $c_0$ so
that $h<c_0r_0$ implies $\sigma\le1$ and $\log(r_0/h)\ge1$.
For $u_h=u_{\ell,\sigma}$ the linear term in Taylor's formula is tangent
to the sheet at $u_h(x)$. Thus for every $x,y\in\ov D$,
\[
 2h\big|\nu[u_h](x)\cdot(u_h(y)-u_h(x))\big|
 \le h\|\nabla^2u_h\|_{L^\infty(\R^2)}|y-x|^2
 \le |u_h(y)-u_h(x)|^2 .
\]
Confinement and the two energy estimates follow from~\eqref{eq:space}
and~\eqref{eq:energyboth}.
\end{proof}

\medskip
To impose $X+\pp Y=\mathrm{id}_2$, take the height $F=Y_3$ and the
difference $V=X-\pp Y$ as unknowns. Thus
\begin{equation}\label{eq:paircoordinates}
 X=\frac{\mathrm{id}_2+V}{2},\qquad
 Y=\left(\frac{\mathrm{id}_2-V}{2},F\right).
\end{equation}
For any Lipschitz pair $F:\R^2\to\R$, $V:\R^2\to\R^2$ the terms
quadratic in $\nabla V$ cancel in the difference of the metrics,
\begin{equation}\label{eq:pairdefect}
 (\nabla X)^\top\nabla X-(\nabla Y)^\top\nabla Y
 =\sym\nabla V-\nabla F\otimes\nabla F=:S(F,V).
\end{equation}
We call $S(F,V)$ the \emph{defect} and $(F,V)$ \emph{exact} on a set
if it solves the von K\'arm\'an equation there,
\begin{equation}\label{eq:pairequation}
 \sym\nabla V=\nabla F\otimes\nabla F\qquad\text{a.e.}
\end{equation}

\begin{lemma}[From an exact pair to an isometry]\label{lem:iso}
Let $0<\alpha\le1$ and let $F:\R^2\to\R$, $V:\R^2\to\R^2$ be Lipschitz,
with $F$ and $V-\alpha\,\mathrm{id}_2$ both $\Z^2$-periodic.
If the pair is exact and $\nabla^2F\in L^{2,\infty}(Q)$, then $X,Y$
in~\eqref{eq:paircoordinates} satisfy~\eqref{eq:coordinates} with
\[
 M=1+\Lip(V)+\|\nabla^2F\|_{L^{2,\infty}(Q)} .
\]
The map $X$ is bi-Lipschitz onto $\R^2$ and $U=Y\circ X^{-1}$
satisfies $g[U]=\mathrm{Id}_2$ a.e.
In particular, if $\alpha=1$, then $U$ is $\Z^2$-periodic and
$\nabla^2U\in L^{2,\infty}(Q)$.

\medskip
Moreover, the matrix constraint in~\eqref{eq:separation} is equivalent to
$(\mathrm{Id}_2-\nabla V)/2\in\K$ almost everywhere.
\end{lemma}

\begin{proof}
By~\eqref{eq:paircoordinates} and~\eqref{eq:pairdefect}, exactness
gives~\eqref{eq:coordinates}.
Since $\sym\nabla X\ge\mathrm{Id}_2/2$, passing to the limit in the
segment inequality for $X_\sigma$ gives $\Lip(X^{-1})\le2$ on the image.
Properness and invariance of domain give surjectivity, and the chain rule gives $g[U]=\mathrm{Id}_2$ a.e.

\medskip
If $\alpha=1$, then $X(x+k)=X(x)+k$ and $Y(x+k)=Y(x)$ for every
$k\in\Z^2$, so $U$ is periodic and $X(Q)$ is a period cell up to null sets.
The derivative identity in the preceding proof gives
$|\nabla^2 X|+|\nabla^2 Y|\le C(M)|\nabla^2F|$.
Since $(\nabla U)\circ X=\nabla Y(\nabla X)^{-1}$, the $W^{1,1}_{\rm loc}$
chain rule and change of variables give
$\|\nabla^2U\|_{L^{2,\infty}(Q)}\le C(M)\|\nabla^2F\|_{L^{2,\infty}(Q)}$.
The last assertion follows from $\pp Y=(\mathrm{id}_2-V)/2$.
\end{proof}

\Needspace{21\baselineskip}
\subsection{Passage to an exact pair}\label{sec:limit}
We start on the unit torus, represented up to a null set by $Q=(0,1)^2$.
After $j$ steps we still have to solve~\eqref{eq:pairequation} on a set $Q_j$.
We shall work separately on the regions making up $Q_j$
(Figure~\ref{fig:domains}). To identify the Hessian of the limit we estimate
$\nabla^2 F_j$ and $\nabla^2 F_{j+1}$ on the same set $Q_j$.

\begin{lemma}[Passage to the limit]\label{lem:limit}
Let $0<\alpha\le1$, $A_0\ge b>0$ and $C_1\ge1$.
Let $(F_j,V_j)_{j\ge0}$ be Lipschitz pairs on $\R^2$, with $F_j\in W^{2,1}_{\rm loc}(\R^2)$
and $F_j,V_j-\alpha\,\mathrm{id}_2$ both $\Z^2$-periodic.
Let $Q=Q_0\supset Q_1\supset\cdots$ with $|Q_j|\le 2^{-j}$, where for
$j\ge1$ each $Q_j$ is the intersection of $Q$ with a periodic union of pairwise
disjoint open triangles and bi-Lipschitz images of bounded open trapezoids.

\medskip
If $S(F_j,V_j)$, $F_{j+1}-F_j$ and $V_{j+1}-V_j$ vanish a.e. on
$Q\setminus Q_j$ and
\begin{align}
 \|\nabla(F_{j+1}-F_j)\|_{L^\infty(Q)}
 &\le C_1\,2^{-j}b,\label{eq:incF}\\
 \|\nabla(V_{j+1}-V_j)\|_{L^\infty(Q)}
 &\le C_1\,2^{-j}b\big(\|\nabla F_j\|_{L^\infty(Q)}+2^{-j}b\big),\label{eq:incV}\\
 \|\nabla^2 F_j\|_{L^{2,\infty}(Q_j)}^2+
 \|\nabla^2 F_{j+1}\|_{L^{2,\infty}(Q_j)}^2
 &\le C_1\,2^{-j}A_0^2\label{eq:inctwo}
\end{align}
for all $j\ge0$, then the pairs converge uniformly on $\R^2$ to a Lipschitz
exact pair $(F,V)$ with the same periodicity and affine part.
The gradients converge in $L^\infty(Q)$, with
\begin{equation}\label{eq:tolerance}
 \|\nabla(F-F_0)\|_{L^\infty(Q)}\le C_*b,\qquad
 \|\nabla(V-V_0)\|_{L^\infty(Q)}
 \le C_*b\big(\|\nabla F_0\|_{L^\infty(Q)}+b\big).
\end{equation}
Moreover, $\nabla^2F_j\to\nabla^2F$ in $L^1(Q)$ and
$\|\nabla^2F\|_{L^{2,\infty}(Q)}\le C_*A_0$, where $C_*=C_*(C_1)$.
\end{lemma}

\begin{proof}
Sum~\eqref{eq:incF} first and then~\eqref{eq:incV}. For $j\ge1$ each increment
vanishes somewhere in $Q$, so its supremum is bounded by $\sqrt2$ times the
supremum of its gradient. This proves convergence of the pairs and their gradients and~\eqref{eq:tolerance}.

\medskip
By locality, the weak derivatives $\nabla(F_{j+1}-F_j)$,
$\nabla(V_{j+1}-V_j)$ and $\nabla^2(F_{j+1}-F_j)$ vanish a.e. on $Q\setminus Q_j$.
Thus on $Q_j\setminus Q_{j+1}$ the pair is exact from step $j+1$ onwards.
These sets cover $Q$ up to a null set. By~\eqref{eq:weakint} and~\eqref{eq:inctwo},
\[
 \int_Q|\nabla^2(F_{j+1}-F_j)|
 \le\int_{Q_j}\big(|\nabla^2 F_j|+|\nabla^2 F_{j+1}|\big)
 \le C(C_1)|Q_j|^{1/2}2^{-j/2}A_0\le C(C_1)2^{-j}A_0 .
\]
Summability on every period cell identifies the $L^1_{\rm loc}$ limit
with the distributional Hessian. On $Q_j\setminus Q_{j+1}$ it equals
$\nabla^2F_{j+1}$ a.e. Summing the areas of its superlevel sets gives
\[
 \|\nabla^2F\|_{L^{2,\infty}(Q)}^2
 \le\sum_{j\ge0}\|\nabla^2F_{j+1}\|_{L^{2,\infty}(Q_j\setminus Q_{j+1})}^2
 \le 2C_1A_0^2 .\qedhere
\]
\end{proof}

\Needspace{16\baselineskip}
\subsection{Reduction of the proof of Lemma~\texorpdfstring{\ref{lem:limit}}{2.3} to a single step}\label{secphys}\label{seciteration}
We now reduce the construction of the sequence in Lemma~\ref{lem:limit}
to a single iterative step, described in Lemma~\ref{lem:replace} below.
The distinction between free and physical disks enters only in the choice
of $(F_0,V_0)$.

\medskip
\noindent\emph{The initial pair.}
The bound for $\nabla V-\nabla V_0$ in~\eqref{eq:tolerance} is independent of
$A_0$. Thus we can prescribe how little the planar projection may change
\emph{before} choosing the frequency of a wave.

\begin{lemma}[Two choices of initial data]\label{lem:data}
Let $0<\delta<1$ and $C_*\ge1$. There are $b>0$, $0<\alpha\le1$ and a
smooth pair $(F_0,V_0)$ on $\R^2$ with $F_0,V_0-\alpha\,\mathrm{id}_2$
both $\Z^2$-periodic and
\begin{equation}\label{eq:start}
 |S(F_0,V_0)-b^2\mathrm{Id}_2|\le\delta b^2
 \quad\text{on }\R^2,\qquad \|\nabla F_0\|_{L^\infty(Q)}\le\sqrt2 .
\end{equation}
\noindent
{\rm(i)} For the free disk we can take $\alpha=b=1$ and $(F_0,V_0)=(0,\mathrm{id}_2)$.

\medskip
\noindent
{\rm(ii)} If the disk is required to be physical, then we can choose
$0<(1-\alpha)/(1+\alpha)<\eta/4$.

\medskip
Moreover, in {\rm(ii)} there is a compact convex set $\K$ of invertible
matrices such that \emph{every} Lipschitz pair $(F,V)$ with the same periodicity
and affine part satisfying~\eqref{eq:tolerance} has
$(\mathrm{Id}_2-\nabla V)/2\in\K$ almost everywhere.
\end{lemma}

\begin{proof}
Only {\rm(ii)} requires a construction. For $0<k<1$ let
\[
 w(s)=\frac{1}{2\pi}\arcsin\!\big(k\sin(2\pi s)\big),\qquad
 P(s)=\int_0^s |w'(t)|^2\,dt,\qquad s\in\R .
\]
Since $|w'|\le k$ and $|w'|^2\to1$ a.e. as $k\uparrow1$, fix $k$ so that
$P(1)>1-\eta/4$. For an integer $N\ge1$ use the two waves of Figure~\ref{fig:waves},
\begin{equation}\label{initial}
 \begin{aligned}
 F_0(x)&=w(x_1)+N^{-1}w(Nx_2),\\
 V_0(x)&=\big(P(x_1)+2N^{-1}w'(x_1)w(Nx_2),\,N^{-1}P(Nx_2)\big)+b^2x ,
 \qquad x\in\R^2 .
 \end{aligned}
\end{equation}
Then $V_0-\alpha\,\mathrm{id}_2$ is periodic for $\alpha=P(1)+b^2$. The mixed entry cancels, leaving
\begin{equation}\label{waves}
 S(F_0,V_0)(x)-b^2\mathrm{Id}_2
 =2N^{-1}w''(x_1)w(Nx_2)\,e_1\otimes e_1 .
\end{equation}

\begin{figure}[!ht]
\centering
\begin{tikzpicture}[font=\footnotesize,line join=round,line cap=round,>=Stealth]
\begin{scope}[xshift=-6.1cm,yshift=-.55cm]
\foreach \i in {12,11,...,0}{
\pgfmathsetmacro{\shiftx}{\i*.085}
\draw[navy!75,thin,domain=0:3.8,samples=60] plot (\x+\shiftx,{.39*sin(360*\x/3.8)+\shiftx});
}
\foreach \xx in {0,.95,1.9,2.85,3.8}{
\draw[navy!65,thin] (\xx,{.39*sin(360*\xx/3.8)})--({\xx+1.02},{.39*sin(360*\xx/3.8)+1.02});}
\draw[sea,very thick,domain=0:3.8,samples=65] plot (\x,{.39*sin(360*\x/3.8)});
\node at (2.1,-.82) {$w(x_1)$};
\end{scope}
\begin{scope}[xshift=1.55cm,yshift=-.55cm]
\foreach \i in {36,35,...,0}{
\pgfmathsetmacro{\shiftx}{\i*.029}
\pgfmathsetmacro{\shiftz}{.0975*sin(40*\i)}
\draw[navy!65,thin] plot[domain=0:3.8,samples=55] (\x+\shiftx,{.39*sin(360*\x/3.8)+\shiftx+\shiftz});
}
\foreach \xx in {0,.95,1.9,2.85,3.8}{
\draw[rust,thick,domain=0:1.044,samples=100] plot (\xx+\x,{.39*sin(360*\xx/3.8)+\x+.0975*sin(40*\x/.029)});
}
\draw[sea,very thick,domain=0:3.8,samples=65] plot (\x,{.39*sin(360*\x/3.8)});
\node at (2.15,-.82) {$w(x_1)+N^{-1}w(Nx_2)$};
\end{scope}
\draw[navy,->] (-.93,0)--(1.13,0) node[midway,above] {$+\,N^{-1}w(Nx_2)$};
\end{tikzpicture}
\caption{The height in~\eqref{initial}, illustrated for a sine profile and $N=4$. The fine wave has order-one slope. Its contribution to the error in~\eqref{waves} is of order $1/N$.}\label{fig:waves}
\end{figure}
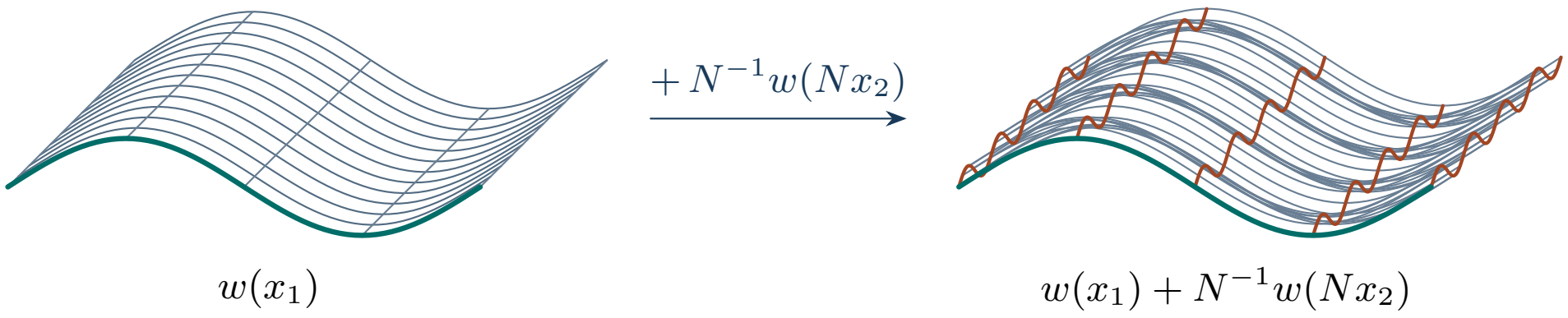

\medskip
The fast wave may have large second derivatives, but
$\mathrm{Id}_2-\nabla V_0$ is upper triangular. If $b^2<(1-k^2)/4$ and
$2\|w''\|_{L^\infty(0,1)}\|w\|_{L^\infty(0,1)}/N\le\delta b^2$,
then~\eqref{eq:start} holds, $\alpha<1$ and
\[
 \mathrm{Id}_2-\nabla V_0\in
 \left\{\begin{pmatrix}a&s\\0&d\end{pmatrix}:
 \frac{1-k^2}{2}\le a,d\le 2,\quad |s|\le2\right\}.
\]
This compact convex set has positive distance $d(k)$ from the singular matrices.
Choose $b$ satisfying the first restriction and
$C_*b(\sqrt2+b)<d(k)/2$, then take $N$ large enough for the second.
By~\eqref{eq:tolerance}, $\mathrm{Id}_2-\nabla V$ lies in the closed
$d(k)/2$-neighborhood of the displayed set. Scaling this neighborhood by
$1/2$ gives the required $\K$.
\end{proof}

\medskip
\noindent\emph{Reduction to a common iteration.}
It now suffices to find absolute $\delta\in(0,1)$ and $C_1\ge1$ for which
every smooth initial pair satisfying~\eqref{eq:start}, with $F_0$ and
$V_0-\alpha\,\mathrm{id}_2$ periodic on $\Z^2$ for some $0<\alpha\le1$,
admits a sequence as in Lemma~\ref{lem:limit}
with
\begin{equation}\label{eq:A}
 A_0=b+\|\nabla^2F_0\|_{L^\infty(Q)}
             +b^{-1}\|\nabla S(F_0,V_0)\|_{L^\infty(Q)} .
\end{equation}
Indeed, fix $C_*=C_*(C_1)$ before applying Lemma~\ref{lem:data}.
Lemma~\ref{lem:limit} gives an exact pair $(F,V)$ with
$\|\nabla^2F\|_{L^{2,\infty}(Q)}\le C_* A_0$ and the gradient
bounds~\eqref{eq:tolerance}.

\medskip
In {\rm(i)}, $A_0=b=1$ and $\nabla V_0=\mathrm{Id}_2$.
Thus $\Lip(V)$ is bounded by an absolute constant.
Lemmas~\ref{lem:iso} and~\ref{lem:disk}{\rm(i)} give the free upper
bound with an absolute constant.

\medskip
In {\rm(ii)}, the initial data and $A_0$ depend only on $\eta$.
By the choice of $\K$ and Lemma~\ref{lem:iso}, $\nabla(\pp Y)\in\K$ a.e.
Since $\K$ is compact and consists of invertible matrices,
\[
 m=\min\{|Pe|:P\in\K,\ e\in\R^2,\ |e|=1\}>0 .
\]
Both $M$ and $m$ in Lemma~\ref{lem:disk}{\rm(ii)} thus depend only on
$\eta$. This gives the physical disk and the separate estimates on
stretching and bending in Theorem~\ref{main}.

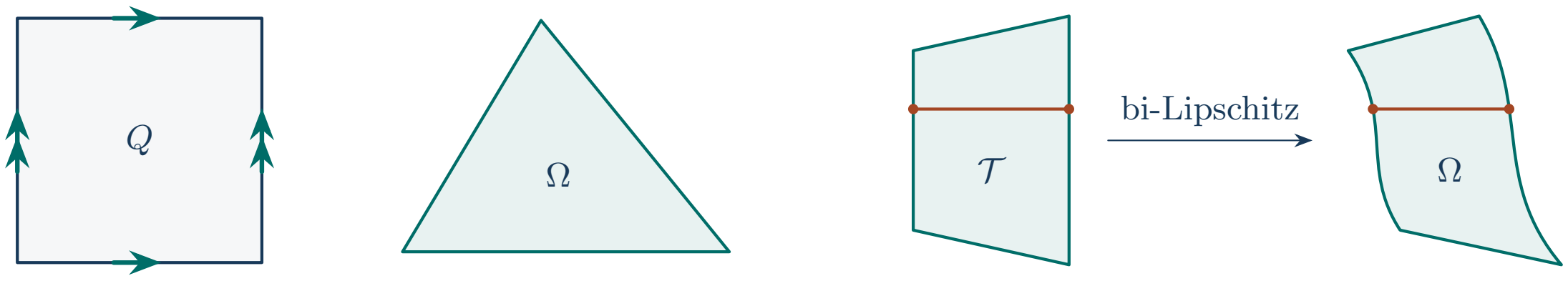
\begin{figure}[!ht]
\centering
\begin{tikzpicture}[font=\footnotesize,>=Stealth,line join=round,line cap=round]
\begin{scope}[xshift=-6.03cm]
\filldraw[navy,fill=navy!4,thick] (-1.13,-1.13) rectangle (1.13,1.13);
\foreach \s in {-1.13,1.13}{
\draw[sea,very thick,->] (-.24,\s)--(.20,\s);
\draw[sea,very thick,->] (\s,-.29)--(\s,.04);
\draw[sea,very thick,->] (\s,-.03)--(\s,.30);}
\node[navy] at (0,0) {$Q$};
\end{scope}
\begin{scope}[xshift=-2.06cm]
\filldraw[sea,fill=sea!9,thick] (-1.54,-1.03)--(1.48,-1.03)--(-.26,1.11)--cycle;
\node[navy] at (-.10,-.32) {$\Omega$};
\end{scope}
\begin{scope}[xshift=1.84cm]
\filldraw[sea,fill=sea!9,thick] (-.72,-.83)--(.72,-1.15)--(.72,1.15)--(-.72,.83)--cycle;
\draw[rust,thick] (-.72,.29)--(.72,.29);
\foreach \x in {-.72,.72}\fill[rust] (\x,.29) circle(1.35pt);
\node[navy] at (0,-.27) {$\mathcal T$};
\end{scope}
\draw[navy,->] (2.92,0)--(4.81,0) node[midway,above] {bi-Lipschitz};
\begin{scope}[xshift=6.12cm]
\filldraw[sea,fill=sea!9,thick] (-.50,-.83)
 .. controls (-.88,-.25) and (-.54,.20) .. (-.98,.83)
 --(.23,1.15) .. controls (.72,.33) and (.33,-.37) .. (.99,-1.15)--cycle;
\path[name path=leftside] (-.50,-.83) .. controls (-.88,-.25) and (-.54,.20) .. (-.98,.83);
\path[name path=rightside] (.23,1.15) .. controls (.72,.33) and (.33,-.37) .. (.99,-1.15);
\path[name path=cutline] (-1.2,.29)--(1.2,.29);
\path[name intersections={of=leftside and cutline,by=lcut}];
\path[name intersections={of=rightside and cutline,by=rcut}];
\draw[rust,thick] (lcut)--(rcut);
\foreach \p in {lcut,rcut}\fill[rust] (\p) circle(1.35pt);
\node[navy] at (-.04,-.27) {$\Omega$};
\end{scope}
\end{tikzpicture}
\caption{At the first step we identify opposite sides of $Q$. Later we work
on one triangle or on the image of one trapezoid $\mathcal T$. The change
of coordinates used for $\mathcal T$ preserves horizontal lines.
The distortion is exaggerated.}\label{fig:domains}
\end{figure}

\medskip
\noindent\emph{The domains of the iteration.}
At the first step we work on the entire torus. Later we take for
$\Omega$ one of the regions making up $Q_j$, lifted to the plane
(Figure~\ref{fig:domains}). The function $\beta$ measures how much
slope is missing and the constant $A$ controls the variation of the data.
We assume that
\begin{subequations}
\begin{equation}\label{eq:domains}
\begin{aligned}
 &\text{at the first step}&& \Omega=\R^2/\Z^2,\quad \beta=b,\quad A\ge b>0,\\
 &\text{at later steps}&& \Omega\ \text{is an open triangle or a bi-Lipschitz image}\\
 &&& \text{of a bounded open trapezoid},\quad A>0,\quad\beta\in C^{0,1}(\ov\Omega),\\
 &&& \beta>0\ \text{in }\Omega,\qquad \beta=0\ \text{on }\pa\Omega .
\end{aligned}
\end{equation}
For $0<\delta<1$ and $C_\delta\ge1$ we say that a smooth pair
$(F,V)$ with bounded gradients on $\Omega$ is \emph{admissible}
for $\beta,A$ if a.e. in $\Omega$
\begin{equation}\label{eq:adm}
 |S(F,V)-\beta^2\mathrm{Id}_2|\le\delta\beta^2,\qquad
 |\nabla^2 F|+|\nabla\beta|\le A,\qquad
 |\nabla S(F,V)|\le C_\delta\beta A .
\end{equation}
\end{subequations}
On the torus we work on the lift, with $F$ and $V-\alpha\,\mathrm{id}_2$
$\Z^2$-periodic. The increments are periodic and the new regions are bounded
in the lift and disjoint also across translates. We count each region
once modulo periods. In the plane the extension of $\beta$ by zero is
$A$-Lipschitz, as one sees by splitting segments at $\pa\Omega$. In particular,
$\beta(x)/A\le\dist(x,\pa\Omega)$ for every $x\in\Omega$.

\Needspace{17\baselineskip}
\begin{lemma}[The fundamental step]\label{lem:replace}
There are absolute constants $\delta\in(0,1)$ and $C_\delta,C_2\ge1$
with the following property. Let $\Omega,\beta,A$ be as in~\eqref{eq:domains}.

\medskip
If $(F,V)$ is admissible for $\beta,A$ in $\Omega$, then we can find a pair
$(\hat F,\hat V)$ and a finite or countable family
$\{(\hat\Omega_i,\hat\beta_i,\hat A_i)\}_{i\in I}$ satisfying the planar
alternative in~\eqref{eq:domains}. The $\hat\Omega_i\subset\Omega$ are
pairwise disjoint, $(\hat F,\hat V)$ is admissible for $\hat\beta_i,\hat A_i$
in each $\hat\Omega_i$, and
\begin{equation}\label{eq:half}
 \sum_{i\in I}|\hat\Omega_i|\le\tfrac12|\Omega|,\qquad
 \sup_{i\in I}\|\hat\beta_i\|_{L^\infty(\hat\Omega_i)}\le\tfrac12\|\beta\|_{L^\infty(\Omega)},\qquad
 \sum_{i\in I}\hat A_i^2|\hat\Omega_i|\le\tfrac12 A^2|\Omega|.
\end{equation}
On the part $E=\Omega\setminus\bigcup_{i\in I}\hat\Omega_i$ retained at this step we have
\[
 S(\hat F,\hat V)=0\quad\text{a.e. on }E,\qquad
 \|\nabla^2\hat F\|_{L^{2,\infty}(E)}^2\le C_2 A^2|\Omega| .
\]

\medskip
Moreover, $\hat F-F$ and $\hat V-V$ are Lipschitz after extension by zero,
the extended scalar increment has distributional Hessian in $L^1$, and
a.e. in $\Omega$
\begin{equation}\label{eq:change}
 |\nabla(\hat F-F)|\le C_2\beta,\qquad
 |\nabla(\hat V-V)|\le C_2\beta\big(\|\nabla F\|_{L^\infty(\Omega)}+\beta\big).
\end{equation}
On the torus the same assertions hold for the periodic increments.
\end{lemma}

\medskip
\noindent\emph{Construction of the sequence in Lemma~\ref{lem:limit}.}
Start on the torus with the pair of Lemma~\ref{lem:data}, $\beta=b$ and
$A=A_0$ given by~\eqref{eq:A}. Then~\eqref{eq:start} gives~\eqref{eq:adm}.
Let $\mathcal O_0$ consist of the torus alone. Given $\mathcal O_j$,
apply Lemma~\ref{lem:replace} to $(F_j,V_j)$ on each $\Omega\in\mathcal O_j$.
Set $(F_{j+1},V_{j+1})=(\hat F,\hat V)$ there and keep $(F_j,V_j)$ elsewhere.
Let $\mathcal O_{j+1}$ consist of all the $\hat\Omega_i$, $i\in I(\Omega)$,
obtained as $\Omega$ varies in $\mathcal O_j$.
Writing $Q_j$ for the union of $\mathcal O_j$ modulo periods, we deduce
from~\eqref{eq:half} that
\begin{equation}\label{eq:three}
 |Q_j|\le 2^{-j},\qquad
 \sup_{\Omega\in\mathcal O_j}\|\beta\|_{L^\infty(\Omega)}\le2^{-j}b,\qquad
 \sum_{\Omega\in\mathcal O_j} A^2|\Omega|\le 2^{-j}A_0^2 .
\end{equation}
Here $\beta,A$ are the data of the individual region $\Omega$. The pair
is exact a.e. on $Q_j\setminus Q_{j+1}$ after this step and all later
increments vanish there. The second bound in~\eqref{eq:three}
and~\eqref{eq:change} give~\eqref{eq:incF} and~\eqref{eq:incV}.

\medskip
For~\eqref{eq:inctwo}, use $|\nabla^2 F_j|\le A$ on each $\Omega\in\mathcal O_j$.
For $F_{j+1}$ we use the weak $L^2$ estimate on the retained part and
$|\nabla^2\hat F|\le\hat A_i$ in each $\hat\Omega_i$. Adding the measures of
the superlevel sets and using~\eqref{eq:half} gives
\[
 \|\nabla^2 F_{j+1}\|_{L^{2,\infty}(Q_j)}^2
 \le \sum_{\Omega\in\mathcal O_j}
 \left(C_2 A^2|\Omega|+\sum_{i\in I(\Omega)}\hat A_i^2|\hat\Omega_i|\right)
 \le (C_2+\tfrac12)2^{-j}A_0^2 .
\]
For a countable family one first adds finitely many extended increments.
Their sum has uniformly bounded gradient by disjointness. By~\eqref{eq:weakint}
the integral of $|\nabla^2(\hat F-F_j)|$ on each $\Omega$ is at most
$C(C_2)A|\Omega|$. These bounds are summable since by Cauchy--Schwarz
and~\eqref{eq:three}
\[
 \sum_{\Omega\in\mathcal O_j} A|\Omega|
 \le |Q_j|^{1/2}\Big(\sum_{\Omega\in\mathcal O_j} A^2|\Omega|\Big)^{1/2}
 \le 2^{-j} A_0 .
\]
Thus the sum of the Hessians is the distributional Hessian of the sum.
This proves~\eqref{eq:inctwo} and completes the construction.

\subsection{Local estimates for the fundamental step}\label{sec:geometry}
We have to control the Hessian of $\hat F$ on $E$ and to make
$\sum_i\hat A_i^2|\hat\Omega_i|$ small. The latter does not follow from
a bound on the areas alone. Indeed, replacing $F$ by $rF(\,\cdot\,/r)$
multiplies the area by $r^2$ and the curvature by $1/r$.
To each region $\hat\Omega_i$ we associate a point $x_i$ where the graph
of $\hat F$ may have a conical tip. The same point may occur for several
regions. We count it once for each region in the sum in~\eqref{eq:tips}.

\medskip
Fix a small absolute constant $a_0>0$. At $x_i$ the length unit will be
$L_i=a_0\beta(x_i)/A$ and the unit of slope will be $\beta(x_i)$.
We write $c,C$ for positive absolute constants, possibly different at
each occurrence, and $a\asymp b$ for $cb\le a\le Cb$.

\Needspace{16\baselineskip}
\begin{lemma}[Local estimates]\label{lem:geometry}
Let $\Omega,\beta,A$ be as in~\eqref{eq:domains}.
It suffices to prove Lemma~\ref{lem:replace} with~\eqref{eq:half}
and the weak $L^2$ bound on $E$ replaced by the following requirements
for every $0<\rho\le\rho_0$, with $\rho_0>0$ absolute.

\medskip
There are points $x_i\in\Omega$, $i\in I$, possibly repeated, one for each
$\hat\Omega_i$. The set $\{x_i:i\in I\}$ is locally finite in $\Omega$,
$\hat F\in C^{1,1}_{\rm loc}(\Omega\setminus\{x_i:i\in I\})$ and
\begin{equation}\label{eq:tips}
 \sum_{i\in I}\beta(x_i)^2\le C A^2|\Omega|,\qquad
 |\nabla^2\hat F(x)|\le C(\rho)\left(A+
 \frac{\beta(x)}{\dist(x,\{x_i:i\in I\})}\right)\quad\text{for a.e. }x\in E .
\end{equation}
For each $i\in I$ we have
\begin{equation}\label{eq:table}
 |\hat\Omega_i|\le C\rho^{7/3}L_i^2,\qquad
 \hat A_i\le \frac{C\beta(x_i)}{\rho L_i},\qquad
 \|\hat\beta_i\|_{L^\infty(\hat\Omega_i)}\le C\rho^{1/3}\beta(x_i).
\end{equation}
Moreover, for the regularity of the increments it suffices that they be
locally Lipschitz and tend to zero at $\pa\Omega$ in the planar case,
or be locally Lipschitz and periodic in the torus case.
We retain admissibility on each $\hat\Omega_i$, exactness a.e. on $E$
and~\eqref{eq:change}. Only $C(\rho)$ in~\eqref{eq:tips} may depend on $\rho$.
\end{lemma}

\begin{proof}
The first two inequalities in~\eqref{eq:table} give
\begin{equation}\label{eq:gain}
 \hat A_i^2|\hat\Omega_i|
 \le C\frac{\beta(x_i)^2}{\rho^2 L_i^2}\,\rho^{7/3}L_i^2
 = C\rho^{1/3}\beta(x_i)^2 .
\end{equation}
By~\eqref{eq:tips}, $\sum_{i\in I} L_i^2\le C|\Omega|$.
Summing the first bound in~\eqref{eq:table} and~\eqref{eq:gain} over $i$ gives
\[
 \sum_i|\hat\Omega_i|\le C\rho^{7/3}|\Omega|,\qquad
 \sum_i\hat A_i^2|\hat\Omega_i|\le C\rho^{1/3}A^2|\Omega| .
\]
Choose $\rho$ so small that both factors and the factor $C\rho^{1/3}$
in the last inequality of~\eqref{eq:table} are at most $1/2$. This
proves~\eqref{eq:half}.

\medskip
With $\rho$ fixed, we first estimate the classical Hessian where it exists.
For $t>4C(\rho)A$, up to a null set,
\[
 \{x\in E:|\nabla^2\hat F(x)|>t\}
 \subset\bigcup_{i\in I} D_{2C(\rho)\beta(x_i)/t}(x_i).
\]
Indeed, by~\eqref{eq:tips} we may choose $x_i$ so close to realizing
the distance that $t<C(\rho)(A+\beta(x)/|x-x_i|)$. Now use
$\beta(x)\le\beta(x_i)+A|x-x_i|$. The sum of the disk areas is at most
$C(\rho)A^2|\Omega|/t^2$ by~\eqref{eq:tips}. For smaller $t$ we use
$|E|\le|\Omega|$. This gives the weak $L^2$ estimate on $E$.

\medskip
Splitting segments at $\pa\Omega$, the zero boundary values and~\eqref{eq:change}
give Lipschitz extensions by zero in the planar case.
On $E$ the preceding estimate and~\eqref{eq:weakint} give integrability of
the Hessian. On the remaining regions we have
$\sum_i\hat A_i|\hat\Omega_i|\le A|\Omega|/2$ by~\eqref{eq:half}.
Thus the Hessian of $\hat F-F$ is integrable away from the points $x_i$.
To identify it distributionally, remove disks of radius $s$ about the
finitely many distinct $x_i$ near the support of a compactly supported test function
in $\Omega$. The boundary terms are $O(s)$ per point by~\eqref{eq:change}.
Letting $s\downarrow0$ excludes a singular part in $\Omega$.

\medskip
To extend across $\pa\Omega$ in the plane use the cutoff
$\theta_t=\min\{1,(\beta/t-1)_+\}$. By~\eqref{eq:change},
\[
 \int_\Omega|\nabla\theta_t|\,|\nabla(\hat F-F)|
 \le CA\,|\{x\in\Omega:t<\beta(x)<2t\}|\longrightarrow0
 \qquad(t\downarrow0).
\]
This proves the assertion for the extended increment.
\end{proof}

\Needspace{16\baselineskip}
\subsection{Construction on one region}\label{sec:why}
\begin{figure}[!ht]
\centering
\begin{tikzpicture}[font=\footnotesize,line join=round,>=Stealth]
\begin{scope}[xshift=-7.65cm,yshift=-1.60cm]
\fill[sea!5] (0,0)--(4.78,0)--(2.06,3.54)--cycle;
\begin{scope}
\clip (0,0)--(4.78,0)--(2.06,3.54)--cycle;
\begin{scope}[scale=0.115]
\draw[navy!38,line width=.17pt] (3,2) rectangle ++(1,1) (3.5,2)--++(0,1) (3,2.5)--++(1,0) (4,2) rectangle ++(1,1) (4.5,2)--++(0,1) (4,2.5)--++(1,0) (4,3) rectangle ++(1,1) (4.5,3)--++(0,1) (4,3.5)--++(1,0) (5,2) rectangle ++(1,1) (5.5,2)--++(0,1) (5,2.5)--++(1,0) (5,3) rectangle ++(1,1) (5.5,3)--++(0,1) (5,3.5)--++(1,0) (5,4) rectangle ++(1,1) (5.5,4)--++(0,1) (5,4.5)--++(1,0) (5,5) rectangle ++(1,1) (5.5,5)--++(0,1) (5,5.5)--++(1,0) (6,2) rectangle ++(1,1) (6.5,2)--++(0,1) (6,2.5)--++(1,0) (6,3) rectangle ++(1,1) (6.5,3)--++(0,1) (6,3.5)--++(1,0) (6,6) rectangle ++(1,1) (6.5,6)--++(0,1) (6,6.5)--++(1,0) (6,7) rectangle ++(1,1) (6.5,7)--++(0,1) (6,7.5)--++(1,0) (7,2) rectangle ++(1,1) (7.5,2)--++(0,1) (7,2.5)--++(1,0);
\draw[navy!38,line width=.17pt] (7,3) rectangle ++(1,1) (7.5,3)--++(0,1) (7,3.5)--++(1,0) (7,6) rectangle ++(1,1) (7.5,6)--++(0,1) (7,6.5)--++(1,0) (7,7) rectangle ++(1,1) (7.5,7)--++(0,1) (7,7.5)--++(1,0) (7,8) rectangle ++(1,1) (7.5,8)--++(0,1) (7,8.5)--++(1,0) (8,2) rectangle ++(1,1) (8.5,2)--++(0,1) (8,2.5)--++(1,0) (8,3) rectangle ++(1,1) (8.5,3)--++(0,1) (8,3.5)--++(1,0) (8,8) rectangle ++(1,1) (8.5,8)--++(0,1) (8,8.5)--++(1,0) (8,9) rectangle ++(1,1) (8.5,9)--++(0,1) (8,9.5)--++(1,0) (8,10) rectangle ++(1,1) (8.5,10)--++(0,1) (8,10.5)--++(1,0) (9,2) rectangle ++(1,1) (9.5,2)--++(0,1) (9,2.5)--++(1,0) (9,3) rectangle ++(1,1) (9.5,3)--++(0,1) (9,3.5)--++(1,0) (9,8) rectangle ++(1,1) (9.5,8)--++(0,1) (9,8.5)--++(1,0);
\draw[navy!38,line width=.17pt] (9,9) rectangle ++(1,1) (9.5,9)--++(0,1) (9,9.5)--++(1,0) (9,10) rectangle ++(1,1) (9.5,10)--++(0,1) (9,10.5)--++(1,0) (9,11) rectangle ++(1,1) (9.5,11)--++(0,1) (9,11.5)--++(1,0) (9,12) rectangle ++(1,1) (9.5,12)--++(0,1) (9,12.5)--++(1,0) (10,2) rectangle ++(1,1) (10.5,2)--++(0,1) (10,2.5)--++(1,0) (10,3) rectangle ++(1,1) (10.5,3)--++(0,1) (10,3.5)--++(1,0) (10,12) rectangle ++(1,1) (10.5,12)--++(0,1) (10,12.5)--++(1,0) (10,13) rectangle ++(1,1) (10.5,13)--++(0,1) (10,13.5)--++(1,0) (10,14) rectangle ++(1,1) (10.5,14)--++(0,1) (10,14.5)--++(1,0) (11,2) rectangle ++(1,1) (11.5,2)--++(0,1) (11,2.5)--++(1,0) (11,3) rectangle ++(1,1) (11.5,3)--++(0,1) (11,3.5)--++(1,0) (11,12) rectangle ++(1,1) (11.5,12)--++(0,1) (11,12.5)--++(1,0);
\draw[navy!38,line width=.17pt] (11,13) rectangle ++(1,1) (11.5,13)--++(0,1) (11,13.5)--++(1,0) (11,14) rectangle ++(1,1) (11.5,14)--++(0,1) (11,14.5)--++(1,0) (11,15) rectangle ++(1,1) (11.5,15)--++(0,1) (11,15.5)--++(1,0) (12,2) rectangle ++(1,1) (12.5,2)--++(0,1) (12,2.5)--++(1,0) (12,3) rectangle ++(1,1) (12.5,3)--++(0,1) (12,3.5)--++(1,0) (12,16) rectangle ++(1,1) (12.5,16)--++(0,1) (12,16.5)--++(1,0) (12,17) rectangle ++(1,1) (12.5,17)--++(0,1) (12,17.5)--++(1,0) (13,2) rectangle ++(1,1) (13.5,2)--++(0,1) (13,2.5)--++(1,0) (13,3) rectangle ++(1,1) (13.5,3)--++(0,1) (13,3.5)--++(1,0) (13,16) rectangle ++(1,1) (13.5,16)--++(0,1) (13,16.5)--++(1,0) (13,17) rectangle ++(1,1) (13.5,17)--++(0,1) (13,17.5)--++(1,0) (13,18) rectangle ++(1,1) (13.5,18)--++(0,1) (13,18.5)--++(1,0);
\draw[navy!38,line width=.17pt] (13,19) rectangle ++(1,1) (13.5,19)--++(0,1) (13,19.5)--++(1,0) (14,2) rectangle ++(1,1) (14.5,2)--++(0,1) (14,2.5)--++(1,0) (14,3) rectangle ++(1,1) (14.5,3)--++(0,1) (14,3.5)--++(1,0) (14,18) rectangle ++(1,1) (14.5,18)--++(0,1) (14,18.5)--++(1,0) (14,19) rectangle ++(1,1) (14.5,19)--++(0,1) (14,19.5)--++(1,0) (14,20) rectangle ++(1,1) (14.5,20)--++(0,1) (14,20.5)--++(1,0) (15,2) rectangle ++(1,1) (15.5,2)--++(0,1) (15,2.5)--++(1,0) (15,3) rectangle ++(1,1) (15.5,3)--++(0,1) (15,3.5)--++(1,0) (15,18) rectangle ++(1,1) (15.5,18)--++(0,1) (15,18.5)--++(1,0) (15,19) rectangle ++(1,1) (15.5,19)--++(0,1) (15,19.5)--++(1,0) (15,20) rectangle ++(1,1) (15.5,20)--++(0,1) (15,20.5)--++(1,0) (15,21) rectangle ++(1,1) (15.5,21)--++(0,1) (15,21.5)--++(1,0);
\draw[navy!38,line width=.17pt] (15,22) rectangle ++(1,1) (15.5,22)--++(0,1) (15,22.5)--++(1,0) (16,2) rectangle ++(1,1) (16.5,2)--++(0,1) (16,2.5)--++(1,0) (16,3) rectangle ++(1,1) (16.5,3)--++(0,1) (16,3.5)--++(1,0) (16,22) rectangle ++(1,1) (16.5,22)--++(0,1) (16,22.5)--++(1,0) (16,23) rectangle ++(1,1) (16.5,23)--++(0,1) (16,23.5)--++(1,0) (16,24) rectangle ++(1,1) (16.5,24)--++(0,1) (16,24.5)--++(1,0) (17,2) rectangle ++(1,1) (17.5,2)--++(0,1) (17,2.5)--++(1,0) (17,3) rectangle ++(1,1) (17.5,3)--++(0,1) (17,3.5)--++(1,0) (17,22) rectangle ++(1,1) (17.5,22)--++(0,1) (17,22.5)--++(1,0) (17,23) rectangle ++(1,1) (17.5,23)--++(0,1) (17,23.5)--++(1,0) (17,24) rectangle ++(1,1) (17.5,24)--++(0,1) (17,24.5)--++(1,0) (17,25) rectangle ++(1,1) (17.5,25)--++(0,1) (17,25.5)--++(1,0);
\draw[navy!38,line width=.17pt] (17,26) rectangle ++(1,1) (17.5,26)--++(0,1) (17,26.5)--++(1,0) (18,2) rectangle ++(1,1) (18.5,2)--++(0,1) (18,2.5)--++(1,0) (18,3) rectangle ++(1,1) (18.5,3)--++(0,1) (18,3.5)--++(1,0) (18,24) rectangle ++(1,1) (18.5,24)--++(0,1) (18,24.5)--++(1,0) (18,25) rectangle ++(1,1) (18.5,25)--++(0,1) (18,25.5)--++(1,0) (18,26) rectangle ++(1,1) (18.5,26)--++(0,1) (18,26.5)--++(1,0) (19,2) rectangle ++(1,1) (19.5,2)--++(0,1) (19,2.5)--++(1,0) (19,3) rectangle ++(1,1) (19.5,3)--++(0,1) (19,3.5)--++(1,0) (19,24) rectangle ++(1,1) (19.5,24)--++(0,1) (19,24.5)--++(1,0) (19,25) rectangle ++(1,1) (19.5,25)--++(0,1) (19,25.5)--++(1,0) (20,2) rectangle ++(1,1) (20.5,2)--++(0,1) (20,2.5)--++(1,0) (20,3) rectangle ++(1,1) (20.5,3)--++(0,1) (20,3.5)--++(1,0);
\draw[navy!38,line width=.17pt] (20,20) rectangle ++(1,1) (20.5,20)--++(0,1) (20,20.5)--++(1,0) (20,21) rectangle ++(1,1) (20.5,21)--++(0,1) (20,21.5)--++(1,0) (20,22) rectangle ++(1,1) (20.5,22)--++(0,1) (20,22.5)--++(1,0) (20,23) rectangle ++(1,1) (20.5,23)--++(0,1) (20,23.5)--++(1,0) (20,24) rectangle ++(1,1) (20.5,24)--++(0,1) (20,24.5)--++(1,0) (21,2) rectangle ++(1,1) (21.5,2)--++(0,1) (21,2.5)--++(1,0) (21,3) rectangle ++(1,1) (21.5,3)--++(0,1) (21,3.5)--++(1,0) (21,20) rectangle ++(1,1) (21.5,20)--++(0,1) (21,20.5)--++(1,0) (21,21) rectangle ++(1,1) (21.5,21)--++(0,1) (21,21.5)--++(1,0) (21,22) rectangle ++(1,1) (21.5,22)--++(0,1) (21,22.5)--++(1,0) (22,2) rectangle ++(1,1) (22.5,2)--++(0,1) (22,2.5)--++(1,0) (22,3) rectangle ++(1,1) (22.5,3)--++(0,1) (22,3.5)--++(1,0);
\draw[navy!38,line width=.17pt] (22,18) rectangle ++(1,1) (22.5,18)--++(0,1) (22,18.5)--++(1,0) (22,19) rectangle ++(1,1) (22.5,19)--++(0,1) (22,19.5)--++(1,0) (22,20) rectangle ++(1,1) (22.5,20)--++(0,1) (22,20.5)--++(1,0) (22,21) rectangle ++(1,1) (22.5,21)--++(0,1) (22,21.5)--++(1,0) (23,2) rectangle ++(1,1) (23.5,2)--++(0,1) (23,2.5)--++(1,0) (23,3) rectangle ++(1,1) (23.5,3)--++(0,1) (23,3.5)--++(1,0) (23,18) rectangle ++(1,1) (23.5,18)--++(0,1) (23,18.5)--++(1,0) (23,19) rectangle ++(1,1) (23.5,19)--++(0,1) (23,19.5)--++(1,0) (23,20) rectangle ++(1,1) (23.5,20)--++(0,1) (23,20.5)--++(1,0) (24,2) rectangle ++(1,1) (24.5,2)--++(0,1) (24,2.5)--++(1,0) (24,3) rectangle ++(1,1) (24.5,3)--++(0,1) (24,3.5)--++(1,0) (24,16) rectangle ++(1,1) (24.5,16)--++(0,1) (24,16.5)--++(1,0);
\draw[navy!38,line width=.17pt] (24,17) rectangle ++(1,1) (24.5,17)--++(0,1) (24,17.5)--++(1,0) (24,18) rectangle ++(1,1) (24.5,18)--++(0,1) (24,18.5)--++(1,0) (25,2) rectangle ++(1,1) (25.5,2)--++(0,1) (25,2.5)--++(1,0) (25,3) rectangle ++(1,1) (25.5,3)--++(0,1) (25,3.5)--++(1,0) (25,16) rectangle ++(1,1) (25.5,16)--++(0,1) (25,16.5)--++(1,0) (25,17) rectangle ++(1,1) (25.5,17)--++(0,1) (25,17.5)--++(1,0) (26,2) rectangle ++(1,1) (26.5,2)--++(0,1) (26,2.5)--++(1,0) (26,3) rectangle ++(1,1) (26.5,3)--++(0,1) (26,3.5)--++(1,0) (26,14) rectangle ++(1,1) (26.5,14)--++(0,1) (26,14.5)--++(1,0) (26,15) rectangle ++(1,1) (26.5,15)--++(0,1) (26,15.5)--++(1,0) (26,16) rectangle ++(1,1) (26.5,16)--++(0,1) (26,16.5)--++(1,0) (27,2) rectangle ++(1,1) (27.5,2)--++(0,1) (27,2.5)--++(1,0);
\draw[navy!38,line width=.17pt] (27,3) rectangle ++(1,1) (27.5,3)--++(0,1) (27,3.5)--++(1,0) (27,14) rectangle ++(1,1) (27.5,14)--++(0,1) (27,14.5)--++(1,0) (28,2) rectangle ++(1,1) (28.5,2)--++(0,1) (28,2.5)--++(1,0) (28,3) rectangle ++(1,1) (28.5,3)--++(0,1) (28,3.5)--++(1,0) (28,10) rectangle ++(1,1) (28.5,10)--++(0,1) (28,10.5)--++(1,0) (28,11) rectangle ++(1,1) (28.5,11)--++(0,1) (28,11.5)--++(1,0) (28,12) rectangle ++(1,1) (28.5,12)--++(0,1) (28,12.5)--++(1,0) (28,13) rectangle ++(1,1) (28.5,13)--++(0,1) (28,13.5)--++(1,0) (29,2) rectangle ++(1,1) (29.5,2)--++(0,1) (29,2.5)--++(1,0) (29,3) rectangle ++(1,1) (29.5,3)--++(0,1) (29,3.5)--++(1,0) (29,10) rectangle ++(1,1) (29.5,10)--++(0,1) (29,10.5)--++(1,0) (29,11) rectangle ++(1,1) (29.5,11)--++(0,1) (29,11.5)--++(1,0);
\draw[navy!38,line width=.17pt] (29,12) rectangle ++(1,1) (29.5,12)--++(0,1) (29,12.5)--++(1,0) (30,2) rectangle ++(1,1) (30.5,2)--++(0,1) (30,2.5)--++(1,0) (30,3) rectangle ++(1,1) (30.5,3)--++(0,1) (30,3.5)--++(1,0) (30,8) rectangle ++(1,1) (30.5,8)--++(0,1) (30,8.5)--++(1,0) (30,9) rectangle ++(1,1) (30.5,9)--++(0,1) (30,9.5)--++(1,0) (30,10) rectangle ++(1,1) (30.5,10)--++(0,1) (30,10.5)--++(1,0) (31,2) rectangle ++(1,1) (31.5,2)--++(0,1) (31,2.5)--++(1,0) (31,3) rectangle ++(1,1) (31.5,3)--++(0,1) (31,3.5)--++(1,0) (31,8) rectangle ++(1,1) (31.5,8)--++(0,1) (31,8.5)--++(1,0) (31,9) rectangle ++(1,1) (31.5,9)--++(0,1) (31,9.5)--++(1,0) (32,2) rectangle ++(1,1) (32.5,2)--++(0,1) (32,2.5)--++(1,0) (32,3) rectangle ++(1,1) (32.5,3)--++(0,1) (32,3.5)--++(1,0);
\draw[navy!38,line width=.17pt] (32,6) rectangle ++(1,1) (32.5,6)--++(0,1) (32,6.5)--++(1,0) (32,7) rectangle ++(1,1) (32.5,7)--++(0,1) (32,7.5)--++(1,0) (32,8) rectangle ++(1,1) (32.5,8)--++(0,1) (32,8.5)--++(1,0) (33,2) rectangle ++(1,1) (33.5,2)--++(0,1) (33,2.5)--++(1,0) (33,3) rectangle ++(1,1) (33.5,3)--++(0,1) (33,3.5)--++(1,0) (33,6) rectangle ++(1,1) (33.5,6)--++(0,1) (33,6.5)--++(1,0) (33,7) rectangle ++(1,1) (33.5,7)--++(0,1) (33,7.5)--++(1,0) (34,2) rectangle ++(1,1) (34.5,2)--++(0,1) (34,2.5)--++(1,0) (34,3) rectangle ++(1,1) (34.5,3)--++(0,1) (34,3.5)--++(1,0) (34,4) rectangle ++(1,1) (34.5,4)--++(0,1) (34,4.5)--++(1,0) (34,5) rectangle ++(1,1) (34.5,5)--++(0,1) (34,5.5)--++(1,0) (35,2) rectangle ++(1,1) (35.5,2)--++(0,1) (35,2.5)--++(1,0);
\draw[navy!38,line width=.17pt] (35,3) rectangle ++(1,1) (35.5,3)--++(0,1) (35,3.5)--++(1,0) (35,4) rectangle ++(1,1) (35.5,4)--++(0,1) (35,4.5)--++(1,0) (36,2) rectangle ++(1,1) (36.5,2)--++(0,1) (36,2.5)--++(1,0) (36,3) rectangle ++(1,1) (36.5,3)--++(0,1) (36,3.5)--++(1,0);
\end{scope}
\begin{scope}[scale=0.23]
\draw[navy!57,line width=.24pt] (3,2) rectangle ++(1,1) (3.5,2)--++(0,1) (3,2.5)--++(1,0) (4,2) rectangle ++(1,1) (4.5,2)--++(0,1) (4,2.5)--++(1,0) (4,3) rectangle ++(1,1) (4.5,3)--++(0,1) (4,3.5)--++(1,0) (5,2) rectangle ++(1,1) (5.5,2)--++(0,1) (5,2.5)--++(1,0) (5,3) rectangle ++(1,1) (5.5,3)--++(0,1) (5,3.5)--++(1,0) (5,4) rectangle ++(1,1) (5.5,4)--++(0,1) (5,4.5)--++(1,0) (5,5) rectangle ++(1,1) (5.5,5)--++(0,1) (5,5.5)--++(1,0) (6,2) rectangle ++(1,1) (6.5,2)--++(0,1) (6,2.5)--++(1,0) (6,3) rectangle ++(1,1) (6.5,3)--++(0,1) (6,3.5)--++(1,0) (6,6) rectangle ++(1,1) (6.5,6)--++(0,1) (6,6.5)--++(1,0) (6,7) rectangle ++(1,1) (6.5,7)--++(0,1) (6,7.5)--++(1,0) (7,2) rectangle ++(1,1) (7.5,2)--++(0,1) (7,2.5)--++(1,0);
\draw[navy!57,line width=.24pt] (7,3) rectangle ++(1,1) (7.5,3)--++(0,1) (7,3.5)--++(1,0) (7,6) rectangle ++(1,1) (7.5,6)--++(0,1) (7,6.5)--++(1,0) (7,7) rectangle ++(1,1) (7.5,7)--++(0,1) (7,7.5)--++(1,0) (7,8) rectangle ++(1,1) (7.5,8)--++(0,1) (7,8.5)--++(1,0) (8,2) rectangle ++(1,1) (8.5,2)--++(0,1) (8,2.5)--++(1,0) (8,3) rectangle ++(1,1) (8.5,3)--++(0,1) (8,3.5)--++(1,0) (8,8) rectangle ++(1,1) (8.5,8)--++(0,1) (8,8.5)--++(1,0) (8,9) rectangle ++(1,1) (8.5,9)--++(0,1) (8,9.5)--++(1,0) (8,10) rectangle ++(1,1) (8.5,10)--++(0,1) (8,10.5)--++(1,0) (9,2) rectangle ++(1,1) (9.5,2)--++(0,1) (9,2.5)--++(1,0) (9,3) rectangle ++(1,1) (9.5,3)--++(0,1) (9,3.5)--++(1,0) (9,8) rectangle ++(1,1) (9.5,8)--++(0,1) (9,8.5)--++(1,0);
\draw[navy!57,line width=.24pt] (9,9) rectangle ++(1,1) (9.5,9)--++(0,1) (9,9.5)--++(1,0) (9,10) rectangle ++(1,1) (9.5,10)--++(0,1) (9,10.5)--++(1,0) (9,11) rectangle ++(1,1) (9.5,11)--++(0,1) (9,11.5)--++(1,0) (10,2) rectangle ++(1,1) (10.5,2)--++(0,1) (10,2.5)--++(1,0) (10,3) rectangle ++(1,1) (10.5,3)--++(0,1) (10,3.5)--++(1,0) (10,6) rectangle ++(1,1) (10.5,6)--++(0,1) (10,6.5)--++(1,0) (10,7) rectangle ++(1,1) (10.5,7)--++(0,1) (10,7.5)--++(1,0) (10,8) rectangle ++(1,1) (10.5,8)--++(0,1) (10,8.5)--++(1,0) (10,9) rectangle ++(1,1) (10.5,9)--++(0,1) (10,9.5)--++(1,0) (11,2) rectangle ++(1,1) (11.5,2)--++(0,1) (11,2.5)--++(1,0) (11,3) rectangle ++(1,1) (11.5,3)--++(0,1) (11,3.5)--++(1,0) (11,6) rectangle ++(1,1) (11.5,6)--++(0,1) (11,6.5)--++(1,0);
\draw[navy!57,line width=.24pt] (11,7) rectangle ++(1,1) (11.5,7)--++(0,1) (11,7.5)--++(1,0) (11,8) rectangle ++(1,1) (11.5,8)--++(0,1) (11,8.5)--++(1,0) (12,2) rectangle ++(1,1) (12.5,2)--++(0,1) (12,2.5)--++(1,0) (12,3) rectangle ++(1,1) (12.5,3)--++(0,1) (12,3.5)--++(1,0) (12,4) rectangle ++(1,1) (12.5,4)--++(0,1) (12,4.5)--++(1,0) (12,5) rectangle ++(1,1) (12.5,5)--++(0,1) (12,5.5)--++(1,0) (12,6) rectangle ++(1,1) (12.5,6)--++(0,1) (12,6.5)--++(1,0) (12,7) rectangle ++(1,1) (12.5,7)--++(0,1) (12,7.5)--++(1,0) (13,2) rectangle ++(1,1) (13.5,2)--++(0,1) (13,2.5)--++(1,0) (13,3) rectangle ++(1,1) (13.5,3)--++(0,1) (13,3.5)--++(1,0) (13,4) rectangle ++(1,1) (13.5,4)--++(0,1) (13,4.5)--++(1,0) (13,5) rectangle ++(1,1) (13.5,5)--++(0,1) (13,5.5)--++(1,0);
\draw[navy!57,line width=.24pt] (13,6) rectangle ++(1,1) (13.5,6)--++(0,1) (13,6.5)--++(1,0) (14,2) rectangle ++(1,1) (14.5,2)--++(0,1) (14,2.5)--++(1,0) (14,3) rectangle ++(1,1) (14.5,3)--++(0,1) (14,3.5)--++(1,0) (14,4) rectangle ++(1,1) (14.5,4)--++(0,1) (14,4.5)--++(1,0) (15,2) rectangle ++(1,1) (15.5,2)--++(0,1) (15,2.5)--++(1,0) (15,3) rectangle ++(1,1) (15.5,3)--++(0,1) (15,3.5)--++(1,0) (16,2) rectangle ++(1,1) (16.5,2)--++(0,1) (16,2.5)--++(1,0);
\end{scope}
\begin{scope}[scale=0.46]
\draw[navy!80,line width=.36pt] (3,2) rectangle ++(1,1) (3.5,2)--++(0,1) (3,2.5)--++(1,0) (4,2) rectangle ++(1,1) (4.5,2)--++(0,1) (4,2.5)--++(1,0) (4,3) rectangle ++(1,1) (4.5,3)--++(0,1) (4,3.5)--++(1,0) (5,2) rectangle ++(1,1) (5.5,2)--++(0,1) (5,2.5)--++(1,0);
\end{scope}
\end{scope}
\draw[sea,thick] (0,0)--(4.78,0)--(2.06,3.54)--cycle;
\filldraw[fill=rust!22,draw=rust,thick] (1.84,1.15) rectangle (2.07,1.38);
\node[navy] at (1.06,2.69) {$\Omega$};
\draw[navy,thin] (1.23,2.61)--(1.63,2.28);
\end{scope}
\draw[rust,->,thick] (-5.58,-.335)--(-2.01,-.335);
\begin{scope}[shift={(-1.80,-1.47)},scale=.198]
\filldraw[fill=rust!4,draw=rust,thick] (0,0) rectangle (16,16);
\fill[sea!30] (5,11)--(7.929,12.643)--(10,10)--(7.167,8.833)--cycle;
\draw[navy,line width=.46pt] (0,0)--(0,8) (0,0)--(6,6) (0,0)--(8,0) (0,8)--(0,16) (0,8)--(5,11) (0,8)--(6,6) (0,16)--(5,11) (0,16)--(8,16) (5,11)--(6,6) (5,11)--(8,16) (5,11)--(10,10) (6,6)--(8,0) (6,6)--(10,10) (6,6)--(11,5) (8,0)--(11,5) (8,0)--(16,0) (8,16)--(10,10) (8,16)--(16,16) (10,10)--(11,5) (10,10)--(16,8) (10,10)--(16,16) (11,5)--(16,0) (11,5)--(16,8) (16,0)--(16,8) (16,8)--(16,16);
\draw[sea,thick] (5,11)--(7.929,12.643)--(10,10)--(7.167,8.833)--cycle;
\draw[rust,thick] (5,11)--(10,10);
\foreach \p in {{(5,11)},{(10,10)},{(7.929,12.643)},{(7.167,8.833)}} \fill[navy] \p circle(1.3pt);
\draw[navy,|<->|] (0,-1.05)--(16,-1.05) node[midway,below] {$L$};
\end{scope}
\draw[sea,->,thick] (1.61,.39)--(2.85,.39);
\begin{scope}[shift={(5.40,.05)}]
\coordinate (l) at (-1.88,0);\coordinate (r) at (1.88,0);
\coordinate (t) at (0,1.62);\coordinate (b) at (0,-1.26);
\coordinate (m) at (0,1.10);\coordinate (n) at (0,-.82);
\filldraw[fill=sea!7,draw=navy,thick] (l)--(t)--(r)--(b)--cycle;
\fill[sea!19] (l)--(m)--(r)--(n)--cycle;
\draw[sea,thick] (t)--(b) (l)--(m)--(r)--(n)--cycle;
\draw[dashed,rust,thick] (l)--(r);
\foreach \p/\where/\w in {l/left/E_-,r/right/E_+,t/above/C_+,b/below/C_-}
{\fill[navy] (\p) circle(1.45pt) node[\where] {$\w$};}
\foreach \p/\y/\w in {m/1.49/M_+,n/-1.31/M_-}{
\fill[sea] (\p) circle(1.8pt);
\draw[sea,thin] (\p)--(-.89,\y) node[left] {$\w$};}
\end{scope}
\end{tikzpicture}
\caption{A triangular $\Omega$ with a schematic dyadic mesh, truncated near the boundary
(left). In one square of side $L$ we show the acute triangles and one
shaded diamond (center). Enlarging and rotating the diamond, we replace
the dashed edge by the seven segments through $M_\pm$ (right). The
distances from $M_\pm$ to $C_\pm$ are exaggerated.}\label{fig:scale}
\end{figure}
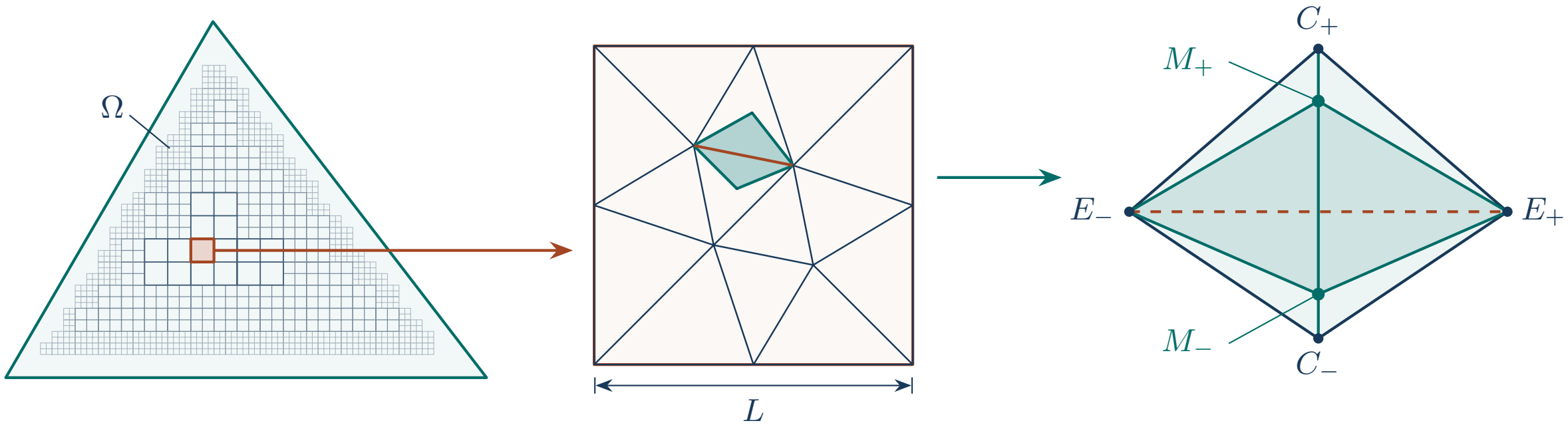

Let $\Omega,\beta,A$ be as in~\eqref{eq:domains} and let $(F,V)$ be
admissible as in~\eqref{eq:adm}. We want to construct a pair
$(\hat F,\hat V)$ satisfying
\[
\begin{aligned}
 \Omega=\R^2/\Z^2\quad &\Longrightarrow\quad
 \hat F(x+k)=\hat F(x),\quad \hat V(x+k)=\hat V(x)+\alpha k
 \qquad (x\in\R^2,\ k\in\Z^2),\\
 \Omega\subset\R^2\quad &\Longrightarrow\quad
 (\hat F,\hat V,\nabla\hat F)\big|_{\pa\Omega}
 =(F,V,\nabla F)\big|_{\pa\Omega}.
\end{aligned}
\]
We state the lemmas and sketch their proofs. Follow
Figure~\ref{fig:scale} from left to right. In each square we
triangulate, then replace each edge by seven segments. This gives
the folds of Lemma~\ref{lem:origami}. Lemmas~\ref{lem:axes}--\ref{lem:threebands}
round the folds and insert strips, leaving the two gaps in
Figure~\ref{fig:both}. Lemmas~\ref{lem:polygon} and~\ref{lem:both}
fill them. Lemmas~\ref{lem:improve} and~\ref{lem:assembly} give an
admissible pair in each gap and an exact pair elsewhere. We then
verify~\eqref{eq:change}, \eqref{eq:tips} and~\eqref{eq:table}.

\setcounter{secnumdepth}{3}
\subsubsection{From dyadic squares to an origami map}\label{secmesh}
We first specify the units in which the construction is the same at
every scale. For $p,v\in\R^2$, $c\in\R$ and $B^\top=-B$, the change
\begin{equation}\label{eq:gauge}
 (F,V)\longmapsto
 (F+p\cdot x+c,\,V+2pF+(p\otimes p)x+Bx+v)
\end{equation}
leaves $S$ unchanged. To center at $x_*$ choose the parameters
so that $F,\nabla F,V,\skw\nabla V$ vanish there. Apply the same
change to all pairs under comparison. With length unit $L$ and
slope unit $\beta(x_*)$ divide heights by $L\beta(x_*)$ and
vectors by $L\beta(x_*)^2$. We call these the centered units at $x_*$.
On the torus all constructions are on the lift, equivariant under
translations by $k\in\Z^2$ with the addition of $\alpha k$ to the vector.

\begin{lemma}[Exact interpolation]\label{lem:origami}
Let $\Omega,\beta,A,F,V$ be as above. If $\delta+C_\delta a_0$ is
sufficiently small, then there is a locally finite covering by
dyadic squares with disjoint interiors, with
$L\asymp a_0\beta(x)/A$ throughout each square of side $L$.
There is a conforming acute triangulation of these squares and,
by replacing each edge as in Figure~\ref{fig:diamond}, a second
triangulation into faces carrying a continuous pair $(G,Z)$,
affine and exact on every face, equal to $(F,V)$ at every vertex of
the acute triangulation.

Moreover, each square meets at most $C$ faces. Their angles are at
least $c$ and their side lengths are comparable to $L$. In centered
units at any point of the square, on these faces
\[
 |G|+|Z|+|\nabla G|+|\nabla Z|\le C,\qquad
 c\le |[\nabla G]|\le C\quad\text{across every common edge}.
\]
After rescaling, the faces and their neighbors are
$C(\delta+C_\delta a_0)$ perturbations in vertex positions of
finitely many fixed configurations.
\end{lemma}

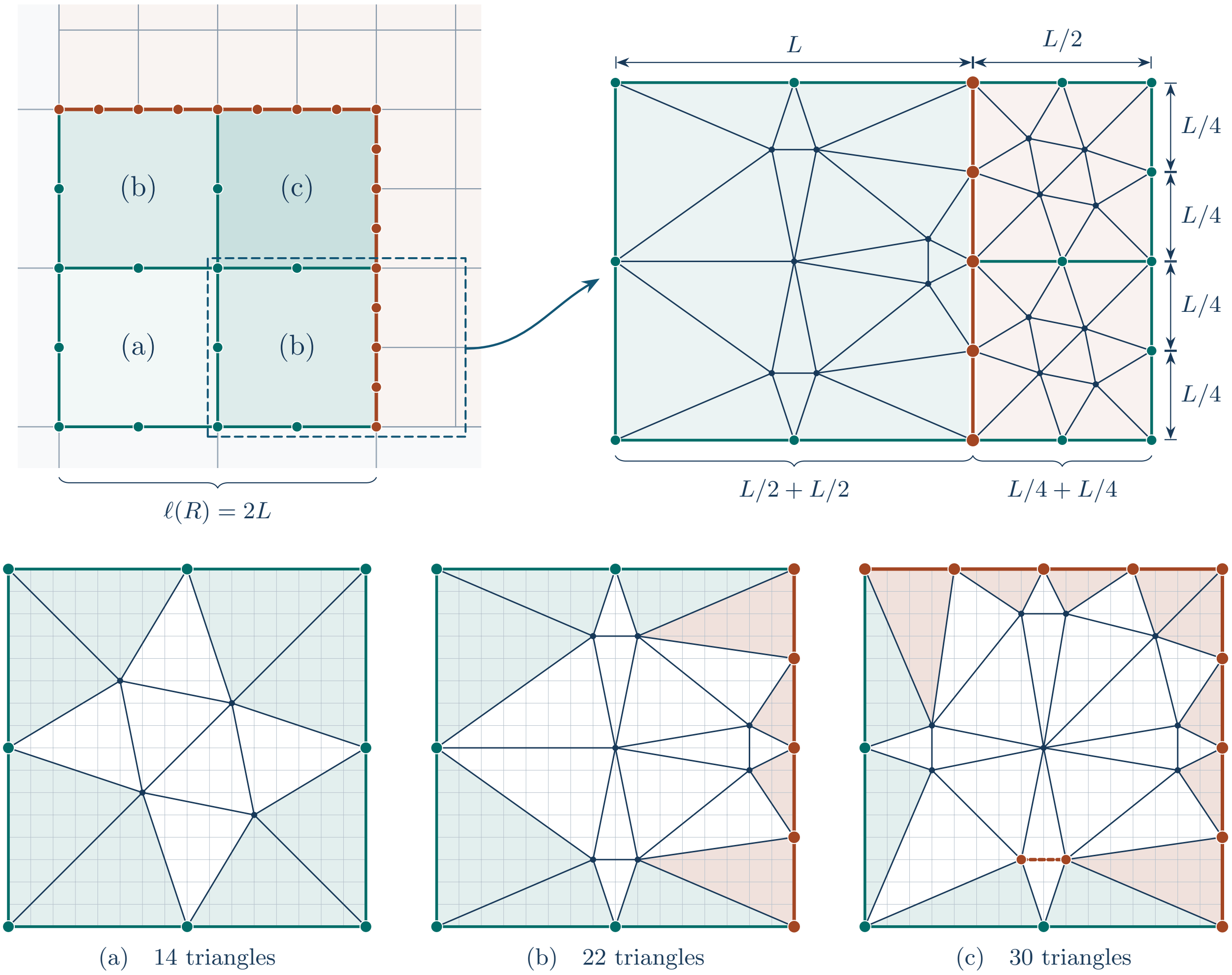
\begin{figure}[!ht]
\centering
\begin{tikzpicture}[font=\footnotesize,>=Stealth,line cap=round,line join=round,
  split/.style={sea,line width=1.05pt}, fine/.style={rust,line width=1.32pt},
  measure/.style={navy,line width=.42pt,|<->|},
  point/.style={circle,fill=#1,draw=white,line width=.38pt,inner sep=0pt,minimum size=4pt}]
\def\shadeNone{%
\fill[sea!11] (0,0)--(6,6)--(0,8)--cycle (0,0)--(8,0)--(6,6)--cycle (0,8)--(5,11)--(0,16)--cycle
  (0,16)--(5,11)--(8,16)--cycle (8,0)--(16,0)--(11,5)--cycle
  (8,16)--(10,10)--(16,16)--cycle (10,10)--(16,8)--(16,16)--cycle
  (11,5)--(16,0)--(16,8)--cycle;
}
\def\meshNone{%
\draw[navy,line width=.54pt] (0,0)--(6,6) (0,8)--(5,11) (0,8)--(6,6) (0,16)--(5,11) (5,11)--(6,6) (5,11)--(8,16)
  (5,11)--(10,10) (6,6)--(8,0) (6,6)--(10,10) (6,6)--(11,5) (8,0)--(11,5)
  (8,16)--(10,10) (10,10)--(11,5) (10,10)--(16,8) (10,10)--(16,16) (11,5)--(16,0)
  (11,5)--(16,8);
\foreach \p in {{(5,11)},{(6,6)},{(10,10)},{(11,5)}} \node[circle,fill=navy,inner sep=0pt,minimum size=2.35pt] at \p {};}
\def\shadeOne{%
\fill[sea!11] (0,16)--(7,13)--(8,16)--cycle (0,16)--(0,8)--(7,13)--cycle
  (8,16)--(9,13)--(16,16)--cycle (0,8)--(0,0)--(7,3)--cycle
  (7,3)--(0,0)--(8,0)--cycle (9,3)--(8,0)--(16,0)--cycle;
\fill[rust!16] (16,16)--(9,13)--(16,12)--cycle (16,12)--(14,9)--(16,8)--cycle
  (16,8)--(14,7)--(16,4)--cycle (16,4)--(9,3)--(16,0)--cycle;
}
\def\meshOne{%
\draw[navy,line width=.54pt] (0,16)--(7,13) (8,16)--(7,13) (8,16)--(9,13) (16,16)--(9,13) (7,13)--(9,13)
  (7,13)--(0,8) (7,13)--(8,8) (9,13)--(16,12) (9,13)--(14,9) (9,13)--(8,8)
  (16,12)--(14,9) (14,9)--(8,8) (14,9)--(16,8) (14,9)--(14,7) (0,8)--(8,8)
  (0,8)--(7,3) (8,8)--(14,7) (8,8)--(7,3) (8,8)--(9,3) (16,8)--(14,7) (14,7)--(16,4)
  (14,7)--(9,3) (16,4)--(9,3) (7,3)--(9,3) (7,3)--(0,0) (7,3)--(8,0) (9,3)--(8,0)
  (9,3)--(16,0);
\foreach \p in {{(7,13)},{(9,13)},{(14,9)},{(8,8)},{(14,7)},{(7,3)},{(9,3)}} \node[circle,fill=navy,inner sep=0pt,minimum size=2.35pt] at \p {};}
\def\shadeTwo{%
\fill[sea!11] (0,0)--(3,7)--(0,8)--cycle (0,0)--(8,0)--(7,3)--cycle (0,8)--(3,9)--(0,16)--cycle
  (8,0)--(16,0)--(9,3)--cycle;
\fill[rust!16] (0,16)--(3,9)--(4,16)--cycle (4,16)--(7,14)--(8,16)--cycle
  (8,16)--(9,14)--(12,16)--cycle (9,3)--(16,0)--(16,4)--cycle
  (12,16)--(13,13)--(16,16)--cycle (13,13)--(16,12)--(16,16)--cycle
  (14,7)--(16,4)--(16,8)--cycle (14,9)--(16,8)--(16,12)--cycle;
}
\def\meshTwo{%
\draw[navy,line width=.54pt] (0,0)--(3,7) (0,0)--(7,3) (0,8)--(3,7) (0,8)--(3,9) (0,16)--(3,9) (3,7)--(3,9)
  (3,7)--(7,3) (3,7)--(8,8) (3,9)--(4,16) (3,9)--(7,14) (3,9)--(8,8) (4,16)--(7,14)
  (7,3)--(8,0) (7,3)--(8,8) (7,3)--(9,3) (7,14)--(8,8) (7,14)--(8,16) (7,14)--(9,14)
  (8,0)--(9,3) (8,8)--(9,3) (8,8)--(9,14) (8,8)--(13,13) (8,8)--(14,7) (8,8)--(14,9)
  (8,16)--(9,14) (9,3)--(14,7) (9,3)--(16,0) (9,3)--(16,4) (9,14)--(12,16)
  (9,14)--(13,13) (12,16)--(13,13) (13,13)--(14,9) (13,13)--(16,12) (13,13)--(16,16)
  (14,7)--(14,9) (14,7)--(16,4) (14,7)--(16,8) (14,9)--(16,8) (14,9)--(16,12);
\foreach \p in {{(3,7)},{(3,9)},{(7,3)},{(7,14)},{(8,8)},{(9,3)},{(9,14)},{(13,13)},{(14,7)},{(14,9)}} \node[circle,fill=navy,inner sep=0pt,minimum size=2.35pt] at \p {};}

\begin{scope}[shift={(.68,6.71)},scale=2.13]
\begin{scope}
\clip (-.26,-.26) rectangle (2.66,2.66);
\fill[navy!3] (-1,-1) rectangle (3,3);
\draw[navy!44,line width=.5pt] (-1,-1) grid[step=1] (3,3);
\fill[rust!6] (0,2) rectangle (3,3) (2,0) rectangle (3,2);
\draw[navy!52,line width=.42pt] (0,2) grid[step=.5] (3,3) (2,0) grid[step=.5] (3,2);
\fill[sea!5] (0,0) rectangle (2,2);
\fill[sea!13] (1,0) rectangle (2,1) (0,1) rectangle (1,2);
\fill[sea!21] (1,1) rectangle (2,2);
\draw[split] (0,2)--(0,0)--(2,0) (0,1)--(2,1) (1,0)--(1,2);
\draw[fine] (0,2)--(2,2)--(2,0);
\foreach \x in {0,.5,1,1.5}{
 \node[point=sea] at (\x,0) {};
 \node[point=sea] at (\x,1) {};
 \node[point=sea] at (0,\x) {};
 \node[point=sea] at (1,\x) {};}
\foreach \x in {0,.25,...,2}{
 \node[point=rust] at (\x,2) {};
 \node[point=rust] at (2,\x) {};}
\end{scope}
\foreach \x/\y/\s in {.5/.5/a,1.5/.5/b,.5/1.5/b,1.5/1.5/c}{
 \node[navy,font=\normalsize] at (\x,\y) {(\s)};}
\draw[navy,decorate,decoration={brace,mirror,amplitude=4pt}] (0,-.32)--(2,-.32)
 node[midway,below=5pt] {$\ell(R)=2L$};
\draw[linkblue,densely dashed,line width=.76pt] (.9375,-.0625) rectangle (2.5625,1.0625);
\end{scope}
\draw[linkblue,->,line width=.85pt] (6.14,7.76) to[out=0,in=210] (7.94,8.70);
\begin{scope}[shift={(8.15,6.53)},scale=.30]
\fill[sea!8] (0,0) rectangle (16,16);
\fill[rust!7] (16,0) rectangle (24,16);
\meshOne
\foreach \y in {0,8}{
 \begin{scope}[shift={(16,\y)},scale=.5]
 \meshNone
 \end{scope}}
\draw[split] (0,0) rectangle (24,16) (16,8)--(24,8);
\foreach \x in {0,8,20,24}{
 \node[point=sea] at (\x,0) {};
 \node[point=sea] at (\x,16) {};}
\foreach \p in {{(0,8)},{(20,8)},{(24,4)},{(24,8)},{(24,12)}} \node[point=sea] at \p {};
\draw[white,line width=3pt] (16,0)--(16,16);
\draw[fine] (16,0)--(16,16);
\foreach \y in {0,4,...,16} \node[point=rust,minimum size=5.1pt] at (16,\y) {};
\draw[measure] (0,16.9)--(16,16.9) node[midway,above] {$L$};
\draw[measure] (16,16.9)--(24,16.9) node[midway,above] {$L/2$};
\foreach \y in {0,4,8,12}
 \draw[measure] (24.85,\y)--++(0,4) node[midway,right] {$L/4$};
\draw[navy,decorate,decoration={brace,mirror,amplitude=4pt}] (0,-.7)--(16,-.7)
 node[midway,below=5pt] {$L/2+L/2$};
\draw[navy,decorate,decoration={brace,mirror,amplitude=4pt}] (16,-.7)--(24,-.7)
 node[midway,below=5pt] {$L/4+L/4$};
\end{scope}
\foreach \x/\i/\s/\num in {0/0/a/14,5.75/1/b/22,11.5/2/c/30}{
 \begin{scope}[shift={(\x,0)},scale=.30]
 \ifcase\i\shadeNone\or\shadeOne\or\shadeTwo\fi
 \draw[navy!31,line width=.16pt] (0,0) grid[step=1] (16,16);
 \ifcase\i\meshNone\or\meshOne\or\meshTwo\fi
 \draw[split] (0,0) rectangle (16,16);
 \foreach \p in {{(0,0)},{(0,8)},{(0,16)},{(8,0)},{(8,16)},{(16,0)},{(16,8)},{(16,16)}}
   \node[point=sea,minimum size=4.5pt] at \p {};
 \ifnum\i>0
   \draw[fine] (16,0)--(16,16);
   \foreach \y in {0,4,...,16} \node[point=rust,minimum size=4.8pt] at (16,\y) {};
 \fi
 \ifnum\i>1
   \draw[white,line width=2.3pt] (7,3)--(9,3);
   \draw[rust,line width=1.3pt,dash pattern=on 2pt off 1.4pt] (7,3)--(9,3);
   \foreach \u in {7,9} \node[point=rust] at (\u,3) {};
   \draw[fine] (0,16)--(16,16);
   \foreach \t in {0,4,...,16} \node[point=rust,minimum size=4.8pt] at (\t,16) {};
 \fi
 \node[navy,below=4pt] at (8,0) {(\s)\quad $\num$ triangles};
 \end{scope}}
\end{tikzpicture}
\caption{The square $R$ at the upper left contains all three cases. The
sides facing smaller squares are marked in orange. On the right, the four
segments of length $L/4$ on one side of (b) match the two bisected sides
opposite them. Below, the three acute triangulations on a grid of spacing $L/16$.}\label{fig:quarters}
\end{figure}

The pair is an \emph{origami map} in the $(F,V)$ variables. Indeed,
on each face the map $Y\circ X^{-1}$ of~\eqref{eq:paircoordinates}
is an affine isometry by~\eqref{eq:pairdefect}. We call the common
edges of the faces \emph{creases}.

\para{The squares in Figure~\ref{fig:quarters}.}
Quarter each maximal closed dyadic square $R\subset\Omega$ of side
at most $a_0\min_R\beta/A$. Its parent fails the test, so on $R$
we have $2L\le a_0\beta/A\le(4+Ca_0)L$, where $2L$ is the side of
$R$. Touching squares thus differ in size by at most a factor two.
Each quarter has two adjacent sides facing other quarters of $R$.
Divide a side facing smaller squares into four equal parts and
bisect the others. This gives the three templates in Figure~\ref{fig:quarters}. In units
of $L/16$ the minimum of $(q-p)\cdot(r-p)$ over the corners $p$ of
triangles $pqr$ is $10,1,1$, respectively.

\para{The diamond in Figure~\ref{fig:diamond}.}
After centering, \eqref{eq:adm} gives $|\nabla F|\le Ca_0$ and
$|\nabla V-\mathrm{Id}_2|\le C(\delta+C_\delta a_0)$ by differentiating
$\sym\nabla V=S+\nabla F\otimes\nabla F$. Consider first the model
$(F,V)=(0,\mathrm{id}_2)$. Following~\cite[Section~4]{ContiMaggi2008},
we enforce on each segment $xy$ the identity
\[
 (y-x)\cdot(Z(y)-Z(x))=(G(y)-G(x))^2 .
\]
On a triangle the three identities give exactness since a quadratic
form vanishing in three distinct directions vanishes identically.
Join each circumcenter $C_\pm$ to its vertices and take
$(G,Z)(C_\pm)=(R_\pm,C_\pm)$, where $R_\pm$ is the circumradius.
This works on the radii, but fails on $E_-E_+$. In the center panel,
with $E_\pm=(\pm a,0)$ and $C_\pm=(0,\pm r_\pm)$, set
\[
 R_\pm=\sqrt{a^2+r_\pm^2},\qquad
 M_\pm=\Big(0,\pm\frac{2ar_\pm}{R_\pm+a}\Big),\qquad
 (G,Z)(M_\pm)=(a,0).
\]
The seven new segments satisfy the identity. For $C_\pm M_\pm$
use $r_\pm(r_\pm-|M_\pm|)=(R_\pm-a)^2$.

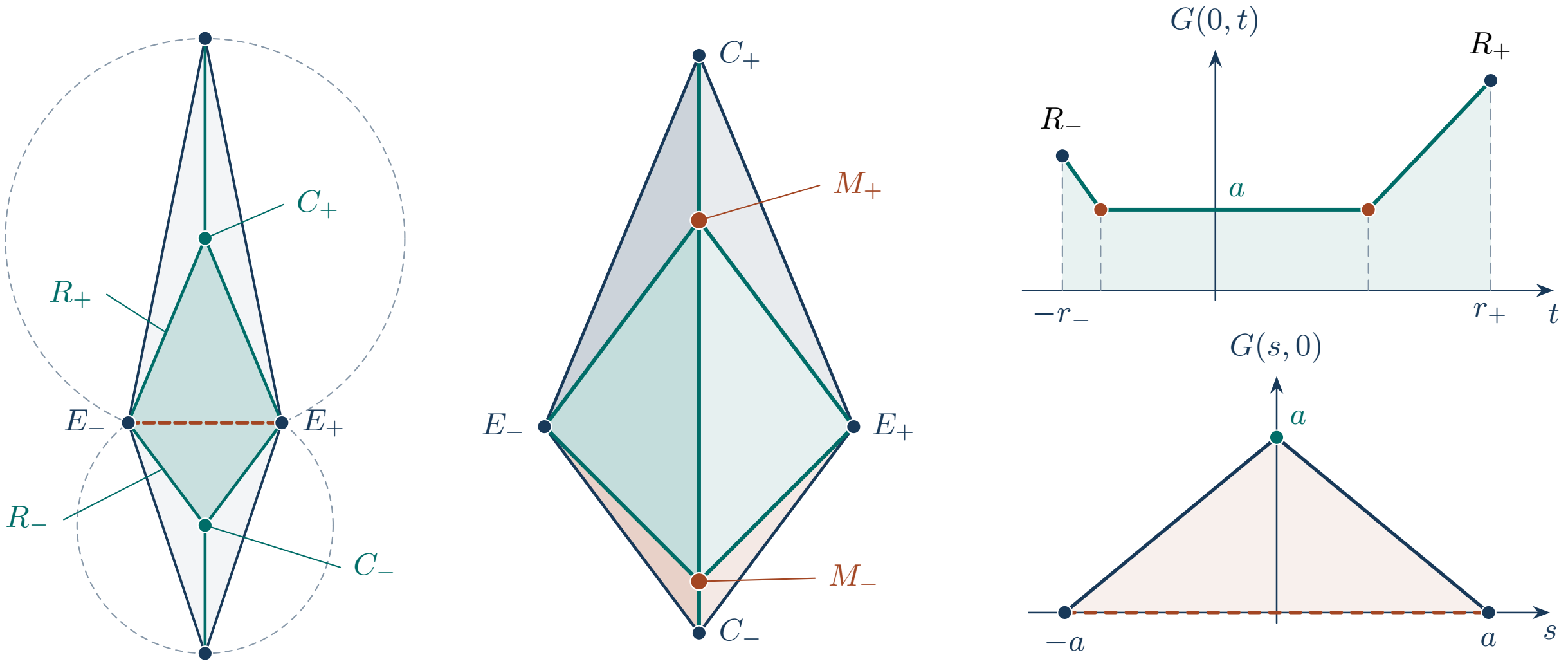
\begin{figure}[!ht]
\centering
\begin{tikzpicture}[font=\footnotesize,>=Stealth,line join=round,line cap=round,
  vertex/.style={circle,draw=white,fill=#1,inner sep=0pt,minimum size=4.2pt,line width=.42pt},
  axis/.style={navy,->,line width=.48pt},
  guide/.style={navy!54,densely dashed,thin},
  ridge/.style={sea,line width=1.13pt}]
\begin{scope}[shift={(2.15,0)},scale=.79]
\coordinate (en) at (-1,0); \coordinate (ep) at (1,0);
\coordinate (cp) at (0,2.4); \coordinate (cn) at (0,{-4/3});
\coordinate (p) at (0,5); \coordinate (q) at (0,-3);
\draw[navy!52,dash pattern=on 2pt off 1.65pt] (cp) circle[radius=2.6] (cn) circle[radius=5/3];
\fill[navy!5] (en)--(p)--(ep)--(q)--cycle;
\fill[sea!21] (en)--(cp)--(ep)--(cn)--cycle;
\draw[navy,line width=.72pt] (en)--(p)--(ep)--(q)--cycle;
\draw[sea,line width=.86pt] (en)--(cp)--(ep)--(cn)--cycle (cp)--(p) (cn)--(q);
\draw[rust,line width=1.05pt,dash pattern=on 3pt off 1.55pt] (en)--(ep);
\foreach \z in {p,q,en,ep} \node[vertex=navy] at (\z) {};
\foreach \z in {cp,cn} \node[vertex=sea] at (\z) {};
\node[left=2pt,navy] at (en) {$E_-$}; \node[right=2pt,navy] at (ep) {$E_+$};
\draw[sea,thin] (cp)--(1.02,2.84) node[right] {$C_+$};
\draw[sea,thin] (cn)--(1.76,-1.88) node[right] {$C_-$};
\draw[sea,thin] ($(cp)!.51!(en)$)--(-1.28,1.67) node[left] {$R_+$};
\draw[sea,thin] ($(cn)!.55!(en)$)--(-1.84,-1.26) node[left] {$R_-$};
\end{scope}
\begin{scope}[shift={(7.23,-.04)},scale=1.59]
\coordinate (en) at (-1,0); \coordinate (ep) at (1,0);
\coordinate (cp) at (0,2.4); \coordinate (cn) at (0,{-4/3});
\coordinate (mp) at (0,{4/3}); \coordinate (mn) at (0,-1);
\fill[navy!22] (en)--(cp)--(mp)--cycle;
\fill[navy!10] (ep)--(cp)--(mp)--cycle;
\fill[sea!23] (en)--(mp)--(mn)--cycle;
\fill[sea!10] (ep)--(mp)--(mn)--cycle;
\fill[rust!25] (en)--(cn)--(mn)--cycle;
\fill[rust!12] (ep)--(cn)--(mn)--cycle;
\draw[navy,line width=.87pt] (en)--(cp)--(ep)--(cn)--cycle;
\draw[ridge] (en)--(mp)--(ep)--(mn)--cycle (cp)--(mp)--(mn)--(cn);
\foreach \z in {en,ep,cp,cn} \node[vertex=navy] at (\z) {};
\foreach \z in {mp,mn} \node[vertex=rust,minimum size=5.1pt] at (\z) {};
\node[navy,left=1.5pt] at (en) {$E_-$}; \node[navy,right=1.5pt] at (ep) {$E_+$};
\node[navy,right=2pt] at (cp) {$C_+$}; \node[navy,right=2pt] at (cn) {$C_-$};
\draw[rust,thin] (mp)--(.78,1.56) node[right] {$M_+$};
\draw[rust,thin] (mn)--(.75,-.98) node[right] {$M_-$};
\end{scope}
\begin{scope}[shift={(12.54,1.36)},x=1.18cm,y=.83cm]
\fill[sea!9] ({-4/3},0)--({-4/3},{5/3})--(-1,1)--({4/3},1)--(2.4,2.6)--(2.4,0)--cycle;
\draw[axis] (-1.68,0)--(2.95,0) node[below] {$t$};
\draw[axis] (0,-.12)--(0,2.98) node[above] {$G(0,t)$};
\draw[guide] ({-4/3},0)--({-4/3},{5/3}) (-1,0)--(-1,1)
  ({4/3},0)--({4/3},1) (2.4,0)--(2.4,2.6);
\draw[ridge] ({-4/3},{5/3})--(-1,1)--({4/3},1)--(2.4,2.6);
\node[vertex=navy,label=above:$R_-$] at ({-4/3},{5/3}) {};
\node[vertex=navy,label=above:$R_+$] at (2.4,2.6) {};
\foreach \t in {-1,4/3} \node[vertex=rust] at ({\t},1) {};
\node[below,navy] at ({-4/3},0) {$-r_-$};
\node[below,navy] at (2.4,0) {$r_+$};
\node[above right,sea] at (0,1) {$a$};
\end{scope}
\begin{scope}[shift={(13.17,-1.95)},x=2.18cm,y=1.80cm]
\fill[rust!8] (-1,0)--(0,1)--(1,0)--cycle;
\draw[axis] (-1.17,0)--(1.29,0) node[below] {$s$};
\draw[axis] (0,-.06)--(0,1.35) node[above] {$G(s,0)$};
\draw[rust,dashed,line width=.98pt] (-1,0)--(1,0);
\draw[navy,line width=1.02pt] (-1,0)--(0,1)--(1,0);
\foreach \s in {-1,1} \node[vertex=navy] at (\s,0) {};
\node[vertex=sea] at (0,1) {};
\node[navy,below=2pt] at (-1,0) {$-a$}; \node[navy,below=2pt] at (1,0) {$a$};
\node[sea,above right] at (0,1) {$a$};
\end{scope}
\end{tikzpicture}
\caption{The dashed edge in Figure~\ref{fig:quarters}(c) joins $(7,3)$ to
$(9,3)$ in grid units from the lower left corner. Left, four radii
bound the shaded diamond around this edge.
Center, seven new segments divide it into six faces. On the right,
$G(0,t)=a$ between $M_-$ and $M_+$, while $G(s,0)=a-|s|$ on the old edge.}\label{fig:diamond}
\end{figure}

\medskip
The implicit function theorem first determines the three values at
each center from the three radii. Then the seven equations together with
$G(M_+)-G(M_-)=\nabla F(0)\cdot(M_+-M_-)$ determine the six values
and two ordinates at $M_\pm$. Indeed, in the homogeneous linearization
the two height variations coincide, as do the two vertical vector
variations. The equations to $E_\pm$ give
$\dot Z_1(M_\pm)=0$ and $\pm|M_\pm|\dot Z_2(M_\pm)=2a\dot G(M_\pm)$.
Thus all six vanish, and the two center links fix the ordinates.
Uniqueness and~\eqref{eq:gauge} make neighboring choices consistent.
The four model slopes in the upper half are
$(-1,b),(1,b),(1,0),(-1,0)$ with $b=(R_++a)/r_+$.
Across a radius both inward normal derivatives are strictly negative.
This gives nonzero jumps also between diamonds, uniformly by finiteness.

\subsubsection{Dividing a face into sectors}\label{sec:sectors}
\begin{figure}[!htb]\centering
\begin{tikzpicture}[scale=.80,font=\footnotesize,line join=round]

\coordinate (p0) at (0.00000,0.00000);
\coordinate (p1) at (0.98505,0.00000);
\coordinate (p2) at (2.41787,0.00000);
\coordinate (p3) at (3.78005,0.00000);
\coordinate (p4) at (4.94030,0.00000);
\coordinate (p5) at (6.00000,0.00000);
\coordinate (p6) at (5.22438,0.99573);
\coordinate (p7) at (4.45607,1.98207);
\coordinate (p8) at (3.71277,2.93631);
\coordinate (p9) at (2.99631,3.85609);
\coordinate (p10) at (2.30000,4.75000);
\coordinate (p11) at (1.65744,3.42298);
\coordinate (p12) at (1.24807,2.57754);
\coordinate (p13) at (0.63790,1.31740);
\coordinate (o0) at (0.49253,0.57465);
\coordinate (o1) at (1.70146,0.89322);
\coordinate (o2) at (3.09896,1.33862);
\coordinate (o3) at (2.90367,1.53944);
\coordinate (o4) at (2.64076,1.65538);
\coordinate (o5) at (2.07577,1.39896);
\coordinate (o6) at (4.36018,0.70390);
\coordinate (o7) at (4.17580,0.97134);
\coordinate (o8) at (5.47015,0.38722);
\coordinate (o9) at (2.59658,2.80579);
\coordinate (o10) at (2.52024,2.48337);
\coordinate (o11) at (2.22010,3.96961);
\fill[sitecolor!25] (p2)--(p8)--(p7)--cycle;
\draw[line width=1pt,gridcolor] (p0)--(p5)--(p10)--cycle;
\draw[gridcolor!75,dashed,thin] (p1)--(p13);
\draw[gridcolor!75,dashed,thin] (p2)--(p13);
\draw[gridcolor!75,dashed,thin] (p2)--(p7);
\draw[gridcolor!75,dashed,thin] (p3)--(p7);
\draw[gridcolor,dashed,line width=.7pt] (p2)--(p8);
\draw[gridcolor!75,dashed,thin] (p2)--(p12);
\draw[gridcolor!75,dashed,thin] (p8)--(p12);
\draw[gridcolor!75,dashed,thin] (p3)--(p6);
\draw[gridcolor!75,dashed,thin] (p4)--(p6);
\draw[gridcolor!75,dashed,thin] (p8)--(p11);
\draw[gridcolor!75,dashed,thin] (p9)--(p11);
\draw[dualcolor,line width=.9pt] (o0)--($(p0)!.5!(p1)$);
\draw[dualcolor,line width=.9pt] (o0)--($(p0)!.5!(p13)$);
\draw[dualcolor,line width=.9pt] (o0)--(o1);
\draw[dualcolor,line width=.9pt] (o1)--($(p1)!.5!(p2)$);
\draw[dualcolor,line width=.9pt] (o1)--(o5);
\draw[dualcolor,line width=.9pt] (o2)--($(p2)!.5!(p3)$);
\draw[dualcolor,line width=.9pt] (o2)--(o3);
\draw[dualcolor,line width=.9pt] (o2)--(o7);
\draw[dualcolor,line width=1.6pt] (o3)--(o4);
\draw[dualcolor,line width=.9pt] (o3)--($(p7)!.5!(p8)$);
\draw[dualcolor,line width=.9pt] (o4)--(o5);
\draw[dualcolor,line width=.9pt] (o4)--(o10);
\draw[dualcolor,line width=.9pt] (o5)--($(p12)!.5!(p13)$);
\draw[dualcolor,line width=.9pt] (o6)--($(p3)!.5!(p4)$);
\draw[dualcolor,line width=.9pt] (o6)--(o7);
\draw[dualcolor,line width=.9pt] (o6)--(o8);
\draw[dualcolor,line width=.9pt] (o7)--($(p6)!.5!(p7)$);
\draw[dualcolor,line width=.9pt] (o8)--($(p4)!.5!(p5)$);
\draw[dualcolor,line width=.9pt] (o8)--($(p5)!.5!(p6)$);
\draw[dualcolor,line width=.9pt] (o9)--($(p8)!.5!(p9)$);
\draw[dualcolor,line width=.9pt] (o9)--(o10);
\draw[dualcolor,line width=.9pt] (o9)--(o11);
\draw[dualcolor,line width=.9pt] (o10)--($(p11)!.5!(p12)$);
\draw[dualcolor,line width=.9pt] (o11)--($(p9)!.5!(p10)$);
\draw[dualcolor,line width=.9pt] (o11)--($(p10)!.5!(p11)$);
\foreach \i in {0,...,13} \fill[sitecolor] (p\i) circle(1.7pt);
\foreach \i in {0,...,11} \fill[dualcolor] (o\i) circle(1.35pt);
\node[below] at (p2) {$x_i$};
\node[above right] at (p8) {$x_\ell$};
\node[right] at (p7) {$x_m$};
\fill[dualcolor] (o3) circle(1.95pt);
\draw[dualcolor,thin,-{Latex[length=1.3mm]},shorten >=2pt] (2.03,1.98) node[left,inner sep=.6pt] {$O_T^0$}--(o3);

\end{tikzpicture}\hfill
\begin{tikzpicture}[scale=.96,font=\footnotesize,line join=round]
\draw[gridcolor,line width=.9pt] (-1.75,0)--(1.75,0);
\draw[gridcolor!60,dashed] (0,-1.47)--(0,1.67);
\draw[dualcolor,line width=.9pt] (-.42,1.68)--(.45,0)--(1.02,-1.30);
\draw[gridcolor!70,thin,-{Latex[length=1.4mm]}] (0,1.52)--(-.42,1.68);
\draw[gridcolor!70,thin,-{Latex[length=1.4mm]}] (0,-1.47)--(1.02,-1.30);
\foreach \x/\y/\s/\w in {0/1.52/above right/+,0/-1.47/below/-}
 \fill[gridcolor] (\x,\y) circle(1.35pt) node[\s] {$O^0_{\w}$};
\foreach \x/\y/\s/\w in {-.42/1.68/left/+,1.02/-1.30/right/-}
 \fill[dualcolor] (\x,\y) circle(1.45pt) node[\s] {$O_{\w}$};
\fill[sitecolor] (-1.75,0) circle(1.8pt) node[below] {$x_i$};
\fill[sitecolor] (1.75,0) circle(1.8pt) node[below] {$x_\ell$};
\fill[gridcolor] (0,0) circle(1.35pt);
\fill[dualcolor] (.45,0) circle(1.65pt) node[above right] {$(m_e,0)$};
\draw[gridcolor,-{Latex[length=1.4mm]}] (-1.4,.28)--(-.66,.28) node[midway,above] {$t_e$};
\draw[gridcolor,-{Latex[length=1.4mm]}] (-1.4,.28)--(-1.4,1.02) node[midway,left] {$n_e$};
\end{tikzpicture}\hfill
\begin{tikzpicture}[scale=1.03,font=\footnotesize,line join=round]
\coordinate (o) at (0,0);
\foreach \i/\a/\r in {1/-52/1.68,2/15/1.56,3/81/1.38,4/152/1.66,5/218/1.72}
 \coordinate (v\i) at (\a:\r);
\fill[sitecolor!15] (o)--(v2)--(v3)--cycle;
\fill[gridcolor!7] (o)--(v1)--(v2)--cycle;
\draw[gridcolor] (v1)--(v2)--(v3)--(v4)--(v5)--cycle;
\foreach \i in {1,...,5}{
 \draw[gridcolor] (o)--(v\i);
 \fill[sitecolor] (v\i) circle(1.6pt);
}
\fill[sitecolor] (o) circle(1.7pt) node[left] {$x_i$};
\node[right] at (v2) {$x_{\ell_j}$};
\node[above] at (v3) {$x_{\ell_{j+1}}$};
\node[below] at (v1) {$x_{\ell_{j-1}}$};
\node at (.53,.66) {$T_j$};
\node at (.89,-.30) {$T_{j-1}$};
\draw[dualcolor,-{Latex[length=1.6mm]}] (175:.57) arc (175:237:.57);
\end{tikzpicture}
\caption{Left, the sectors are separated by the red lines. The circumcenter $O_T^0$ of the shaded triangle $T$
lies outside $T$ and the dual segment misses $[x_i,x_\ell]$.
Center, the two triple points move from $O_\pm^0$ to $O_\pm$ and the cut moves by
$m_e$ along the edge $e$ with tangent $t_e$ and normal $n_e$ (displacements
exaggerated). Right, cyclic order of the triangles $T_j$ around $x_i$.}\label{figmesh}
\end{figure}
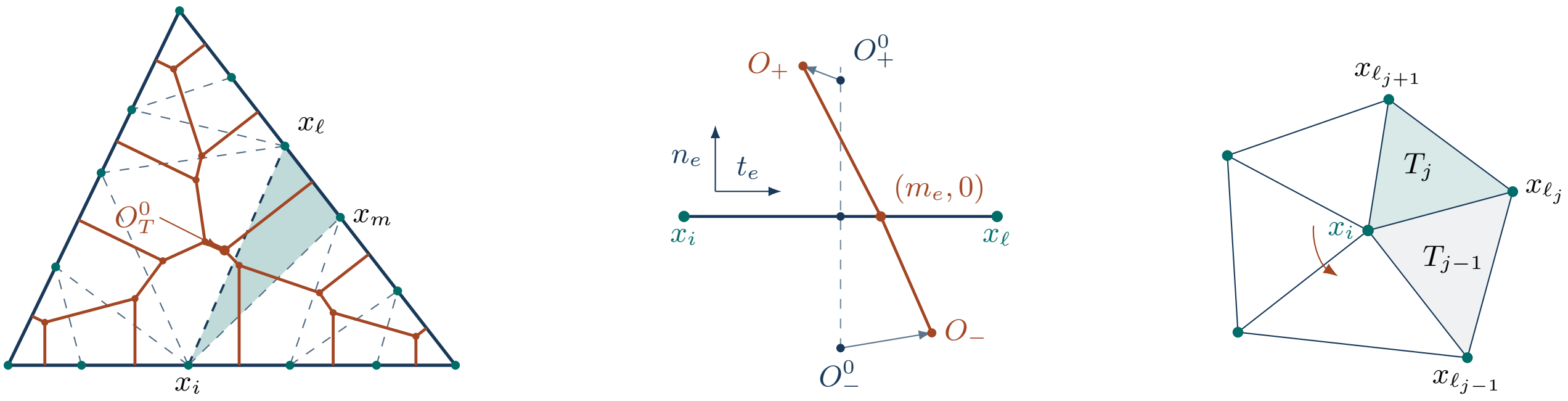

To round a crease of unit length by two cones of maximal width
$\rho$, we need a slope of order $\rho$ along its center line.
By $\pa_1 V_1=|\pa_1F|^2$ this costs a vector increment of order
$\rho^2$. We obtain it by moving the two sectors facing one another
across a red segment in Figure~\ref{figmesh}.

\medskip
Mark the vertices of each face and subdivide its sides at further
points $x_i$, using common subdivisions on shared sides. For now
index distinct marks only. In each face the sector of $x_i$ consists
of the points nearer to $x_i$ than to any other mark of the face.
Let $T$ denote a triangle of the Delaunay triangulation of these
marks and $O_T^0$ its circumcenter. The dual graph consists of the
segments joining adjacent centers within a face and the segments
joining centers to the midpoints of the corresponding crease
intervals. A Delaunay edge $e=[x_i,x_\ell]$ has length $\ell_e$,
unit tangent $t_e$ from $x_i$ to $x_\ell$ and normal $n_e=Jt_e$,
where $J$ is the positive quarter turn. Recall $L_i=a_0\beta(x_i)/A$.

\begin{lemma}[Sectors and strip axes]\label{lem:axes}
Let $(G,Z)$ be the interpolation of Lemma~\ref{lem:origami}.
Let $0<\zeta<1$. If $\delta+C_\delta a_0$ is sufficiently small
depending on $\zeta$, then one can choose at most $C$ marks per face
so that no four are cocircular in a face and the closed disk with
diameter any crease interval contains no other mark of that face.
Each $O_T^0$ lies inside its face. The angles of $T$ are at
least $c$, and $\ell_e\asymp L_i\asymp L_\ell$.

For each $0<\rho<1/2$ one can move $O_T^0$ to $O_T$ and the midpoint
of each $e$ along $e$ by a signed distance $m_e$, with
\[
 |O_T-O_T^0|\le C(\delta+C_\delta a_0)\operatorname{diam}T,\qquad
 |m_e|\le C(\delta+C_\delta a_0)\ell_e .
\]
The displaced graph in each face is embedded with the same incidences
and sector labels. Its angles are bounded below by $c$. In units of
the face diameter all segment lengths, distances between nonincident
segments, distances to marks and distances to face sides not
incident to the segment are at least $c$. Each $O_T$ has distance
at least $c$ from the boundary of its face in these units.

Moreover, each displaced sector carries an exact affine pair
$(G_i,Z_i)$ bounded together with its gradients in centered units
at $x_i$ of length $L_i$. Take coordinates $q=(x,y)$ along
$t_e,n_e$ with origin at the displaced midpoint (the \emph{cut}),
length unit $\ell_e$ and slope unit $\beta(x_i)$. After a common change~\eqref{eq:gauge},
there are $p\in\R^2$, $d,h_*,u_2,\omega\in\R$ and $u>0$ such that
the two adjacent pairs, continued affinely on each side, satisfy
\begin{equation}\label{eq:edgeinput}
\begin{aligned}
 (G_i,Z_i)&=(d|y|,d^2y e_2),\\
 (G_\ell,Z_\ell)&=(G_i+h_*+p\cdot q,\,
 Z_i+(u,u_2)+2G_ip+(p\otimes p+\omega J)q),\\
 |u-\rho^2|&\le\zeta\rho^2,\qquad
 |p|+|\omega|+|u_2|+|h_*|\le\zeta u .
\end{aligned}
\end{equation}
Here $c\le|d|\le C$ on a crease interval and $d=0$ on an interior
edge of a face. The displaced dual segments of $e$ lie on
$ux+u_2y-2h_*d|y|=0$. On an interior edge only the extended
line need pass through the moved midpoint.
\end{lemma}

\para{The three panels of Figure~\ref{figmesh}.}
Choose the first marks on the two rays of each corner at nearly
equal distances. For subsequent intervals $[a,b]$ measured from
that corner require $b-a<a\sin\theta$, where $\theta$ is a common
lower angle bound. Their diameter disks then miss the other ray.
A small generic change of the fractions on each side avoids
cocircularities. There are finitely many reference configurations.
The empty disks put the dual cuts at the midpoints. A center outside
the face would project to a boundary point with at most two nearest
marks, and moving out along the normal cannot add any.

\medskip
For the model input move each sector by replacing its pair by
$(\sqrt{1-\rho^2}\,G,(1-\rho^2)Z+\rho^2x_i)$.
This preserves exactness and creates a vector jump
$\rho^2(x_\ell-x_i)$. For general data multiply the two fields by
$\sqrt{1-\rho^2}$ and $1-\rho^2$ after centering at $x_i$ with the
input pair, and undo the centering. The two formulas differ by a
single change~\eqref{eq:gauge} on both sides of the crease.
Subtracting the mean slope gives~\eqref{eq:edgeinput}.

\medskip
In the center panel the two branches must use the same cut. We can
still add $\rho^2\beta(x_i)^2 s_i J(x-x_i)$ to the vector in original
units. Subtract the first rotation from both fields and include
the new transverse jump in $u_2$. Linearizing the two axis equations and eliminating $m_e$ gives,
with $P_\pm=O_\pm-O_\pm^0$ and prescribed errors $b_e$,
\[
 \ell_e t_e\cdot(P_+-P_-)=b_e+A_e(s_i+s_\ell),\qquad
 A_e=\tfrac12\ell_e\,n_e\cdot(O_+^0-O_-^0)\asymp\ell_e^2 .
\]
In the right panel choose $s_i$ so that
$\sum_{e\ni i}(b_e/2+A_es_i)=0$. Write the summands as successive
differences of a cyclic list of mean zero. On each incident triangle
choose the contribution to $P_T$ from $x_i$ to have the corresponding
list value as its dot product with both outgoing edge vectors. It is
orthogonal to the opposite edge. Summing over the three vertices
gives a right inverse bounded in the supremum norm after dividing
displacements by local lengths. The derivative of the nonlinear
remainder on a ball of radius $r$ in this norm is
$O(\delta+C_\delta a_0+r)$, giving a contraction also on a countable mesh.

\subsubsection{A strip across a crease}\label{secedge}
\begin{figure}[!ht]
\centering
\begin{tikzpicture}[font=\footnotesize,>=Stealth,line join=round,line cap=round]
\begin{scope}[xshift=-4.25cm]
\filldraw[sea,fill=sea!11] (-3.35,0)--(0,.92)--(3.35,0)--(0,-.92)--cycle;
\filldraw[navy,fill=navy!8] (-.54,-1.62) rectangle (.54,1.62);
\draw[navy!70] (-.18,-1.62)--(-.18,1.62) (.18,-1.62)--(.18,1.62);
\filldraw[fill=rust!22,draw=rust,thick] (-.54,-.773)--(-.18,-.871)--(.18,-.871)--(.54,-.773)--(.54,.773)--(.18,.871)--(-.18,.871)--(-.54,.773)--cycle;
\filldraw[fill=rust!46,draw=rust] (.18,-.871)--(.54,-.773)--(.54,.773)--(.18,.871)--cycle;
\draw[rust] (-.18,-.871)--(-.18,.871);
\draw[navy,dashed] (-3.35,0)--(3.35,0);
\foreach \x/\i in {-3.35/i,3.35/\ell}{\fill[navy] (\x,0) circle(1.7pt) node[below] {$x_\i$};}
\draw[sea,->] (-1.97,.94) node[above]{conical wing}--(-1.68,.22);
\draw[navy,->] (-1.51,-1.14) node[left]{strip}--(-.57,-1.14);
\draw[navy,|<->|] (-.54,1.76)--(.54,1.76) node[midway,above] {$2w$};
\draw[sea,|<->|] (-.83,-.69)--(-.83,.69) node[pos=.5,left,fill=sea!11,inner sep=1pt] {$\asymp\rho$};
\draw[rust,->] (1.55,-1.04) node[right] {$\mathcal T$}--(.36,-.44);
\end{scope}
\begin{scope}[xshift=4.18cm,yshift=.02cm]
\coordinate (a) at (-.93,-.61);
\coordinate (b) at (.93,-.61);
\coordinate (c) at (-.10,.96);
\foreach \u/\v in {a/b,b/c,c/a}{
\filldraw[fill=navy!8,draw=navy] (\u)--(\v)--($(\v)!1.19cm!90:(\u)$)--($(\u)!1.19cm!-90:(\v)$)--cycle;
\foreach \t in {.33333,.66667}{
\coordinate (w) at ($(\u)!\t!(\v)$);
\draw[navy!55,thin] (w)--($(w)+($(\u)!1.19cm!-90:(\v)$)-(\u)$);
}}
\filldraw[fill=rust!27,draw=rust,thick] (a)--(b)--(c)--cycle;
\foreach \u/\i/\pos in {a/i/left,b/\ell/right,c/m/above}{
\fill[navy] (\u) circle(1.55pt) node[\pos,inner sep=3pt] {$z_\i$};}
\node at (0,-.14) {$\Pi$};
\draw[navy,|<->|] (-.93,-1.94)--(.93,-1.94) node[midway,below] {$\asymp w$};
\end{scope}
\end{tikzpicture}
\caption{The regions for the next step. Left, one trapezoid $\mathcal T$
per wave in the strip, before returning to the original coordinates.
Right, one triangle $\Pi$ between three strips, enlarged.
The widths and the number of waves are schematic.}\label{fig:both}
\end{figure}
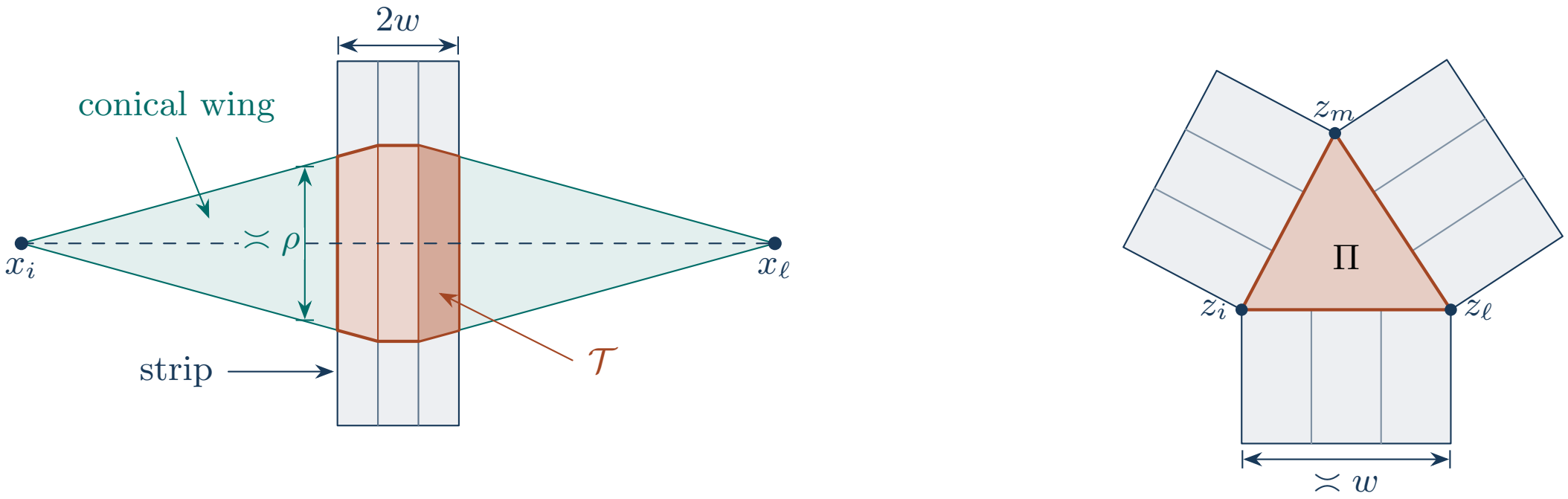

In Figure~\ref{fig:both}, left, we smooth $d|y|$ across the crease
and store the jump $u$ along it. First straighten the two branches
of the axis. For a graph $(g,v)$ in the coordinates
of~\eqref{eq:edgeinput} let $a=u_2/u$, $\gamma=2h_*/u$ and set
\begin{equation}\label{eq:align8}
 \begin{aligned}
 s&=x+ay-\gamma g+\tfrac14\gamma^2 v_1,& t&=y,\\
 G&=g-\tfrac12\gamma v_1,& Z&=(v_1,v_2-av_1).
 \end{aligned}
\end{equation}
This preserves $dx\,dv_1+dy\,dv_2-dg^2=ds\,dZ_1+dt\,dZ_2-dG^2$
as quadratic forms. On the first sector $s=0$ is the prescribed
axis. At the cut the jump in $(G,Z)$ is $(0,u e_1)$ and the
second abscissa is $-h_*^2/u$. On both branches the second height
is $d|t|+P\cdot(s,t)+P_1h_*^2/u$, with $|P|\le C\zeta u$.
Thus the two transformed pairs still differ by one
change~\eqref{eq:gauge} across the crease.

\medskip
Fix $0<d_0<1$ small and $K\ge1$. On each edge choose once the
odd positive integer $N$ nearest to $\ell_e/(d_0 L_i)$.
The strip has width $2w$ and each wave width $2w_0$. Choose
$\lambda,w_0,\varepsilon>0$ by
\begin{equation}\label{eq:stripscales}
 u=Nw_0\lambda^2/6,\qquad w_0=\varepsilon\lambda,\qquad
 w_0\lambda^2=NK\varepsilon^2,\qquad w=Nw_0 .
\end{equation}
Thus $w^3=36u^2/K$ independently of $N$, and
$w\asymp\rho^{4/3}$, $\lambda\asymp\rho^{1/3}$,
$\varepsilon\asymp\rho$. On each of the $N$ equal intervals of
$[-w,w]$, with center $s_c$, put
\[
 \Phi(s)=w_0\lambda f(\chi),\qquad \chi=(s-s_c)/w_0,\qquad
 f(\chi)=\begin{cases}
 1/4-\chi^2/2&|\chi|\le1/2,\\
 (1-|\chi|)^2/2&1/2\le|\chi|\le1 .
 \end{cases}
\]
For a pure translation, on the face $\nu t>0$, $\nu=\pm1$, use
\begin{equation}\label{eq:cylinder8}
 G=\nu dt+\Phi(s),\qquad
 Z=d^2t e_2+2\nu d\Phi(s)e_2+
       e_1\int_{-w}^s\Phi'(r)^2\,dr .
\end{equation}
The three entries of $S$ vanish and $\int_{-1}^1 f'^2=1/6$ gives
the desired jump. The two traces of $Z_2$ at $t=0$ disagree when
$d\Phi\ne0$. This is why we leave the orange trapezoids in
Figure~\ref{fig:both} for later.

\begin{lemma}[Exact strips]\label{lem:strips}
Let the two sector pairs be as in~\eqref{eq:edgeinput}, with
$0<\rho<1/2$, and use~\eqref{eq:align8}--\eqref{eq:stripscales}.
Let $R\ge 2+\max_{T\supset e}|O_T|$ in edge units centered at the cut.
If $\zeta$ is sufficiently small depending on $R,d_0$
and $\rho$ is sufficiently small for fixed $K$, then for each
$\nu=\pm1$ there is an exact pair in $|s|<w$, $|t|<R$ with height
in $W^{2,\infty}$ and Lipschitz vector. On $s=-w,w$ it agrees to
first order with the respective transformed sector pairs continued
from $\nu t>0$. Its gradients are bounded by $C$ and its height
Hessian by $C/\rho$.

Moreover, after removing the background $(\nu dt,d^2t e_2)$
by~\eqref{eq:gauge}, the pair has constant gradients $p(r),M(r)$
on each ruling $s=r+z(r)t$, $-w\le r\le w$. We have
\[
 1+tz'(r)\ge1/2,\qquad
 p'=(\Phi''+\varphi)(1,-z),\qquad M'=2p\otimes p'.
\]
Here $z,\varphi$ are smooth, supported in a fixed compact subinterval
of $(-1/2,1/2)$ in the variable $r/w_0$, and
$w_0^k(|z^{(k)}|/w_0+|\varphi^{(k)}|/\lambda)\le C_k\zeta$
for every integer $k\ge0$, with $C_k$ depending only on $k,R,d_0$. If $d=0$ the two pairs can be taken equal.
\end{lemma}

\para{Tilting the rulings.}
On the ruling prescribe $p(r)\cdot(s,t)+b(r)$
and $M(r)(s,t)^\top+c(r)$. Start all four coefficients at zero
at $-w$ and take $b'=-r(\Phi''+\varphi)$, $c'=2b'p$.
The derivatives in $r$ at fixed $(s,t)$ vanish on the ruling,
and $(\sym M-p\otimes p)'=0$. To match the six remaining data
at $w$, the linearized equations are the moments of $\dot\varphi$
and $-\Phi''\dot z$ against
\[
 (1,-r,-2\Phi),\qquad (1,2\Phi',2(r\Phi'-\Phi)).
\]
Each triple spans the quadratics on the middle piece. Apply the
implicit function theorem with three cutoff polynomials per unknown.
The errors in the constants after~\eqref{eq:align8} are
$O(\zeta u\,h_*^2/u)=O(\zeta^3u^2)$. In units $w_0,w_0\lambda,
w_0\lambda^2$ for length, height and vector the six errors are
$O(\zeta w_0)$, giving the asserted bounds.

\para{The two conical wings.}
For $d\ne0$ take the width $\xi(s)$ linear from zero at either
transformed endpoint to $\varepsilon$ at $s=0$, smoothed by even
convolution of radius $w_0/4$. For $d>0$ set $r=t/\xi$ and let
$\mathsf A$ be even, $C^{1,1}$ and equal to $|r|$ for $|r|\ge1$.
To match the two traces of the vector we need
$\int_0^1\mathsf A'^2=1$. Integrating $Z_{2,t}=H_t^2$ and then
$Z_{1,t}=2H_sH_t-Z_{2,s}$ gives
\begin{equation}\label{eq:tent8}
\begin{aligned}
 H&=d\xi\mathsf A(r),&
 Z&=d^2\big(\xi\xi' B(r),\,t+\xi\Psi(r)\big),\\
 \Psi(r)&=\int_0^r(\mathsf A'(v)^2-1)\,dv,&
 B(r)&=\mathsf A(r)^2-r^2-r\Psi(r).
\end{aligned}
\end{equation}
Then $S(H,Z)=d^2\xi\xi''B\,e_1\otimes e_1$. Thus both wings
$|s|>w$, $|t|<\xi(s)$ are exact. On the right apply also the
change~\eqref{eq:gauge} from the first transformed sector to the second.

\medskip
Take $\mathsf A''$ negative on $|r|<1/2$, positive on
$1/2<|r|<1$, bounded away from zero in modulus and of modulus
$1/d$ near the joins and ends inside $(-1,1)$. Indeed the linear
interpolant for $\mathsf A'$ through $0,-m,1$ at $0,1/2,1$ gives
$\int_0^1\mathsf A'^2=(2m^2-m+1)/6$. This crosses one for
$1/4<m<4$ even after adjusting curvature on short intervals by
smooth cutoffs preserving the three slopes. For $d<0$ reverse the
height, use a negative wave and slopes $0,m,1$ with $5/4<m<4$
and then restore the sign. This keeps the exterior waves positive
in~\eqref{eq:cylinder8}.

\subsubsection{Where three strips meet}\label{secmeet}
The three strips on the right of Figure~\ref{fig:both} were constructed
in three different coordinate systems. To intersect them, return to
the original plane. The inverse of~\eqref{eq:align8} for a pair $(G,Z)$ is
\begin{equation}\label{eq:return}
\begin{aligned}
 \mathcal Q(s,t)&=(s-at+\gamma G+\tfrac14\gamma^2 Z_1,t),\\
 g\circ\mathcal Q&=G+\tfrac12\gamma Z_1,\qquad
 v\circ\mathcal Q=(Z_1,Z_2+aZ_1).
\end{aligned}
\end{equation}
The rulings remain straight since both fields are affine along them.

\medskip
Let $T$ have vertices $x_i,x_\ell,x_m$. Put
$w_*=(36\rho^4/K)^{1/3}$, the strip half-width for $u=\rho^2$.
Use origin $O_T$ and units $2w_*L_i$ for lengths and
$\beta(x_i)\rho/\sqrt{2w_*}$ for slopes. In these units use
\eqref{eq:gauge} to make the sector pair at $x_i$ constant,
equal to $(0,P_i)$, where
$P_j=(x_j-O_T^0)/L_i$ for $j=i,\ell,m$.
The reference triangle has vertices $P_i,P_\ell,P_m$.
Orient a side $[P,Q]$ as its edge $e$. On the band perpendicular
to this side write
$\tau=(Q-P)/|Q-P|$, $s=(q-P)\cdot\tau$. Prescribe
\[
 G_{\rm ref}(q)=F_e(s),\qquad
 Z_{\rm ref}(q)=P+\tau\int_0^s F_e'(r)^2\,dr,\qquad
 0\le s\le |Q-P| .
\]
On each of the $N$ equal intervals of length $a_e=|Q-P|/N$
and center $s_c$ put $F_e(s)=\sqrt3\,a_e f(2(s-s_c)/a_e)$.
The squared derivative integrates to $a_e$ on each interval, so
the band joins $(0,P)$ to $(0,Q)$.

\begin{lemma}[Three strips in common coordinates]\label{lem:threebands}
Let $T$ and the three incident strips be as in
Lemmas~\ref{lem:axes} and~\ref{lem:strips}, using on each crease
the branch facing $T$. Fix $R_1$ so that $D_{R_1}$ contains the reference triangle
and its unit neighborhood. If $a_0\le\zeta$,
$\zeta$ is sufficiently small depending on $R_1,d_0$ and $\rho$
is sufficiently small, then on the part of each reference band in
$D_{R_1}$ there is a bi-Lipschitz map $\Theta_e$ onto its image in
the continued strip, extending to a neighborhood. It takes the line
of abscissa $s$ to the ruling of parameter
$r=w(2s/|Q-P|-1)$ in the orientation from $P$ to $Q$.
Let $U$ be any piece of this band in $D_{R_1}$ between consecutive
breaks of $F_e''$. The returned fields in the common coordinates satisfy
\[
 \|\Theta_e-\mathrm{id}_2\|_{C^4(\ov U)}
 +\|g\circ\Theta_e-G_{\rm ref}\|_{C^4(\ov U)}
 +\|v\circ\Theta_e-Z_{\rm ref}\|_{C^4(\ov U)}
 \le C(R_1,d_0)\zeta .
\]

In the same coordinates the affine continuations satisfy
$\|(G_j,Z_j)-(0,P_j)\|_{C^4(D_{R_1})}\le C(R_1,d_0)\zeta$
for $j=i,\ell,m$.

Moreover, the two outer rulings belonging to each $x_j$ meet
in a unique point $z_j$ with $|z_j-P_j|\le C(R_1,d_0)\zeta$.
They determine an open triangle $\Pi$ with vertices $z_i,z_\ell,z_m$.
Each side of $\Pi$ meets every ruling of its strip exactly once,
at angle $\pi/2+O(\zeta)$. At $z_j$ the two strip pairs agree
to first order with the sector pair of $x_j$.
\end{lemma}

\para{The corners in Figure~\ref{fig:both}.}
If $t_O$ is the ordinate of $O_T$ in edge units, take
$t=t_O+w\hat t$ along the ruling, with
$\hat t=2q\cdot n_e/|Q-P|$ for a reference point $q$.
Use~\eqref{eq:return} and undo the edge normalization. The axis
passes through $O_T$, so its constant displacement cancels.
The term $z(r)t/w$ and its first four derivatives in the scaled
variables are $O(\zeta)$ by Lemma~\ref{lem:strips}. Integrating
the equations for $p,M$ on each piece gives the field comparison.
The two outer lines at $P_j$ have angle bounded away from $0,\pi$,
so perturbing their directions and positions by $O(\zeta)$ moves
the intersection by $O(\zeta)$. Each intermediate ruling separates the endpoints of its
side and is transverse to it, giving exactly one intersection.

\subsubsection{Filling the trapezoids and the triangles}\label{seclemmas}
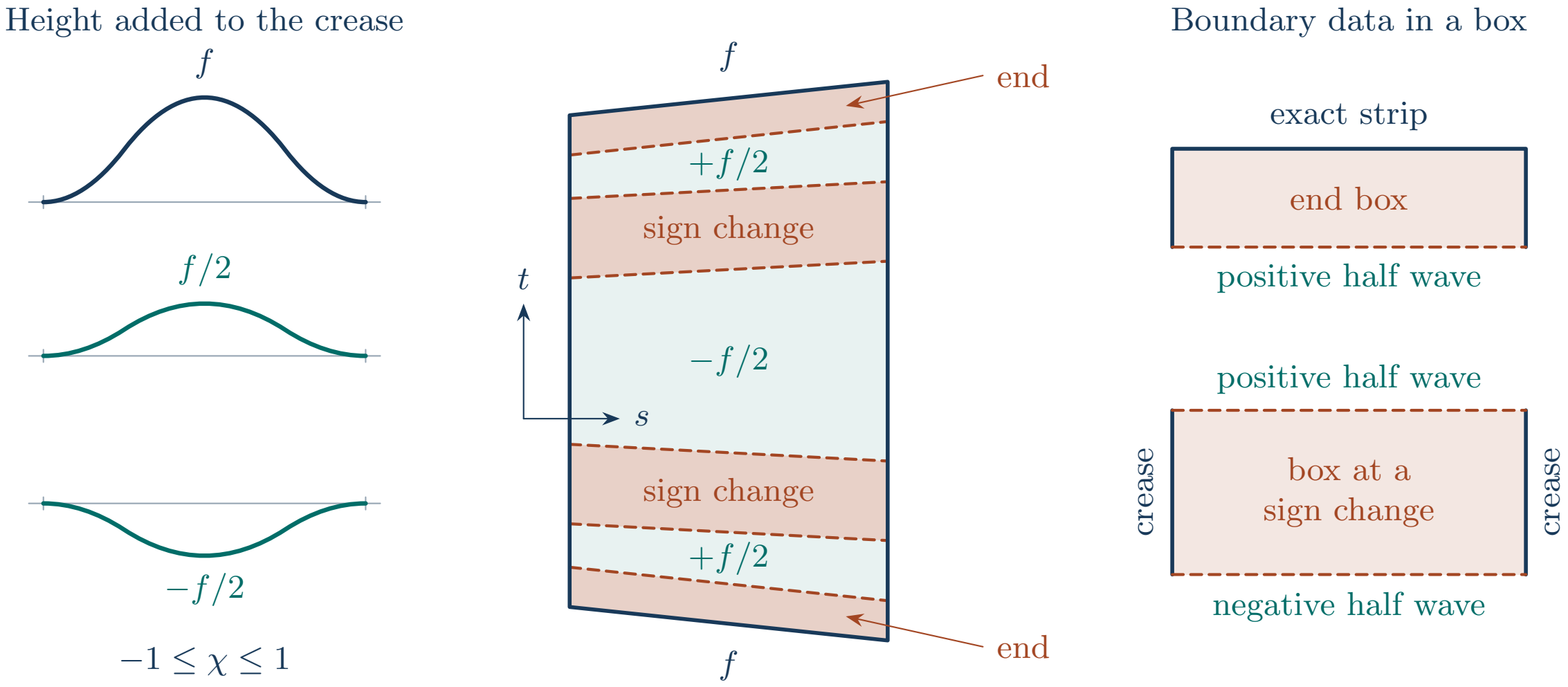
\begin{figure}[!htb]\centering
\begin{tikzpicture}[font=\footnotesize,>=Stealth,line join=round,line cap=round,
 cut/.style={rust,thick,dash pattern=on 3pt off 2pt},
 side/.style={navy,line width=1.05pt}]
\begin{scope}[xshift=-5.66cm]
\node[navy] at (0,3.24) {Height added to the crease};
\foreach \y/\amp/\col/\name in {1.52/1/navy/f,.05/.5/sea/{f/2},-1.36/-.5/sea/{-f/2}}{
\begin{scope}[yshift=\y cm]
\draw[navy!45,thin] (-1.68,0)--(1.68,0);
\draw[navy!45,thin] (-1.54,.06)--(-1.54,-.06) (1.54,.06)--(1.54,-.06);
\begin{scope}[x=1.54cm,y=\amp cm]
\draw[\col,very thick] (-1,0) .. controls (-.83333,0) and (-.66667,.16667) .. (-.5,.5)
 .. controls (-.16667,1.16667) and (.16667,1.16667) .. (.5,.5)
 .. controls (.66667,.16667) and (.83333,0) .. (1,0);
\end{scope}
\node[\col] at (0,{\amp+.32*sign(\amp)}) {$\name$};
\end{scope}}
\node[navy] at (0,-2.87) {$-1\le\chi\le 1$};
\end{scope}
\begin{scope}[xshift=-.65cm]
\fill[sea!9] (-1.52,-2.35)--(1.52,-2.67)--(1.52,2.67)--(-1.52,2.35)--cycle;
\foreach \k in {1,-1}{
 \fill[rust!25] (-1.52,2.35*\k)--(1.52,2.67*\k)--(1.52,2.29*\k)--(-1.52,1.97*\k)--cycle;
 \draw[cut] (-1.52,1.97*\k)--(1.52,2.29*\k);
 \fill[rust!25] (-1.52,1.555*\k)--(1.52,1.715*\k)--(1.52,.955*\k)--(-1.52,.795*\k)--cycle;
 \draw[cut] (-1.52,1.555*\k)--(1.52,1.715*\k) (-1.52,.795*\k)--(1.52,.955*\k);
 \node[sea] at (0,1.882*\k) {$+f/2$};
 \node[navy] at (0,2.91*\k) {$f$};
 \node[rust] at (0,1.255*\k) {sign change};
}
\draw[side] (-1.52,-2.35)--(1.52,-2.67)--(1.52,2.67)--(-1.52,2.35)--cycle;
\node[sea] at (0,0) {$-f/2$};
\draw[navy,->] (-1.96,-.55)--(-1.96,.55) node[above] {$t$};
\draw[navy,->] (-1.96,-.55)--(-1.04,-.55) node[right] {$s$};
\draw[rust,->] (2.43,2.73) node[right]{end}--(1.12,2.44);
\draw[rust,->] (2.43,-2.73) node[right]{end}--(1.12,-2.44);
\end{scope}
\begin{scope}[xshift=5.28cm]
\node[navy] at (0,3.24) {Boundary data in a box};
\fill[rust!13] (-1.69,1.09) rectangle (1.69,2.03);
\draw[side] (-1.69,1.09)--(-1.69,2.03)--(1.69,2.03)--(1.69,1.09);
\draw[cut] (-1.69,1.09)--(1.69,1.09);
\node[navy] at (0,2.34) {exact strip};
\node[rust] at (0,1.56) {end box};
\node[sea] at (0,.79) {positive half wave};
\fill[rust!13] (-1.69,-2.04) rectangle (1.69,-.47);
\draw[side] (-1.69,-2.04)--(-1.69,-.47) (1.69,-2.04)--(1.69,-.47);
\draw[cut] (-1.69,-2.04)--(1.69,-2.04) (-1.69,-.47)--(1.69,-.47);
\node[sea] at (0,-.17) {positive half wave};
\node[sea] at (0,-2.35) {negative half wave};
\node[rust,align=center] at (0,-1.25) {box at a\\sign change};
\foreach \x in {-1.69,1.69}{
 \node[navy,rotate=90] at (1.15*\x,-1.25) {crease};}
\end{scope}
\end{tikzpicture}
\caption{One wave for $d>0$, with heights in units of $w_0\lambda$. The vertical scale of the profiles and the
width of $\mathcal T$ are exaggerated. Read the center panel from top to
bottom. Solid sides belong to $\pa\mathcal T$ and carry exact data.
Across each dashed line we keep the adjacent half wave and its
positive defect. Right, the two types of boxes in reference
coordinates.}\label{fig:fill}
\end{figure}

In the left panel of Figure~\ref{fig:both} each wave leaves one
trapezoid. For $s_\pm=s_c\pm w_0$ let $\bar\xi$ interpolate $\xi$
affinely between $s_-$ and $s_+$ and put
\[
 \mathcal T=\{(s,t): s_-<s<s_+,\ |t|<\bar\xi(s)\}.
\]
On the two ends $t=\pm\bar\xi(s)$ we must continue the strips of
Lemma~\ref{lem:strips}. On $s=s_\pm$ we must continue the rounded
crease. In the case of a pure translation this means~\eqref{eq:tent8}
with $w_0\lambda^2e_1/6$ added to the vector for each completed wave.
We always match both values and the gradient of the height.
We first explain the four boxes in Figure~\ref{fig:fill}.

\para{Why the amplitude is halved.}
For a pure translation and $d>0$, denote by $(H,Z)$ the rounded
crease including the translations preceding this wave. Adding a
height $L$ and a vector $2L\nabla H+W$ gives
\begin{equation}\label{eq:product8}
 S(H+L,Z+2L\nabla H+W)
 =S(H,Z)+\sym\nabla W-\nabla L\otimes\nabla L+2L\nabla^2 H .
\end{equation}
For constant $\xi=\varepsilon$ the full wave of~\eqref{eq:cylinder8}
would leave $S_{ss}=0$ and give $S_{tt}<0$ in the middle.
To make both entries positive where $H_{tt}$ has fixed sign, take
\[
 L=c_0w_0\lambda\,\sgn(H_{tt})f(\chi),\qquad
 W=w_0\lambda^2R(\chi)e_1,\qquad
 R(-1)=0,\quad R'=c_0^2f'^2+c_0 f .
\]
This gives $S_{ss}=c_0\lambda^2f$. Matching the vector jump requires
\[
 \tfrac16=R(1)=c_0^2\int_{-1}^1 f'^2+c_0\int_{-1}^1 f
 =\tfrac16c_0^2+\tfrac14c_0 ,
 \qquad\text{hence}\quad c_0=\tfrac12\quad(c_0>0).
\]
For the actual width, writing $S$ for the new defect, we obtain
\[
 S_{ss}=\tfrac12\lambda^2 f+d^2\xi\xi''B+2LH_{ss},\qquad
 S_{st}=2LH_{st},\qquad
 S_{tt}=\lambda^2 f\,\frac{\varepsilon}{\xi}d|\mathsf A''|.
\]
Here $|H_{st}|\le C$, $|H_{ss}|\le C\varepsilon/w_0$ and
$|\xi\xi''|\le C\varepsilon^2/w_0=C\lambda^2/(NK)$.
The last error is confined to $|\chi|\le1/4$ in the middle wave,
where $f$ is bounded below. Thus for large $K$ and small $\rho$
we have $S\asymp\lambda^2 f\,\mathrm{Id}_2$ as quadratic forms.

\para{Why four boxes are needed.}
Reading Figure~\ref{fig:fill} from the top, we must join the full
wave to $f/2$, switch to $-f/2$, return to $f/2$ and recover the full
wave. Interpolating $L$ through zero with $W$ horizontal would give
$S_{tt}=2LH_{tt}-L_t^2$ with no positive lower bound near the zero.
We must also change the vertical vector component. Reserve the boxes
\[
 0<\bar\xi(s)-|t|<3w_0,\qquad
 \big||t|-\bar\xi(s)/2\big|<3w_0
 \quad\text{in }\mathcal T .
\]
They are disjoint since $w_0/\varepsilon=\lambda\ll1$ and the
second pair contains the changes of sign since
$|\bar\xi-\xi|\le C\varepsilon w_0$. Keep the half waves between them.

\para{The data on the right of Figure~\ref{fig:fill}.}
Subtract the tangent data of the rounded crease by~\eqref{eq:gauge}
where the end or the line of sign change meets the left side.
This point has coordinates $(-1,0)$.
Use units $w_0,w_0\lambda,w_0\lambda^2$ for length, height and vector.
The reference boxes and transverse heights are
\[
 (-1,1)\times(0,3),\quad e(\eta)=\eta^2/2,\qquad
 (-1,1)\times(-3,3),\quad e(\eta)=\eta|\eta|/2 .
\]
The ordinate $\eta$ increases into the trapezoid at an end and
towards the nearer end at a change of sign. Measure the second vector
component in this direction. For $d>0$, $|\mathsf A''|=1/d$ gives
$|e''|=1$ and the reference data are
\[
\begin{array}{c|c|c}
 &g&v\\ \hline
 \chi=-1 &e(\eta)&(0,\eta^3/3)\\
 \chi=1  &e(\eta)&(1/6,\eta^3/3)\\
 \eta=0\ \text{at an end}&f(\chi)&(\int_{-1}^\chi f'^2,0)\\
 |\eta|=3 &e(\eta)+\tfrac12\sgn(\eta)f(\chi)
          &(R(\chi),\eta^3/3+\eta f(\chi)).
\end{array}
\]
On solid sides take the gradient of the indicated one-variable
height. Near dashed sides keep the last formula, with
$S=\operatorname{diag}(f/2,f)$. The sign choice at the end of
Section~\ref{secedge} gives the same table after restoring the
height for $d<0$. Only the solid sides enter the distance
in the next lemma.

\begin{lemma}[Filling a polygon]\label{lem:polygon}
Let $P$ be an open triangle with all sides solid or a parallelogram
with one dashed side or two opposite dashed sides, the rest solid.
Let $D$ be the union of the closed solid sides and $y=\dist(\cdot,D)$.
Subdivide the solid sides into finitely many segments. Let $M\ge1$, $\mu\ge0$.
Assume that the number of segments is at most $M$, all lengths lie
in $[1/M,M]$, nonincident pieces are separated by at least $1/M$
and corner angles lie in $[1/M,\pi-1/M]$.

On each solid segment let an exact $C^4$ pair be given up to distance
$1/M$ in $\ov P$, of norm at most $M$ and with tangential curvature
$\kappa$ of its height satisfying $|\kappa|\ge1/M$ on the segment.
Where two such segments meet, assume that the pairs agree to first
order, the kernels of their height Hessians make angles at most $\mu$
with their respective normals, and the curvature ratio differs by
at most $\mu$ from $1$ at corners and from $-1$ on a straight side.

Assume the $1/M$ neighborhood of the dashed sides contains no
meeting of two solid segments. Let a pair $(g,v)$ be given there
with $v$ Lipschitz and $\|g\|_{W^{2,\infty}}+\|v\|_{W^{1,\infty}}\le M$.
Assume it satisfies
\begin{equation}\label{eq:polygon8}
 C^{-1}y^2\mathrm{Id}_2\le S(g,v)\le Cy^2\mathrm{Id}_2,\qquad
 |\nabla^2g|+|\nabla v|\le C\quad\text{a.e.}
\end{equation}
with $C=M$. Near each endpoint of a dashed side, within distance
$1/M$, assume it has the form on the left of~\eqref{eq:product8}
relative to the adjacent exact pair, with
\[
 |\nabla^j L|\le My^{2-j}\ (0\le j\le2),\qquad
 |\nabla^j W|\le My^{3-j}\ (0\le j\le1).
\]
Write $(g_\pa,v_\pa,p_\pa)$ for the prescribed height, vector and
height gradient on $\pa P$. There are $\mu_0,r_1>0$ depending
only on $M$ with the following property. Let $m_0>0$. If $0\le\mu\le\mu_0$ and the boundary data satisfy
\[
 \Gamma(q,q')=(q'-q)\cdot(v_\pa(q')-v_\pa(q))-(g_\pa(q')-g_\pa(q))^2\ge m_0
 \quad\forall q,q'\in\pa P,\quad |q-q'|\ge r_1 ,
\]
then there is a pair $g\in W^{2,\infty}(P)$, $v$ Lipschitz on $P$,
satisfying~\eqref{eq:polygon8} with $C=C(M,m_0)$. It satisfies
$(g,v,\nabla g)=(g_\pa,v_\pa,p_\pa)$ on $D$ and agrees with
the given pair near the dashed sides. Moreover, if at each meeting
of solid segments, after centering and dividing position and both
fields by a common local length, the bounds on angles, incident
lengths, continuation radii, $C^4$ norms and $1/|\kappa|$ hold with
$M_0$, one may take $\mu_0$ depending only on $M_0$.
\end{lemma}

\para{From the sides to the interior.}
On a solid segment let $n=\nabla y$ be the inward normal and
$\tau$ the tangent. The exact height has Hessian
$\kappa(\tau+m n)^{\otimes2}$ there by the compatibility equation
$\det\nabla^2 g=0$. Extend $\kappa,m$ constantly along normals.
In~\eqref{eq:product8} take
\[
 L=\tfrac12\kappa y^2,\qquad
 W=\tfrac13\kappa^2y^3\big((2-m^2)n-2m\tau\big).
\]
This gives $\kappa^2y^2\mathrm{Id}_2+O(y^3)$.
At a change of sign use the half-plane, and at a corner use the
wedge. In each case take homogeneous extensions of degree two for
the height and three for the vector. For example, boundary height $a x|x|$
extends to $ax\sqrt{x^2+2y^2}$ with vector
$a^2(4x^3/3+4xy^2,8y^3/3)$. For two corrections to the same exact
pair the defect in~\eqref{eq:product8} is concave in $(L,W)$.
A fixed smooth cutoff costs only $O(y^3)$ by the powers in the lemma.
This permits joining the corrections in a thin boundary collar.

\medskip
Use the same formula for $\Gamma$ with the values in the collar.
On a band at distances between $\tau_0$ and $3\tau_0$ from $\pa P$
inside this collar, short chords $z=q'-q$ satisfy
$\Gamma(q,q')\ge\int_0^1 z^\top S(q+rz)z\,dr\ge c\tau_0^2|z|^2$.
For longer chords use the boundary inequality and take $\tau_0$
small. In~\eqref{eq:paircoordinates} this gives $Y=U\circ X$ on
the band with $\Lip(U)\le k<1$. Extend $U$ to the plane with the
same bound and recover
\[
 X=(\mathrm{id}_2+\pp U)^{-1},\qquad Y=U\circ X,\qquad
 g=Y_3,\quad v=X-\pp Y .
\]
Then $S\ge(1-k)/(1+k)\,\mathrm{Id}_2$ by~\eqref{eq:pairdefect}.
Mollification preserves this inequality. Join the smoothed pair to
the collar inside the band, where the original values agree.

\medskip
Apply Lemma~\ref{lem:polygon} once to the triangle on the right
of Figure~\ref{fig:both} and four times to each trapezoid on the
left, once in each orange box of Figure~\ref{fig:fill}.

\Needspace{17\baselineskip}
\begin{lemma}[The two regions of Figure~\ref{fig:both}]\label{lem:both}
Let the sectors, strips and triangles be as in
Lemmas~\ref{lem:axes}--\ref{lem:threebands}. If $d_0$ and then
$\zeta$ are sufficiently small, $a_0\le\min\{\zeta,d_0\}$, $K$ is
sufficiently large and $\rho$ sufficiently small, then there are
pairs $(G,Z)$ with $G\in W^{2,\infty}$
and $Z$ Lipschitz on the following open
regions, in the indicated units.

\smallskip
\noindent (i) On each triangle $\Pi$ of Lemma~\ref{lem:threebands},
in its common coordinates, the pair matches the values and height
gradient of the three returned strips on the respective sides.
It satisfies~\eqref{eq:polygon8} with $D=\pa\Pi$.

\smallskip
\noindent (ii) On each $\mathcal T$ of a crease interval, in the
aligned coordinates $(s,t)$, the pair matches the values and height
gradient of the exact strip of sign $\nu$ on $t=\nu\bar\xi(s)$.
On each common side of successive trapezoids the two pairs have
equal values and height gradients. On $s=\pm w$ they match the
corresponding conical wings in the same sense. Moreover, a.e. on
each $\mathcal T$,
\begin{equation}\label{eq:goal8}
 cb^2\mathrm{Id}_2\le S(G,Z)\le Cb^2\mathrm{Id}_2,\quad
 b=\frac{\dist(\cdot,\pa\mathcal T)}{\varepsilon},\qquad
 |\nabla^2G|\le C/\varepsilon .
\end{equation}
Both gradients differ from those of~\eqref{eq:tent8} by at most
$C\lambda$ there. All bounds are uniform in the edge, $T$ and $\rho$.
\end{lemma}

\para{Checking the boundary data.}
For $\Pi$ use the comparison of Lemma~\ref{lem:threebands}.
Two adjacent reference wave lengths have ratio $1+O(d_0+a_0)$.
After rescaling at a corner by one wave length the curvatures are
uniformly bounded above and away from zero. On the same side
$\Gamma>0$ for distinct points by strict Cauchy--Schwarz.
On two sides with angle $\theta$, let $P$ denote the nonnegative
height profile of the chain with unit wave length measured from
the corner, $Q(u)=\int_0^u P'^2$ and $\mathcal D(u)=uQ(u)-P(u)^2$.
At distances $au,a'v$ along sides of wave lengths $a,a'$, putting
$k=\max\{0,\cos\theta\}$, Cauchy--Schwarz gives
\[
 \Gamma\ge a(a-ka')\mathcal D(u)+a'(a'-ka)\mathcal D(v)
           +2aa'(1-k)P(u)P(v).
\]
Here $\mathcal D(u)>0$ for $u>0$ and $k$ is bounded away from one, so
the first two coefficients are positive for $d_0,a_0$ small.

\medskip
For the boxes in Figure~\ref{fig:fill} the solid sides have exact
continuations. Near a vertical side the half wave gives
$|L|=y^2/4$, $|W|=y^3/6$ in box units.
For opposite vertical sides $\Gamma\ge2/6$.
From a point on the end to a vertical side at distance $a$ along
the end, $f^2\le a\int_I f'^2$ on the intervening interval $I$ and
$(e-f)^2\le\max\{e^2,f^2\}$, giving strictness. For chords from $(\chi,3)$ to $(\pm1,\eta')$,
$R'=f'^2/4+f/2$ covers $f(\chi)^2/4$ by Cauchy--Schwarz, and
the mixed term $f(\chi)((3-\eta')e'(3)-e(3)+e(\eta'))$ is
nonnegative. On opposite horizontal sides the vertical vector
contribution is at least $27$ or $108$, respectively, while the
height difference is at most $9/2+1/8$ or $9+1/4$ in modulus and
the horizontal contribution is at least $-1/3$. The rescaled heights and vectors of the
actual boxes differ from the reference values in a common gauge
by $O(\varepsilon/\lambda+1/(NK))$. Strictness on chords of
length at least $r_1$ persists by compactness in both geometries.

\medskip
The dashed lines stay inside the region of positive defect.
Indeed, undoing the box scaling gives a defect comparable to
$\lambda^2\dist(\cdot,\pa\mathcal T)^2/w_0^2=b^2$.
Between boxes use $f(\chi)\asymp(1-|\chi|)^2$.
For the tilted strips let $(g_*,v_*)$ be their difference from
\eqref{eq:cylinder8} on one branch with reference height $G_0$.
Replace a filled pair $(G,Z)$ by
\[
 (G+g_*,\,Z+v_*+2(G-G_0)\nabla g_*) .
\]
The two strip equations leave exactly $2(G-G_0)\nabla^2g_*$
as the change of defect. This is $O(\varepsilon b^2/\lambda^2)$
by the common first order height data at the end and the support
of the change of curvature in the middle wave. To the left of its
central quadratic piece both corrections vanish. To the right they
are the same change of gauge. Thus in joining them across
$|t|<\varepsilon/4$ the cutoff acts only where $b\asymp\lambda$.
Lemma~\ref{lem:strips} gives
$|\nabla g_*|+|\nabla v_*|\le C\zeta\lambda\varepsilon$ and
$|g_*|+|v_*|\le C\zeta w_0\lambda\varepsilon$ in this band.
Differentiating the cutoff costs at most
$C\zeta(w_0+\varepsilon)\lambda=o(b^2)$ there.

\para{The defect in the two gaps.}
In edge units the two regions in Figure~\ref{fig:both} now have
defect comparable to $b^2\mathrm{Id}_2$ with
$b\asymp\dist(\cdot,\pa\mathcal T)/\rho$ or
$b\asymp\dist(\cdot,\pa\Pi)/\rho$. For $\Pi$ this follows by
multiplying lengths by a factor comparable to $\rho^{4/3}$ and
slopes by one comparable to $\rho^{1/3}$. We need the relative
error $\delta$ in~\eqref{eq:adm} in the original coordinates.

\Needspace{20\baselineskip}
\begin{lemma}[Smoothing and near isotropy]\label{lem:improve}
Let $P\subset\R^2$ be bounded and open, $A>0$, $0<c_1\le C_1$
and $b$ Lipschitz on $\ov P$, positive in $P$ and zero on $\pa P$.
Let $G\in W^{2,\infty}(P)$ and $Z$ be Lipschitz on $P$. If
\[
 |\nabla^2G|+|\nabla b|\le A,\qquad
 c_1 b^2\mathrm{Id}_2\le S(G,Z)\le C_1b^2\mathrm{Id}_2
 \qquad\text{a.e. in }P ,
\]
then there is a smooth pair $(G_*,Z_*)$ in $P$ satisfying the
same bounds with $CA,c_1/2,C$ in place of $A,c_1,C_1$ and
$|\nabla S(G_*,Z_*)|\le CbA$. If $q\in P$ and
$|\nabla Z-B|\le m$ a.e. in $D_{b(q)/(2A)}(q)$ for a constant
matrix $B$ and $m\ge0$, then
\[
 |Z_*(q)-Z(q)|\le C m b(q)/A,\qquad |\nabla Z_*(q)-B|\le Cm .
\]

Moreover, for every $0<\delta<1$ there are a smooth pair
$(\hat G,\hat Z)$ in $P$ and a smooth function $\hat b$ in $P$,
$c b\le\hat b\le Cb$, such that a.e. in $P$
\[
 \begin{aligned}
 |S(\hat G,\hat Z)-\hat b^2\mathrm{Id}_2|&\le\delta\hat b^2,&
 |\nabla^2\hat G|+|\nabla\hat b|&\le C_\delta A,\\
 |\nabla S(\hat G,\hat Z)|&\le C_\delta \hat b A,&
 |\nabla(\hat Z-Z_*)|&\le Cb(\|\nabla G\|_{L^\infty(P)}+b).
 \end{aligned}
\]
For either output the increments from $(G,Z)$ extend by zero to
$W^{2,\infty}(\R^2)\times W^{1,\infty}(\R^2)$ with zero boundary
values and zero boundary gradient of the height increment.
The height and its gradient change by at most $Cb^2/A$ and $Cb$.
Here $c,C$ depend only on $c_1,C_1$ and $C_\delta$ also on $\delta$.
\end{lemma}

\para{Removing one direction of the defect.}
Smooth at a small fraction of $\ell=b/A$ using an even mollifier
and a partition of unity. After centering on a disk of radius
comparable to $\ell$, $|\nabla G|\le Cb$ and
$|\sym\nabla Z|\le Cb^2$. Subtracting an infinitesimal rigid motion
bounds the vector by $C\ell b^2$ there. The averaging reproduces
affine fields. Differentiating the local averages gives, in these
coordinates, $|\nabla^jG_*|\le C_j b\ell^{1-j}$ and
$|\nabla^jZ_*|\le C_j b^2\ell^{1-j}$ for $j\ge2$.

\medskip
Reserve $\hat b^2\mathrm{Id}_2$ with $\hat b$ a small fixed multiple
of a smoothing of $b$. Decompose the remaining matrix locally into
terms $a^2 n\otimes n$ with $|n|=1$ and
$|\nabla^j a|\le C_j b/\ell^j$. Three directions suffice near
each matrix, by applying its square root to the directions
$0,\pi/3,2\pi/3$ and using a partition of unity by squares.
On a disk with fixed length scale $\ell$, take in~\eqref{eq:product8}
\[
 \theta=\Lambda n\cdot q/\ell,\qquad
 L=\sqrt2\,a\,\frac{\ell}{\Lambda}\sin\theta,\qquad
 W=\frac{a^2\ell}{2\Lambda}\sin(2\theta)n .
\]
Since $\cos(2\theta)-2\cos^2\theta=-1$, the leading change is
$-a^2 n\otimes n$. Grouping the disks into finitely many classes of
disjoint disks, we take successively larger frequencies as in~\cite{Nash1954}.
If the previous Hessian is bounded by $C\Lambda_{\rm prev}b/\ell$,
the error is $O((\Lambda_{\rm prev}/\Lambda)b^2)$.
The third derivative bound $C_\delta b/\ell^2$ gives
$|L\nabla^3G_*|\le C_\delta bA$ when differentiating the defect.
The same estimates persist through the finitely many corrections.

\subsubsection{Admissibility and assembly}\label{secdisjoint}
On the right of Figure~\ref{fig:both} we use both conclusions of
Lemma~\ref{lem:improve} directly in $\Pi$. On the left first smooth
in each $\mathcal T$.
On disks of radius comparable to $\rho b$ the vector gradient
differs by $O(\lambda)$ from the rounded vector gradient $B$
at the center. The local estimate preserves this bound. The defect extends by zero across the
seams as a Lipschitz field, since $|S|\le Cb^2$ and
$|\nabla S|\le Cb/\rho$. The height gradient matches there.
Consequently on the entire rectangle around the cut, in distributions,
\[
 \pa_{ij} Z_k=2\pa_kG\,\pa_{ij}G+
             \pa_i S_{jk}+\pa_j S_{ik}-\pa_k S_{ij}.
\]
Thus $|\nabla^2 Z|\le C/\rho$, as needed in~\eqref{eq:return}.
The map $\mathcal Q$ preserves $t$ and is strictly increasing on
horizontal lines. The endpoints of each horizontal interval fix its
image even after smoothing. Since
\[
 (\nabla\mathcal Q)^\top [S(g,v)\circ\mathcal Q]\nabla\mathcal Q=S(G,Z),
\]
the two-sided bounds survive with $b\circ\mathcal Q^{-1}$, but
the relative error can change. Apply the full
Lemma~\ref{lem:improve} on $\mathcal Q(\mathcal T)$ with this weight.

\Needspace{28\baselineskip}
\begin{lemma}[Assembly]\label{lem:assembly}
Let the sectors, strips and filled regions be as in
Lemmas~\ref{lem:axes}--\ref{lem:both}. Apply Lemma~\ref{lem:improve}
in $\Pi$. In each $\mathcal T$ apply its smoothing conclusion,
then~\eqref{eq:return}, then both conclusions on $\mathcal Q(\mathcal T)$.
If $\zeta$ is sufficiently small depending on the reference shapes
and $d_0$, and $\rho$ is sufficiently small for the fixed parameters,
then the strips can be truncated at the sides of the
triangles $\Pi$ so that the strips, filled regions, conical wings
and remaining sector pieces form a locally finite partition of
$\Omega$ up to their common boundaries. In each cut neighborhood
$\mathcal Q$ is bi-Lipschitz with both Lipschitz constants at most
two. Each remaining piece belongs to a single displaced sector.
The values of both fields and the gradient of the height match on
every interface away from the marks.

Moreover, the assembled pair $(\hat F,\hat V)$ is locally Lipschitz
on $\Omega$ with $\hat F$ locally $C^{1,1}$ off the marks.
All choices can be made periodically on the lift.
In the original units let $\{\hat\Omega_i\}_{i\in I}$ be the family
of open triangles $\Pi$ and images $\mathcal Q(\mathcal T)$.
They are pairwise disjoint, including across translates on the lift.
For each $\hat\Omega_i$ let $x_i$ be any vertex of the corresponding
$T$ or any endpoint of the corresponding crease interval, respectively.
The same mark may be chosen more than once.

For each $i\in I$ there are $\hat A_i>0$ and a Lipschitz function
$\hat\beta_i$, positive in $\hat\Omega_i$ and zero on its boundary,
such that $(\hat F,\hat V)$ is admissible for $\hat\beta_i,\hat A_i$
in $\hat\Omega_i$ in the sense of~\eqref{eq:adm}, and
\[
 |\hat\Omega_i|\le C L_i^2
 \begin{cases}
 \rho^{8/3}&\text{for }\Pi,\\
 \rho^{7/3}&\text{for }\mathcal Q(\mathcal T),
 \end{cases}
 \qquad
 \hat A_i\le\frac{C\beta(x_i)}{\rho L_i},\qquad
 \|\hat\beta_i\|_{L^\infty(\hat\Omega_i)}\le C\rho^{1/3}\beta(x_i).
\]
Each piece lies within $CL_i$ of an incident mark $x_i$, with
$\beta(x)\asymp\beta(x_i)$ there. In centered units at $x_i$ of
length $L_i$, the values and gradients are bounded by $C$. In
these units, writing $r$ for distance to the nearest mark, we have
\[
 S(\hat F,\hat V)=0,\qquad |\nabla^2\hat F|\le C(\rho)(1+1/r)
 \quad\text{a.e. on } E=\Omega\setminus\bigcup_{i\in I}\hat\Omega_i .
\]
Only $C(\rho)$ may depend on $\rho$.
\end{lemma}

\para{Covering the red lines in Figure~\ref{figmesh}.}
Near a cut the return map can move a point by $O(\zeta\varepsilon)$,
which can exceed $w$. In disjoint disks around the cuts we therefore
transport the \emph{whole} partition in Figure~\ref{fig:both}, left,
once by~\eqref{eq:return}. Its derivative differs from the identity by
$O(\zeta)$. On a surrounding annulus the exterior strip is within $Cw$ of the
axis and the wings within $C\rho$ of the transverse crease. Thus
each exits through its own arc and agrees with its continuation. Wings at a mark occupy angles $O(\rho)$
about distinct rays. Away from the cuts and triple points use the
separation in Lemma~\ref{lem:axes}.

\medskip
Near $O_T$ use Figure~\ref{fig:both}, right. In reference coordinates
the outward strips on two adjacent sides lie on opposite sides of the
angle bisector at their common vertex. Even when the circumcenter
is outside the triangle, its ray normal to $[P,Q]$ in the outward
direction stays covered by the triangle and the strips. Indeed along
this ray $(q-P)\cdot(Q-P)=|Q-P|^2/2$, and likewise at $Q$.
At the third vertex the product towards $P$ starts positive and
increases. The nearest point in the triangle is therefore never a
vertex. On the fixed disk used in Lemma~\ref{lem:threebands} this
strict separation persists. The outer rulings thus face the sectors
of the corresponding endpoints. Matching traces cancels the interface
terms in distributional differentiation. The only unbounded curvature
comes from~\eqref{eq:tent8} near a tip, where
$\xi\asymp\rho r$.

\para{Conclusion of the construction.}
Choose a direction parallel to no
Delaunay edge. For $\hat\Omega_i=\Pi$ take $x_i$ to be the vertex of
$T$ with intermediate projection onto the perpendicular line. For
$\hat\Omega_i=\mathcal Q(\mathcal T)$ take either endpoint of the
crease interval. Every mark is selected. Indeed a short ray from it
in the chosen direction enters an incident triangle, and projection
is constant along the ray. Its starting vertex therefore has the
intermediate projection. The valences and wave counts are bounded,
so each mark occurs at most $C$ times. Restoring units gives
\[
 \sum_{i\in I}\beta(x_i)^2=\frac{A^2}{a_0^2}\sum_{i\in I} L_i^2
 \le C A^2|\Omega|,\qquad
 |\nabla^2\hat F(x)|\le C(\rho)\left(\frac{\beta(x_i)}{L_i}
             +\frac{\beta(x_i)}{|x-x_i|}\right)
\]
on the retained part, using a nearest mark for the curvature bound.
Since $\beta(x_i)\le\beta(x)+A|x-x_i|$, this proves~\eqref{eq:tips}.
In edge units the areas in Figure~\ref{fig:both} are bounded by
$Cw_*^2$ for $\Pi$ and $Cw_0\varepsilon$ for $\mathcal Q(\mathcal T)$.
Lemma~\ref{lem:improve} gives $\hat A_i\le C/\rho$ and
$\hat\beta_i\le C\rho^{1/3}$ in these units. Restoring the factors
$L_i^2,\beta(x_i)/L_i$ and $\beta(x_i)$ up to constants gives
the bounds in Lemma~\ref{lem:assembly}, hence~\eqref{eq:table}.

\medskip
The centered increments
are bounded by $CL_i\beta(x_i)$ and $CL_i\beta(x_i)^2$ in original
units, with gradient bounds $C\beta(x_i)$ and $C\beta(x_i)^2$.
Undoing~\eqref{eq:gauge} adds $2\nabla F(x_i)(\hat F-F)$ to the
vector increment. As $\beta(x_i)\asymp\beta(x)$ on the corresponding
piece, this gives~\eqref{eq:change} and vanishing at $\pa\Omega$.

\medskip
Fix the reference shapes, then $d_0$, $\zeta$, $\delta$ and $K$,
in this order. Lemma~\ref{lem:improve} now fixes the frequencies
and $C_\delta$. Choose $a_0$ small enough that $\delta+C_\delta a_0$
meets the requirements of Lemmas~\ref{lem:origami} and~\ref{lem:axes}.
Finally choose $\rho$ as in Lemma~\ref{lem:geometry}. These choices
are independent of the input and of the number of iterations.

\Needspace{14\baselineskip}
\subsection{Proof of Theorem~\texorpdfstring{\ref{threed}}{1.2}}\label{secthreed}
As in~\cite[Lemma~5.1]{ContiMaggi2008}, we extend a smooth short map
$u:\R^2\to\R^3$ along its unnormalized normal,
\[
 n=\pa_1u\times\pa_2u,\qquad
 \Psi(x,z)=u(x)+z\,n(x),\qquad (x,z)\in\ov\Omega_h .
\]
We claim that
\begin{equation}\label{eq:kl}
 \dist(\nabla\Psi,SO(3))\le C\big(|s[u]|+h|\nabla^2u|\big),\qquad
 \E_h^{\rm 3d}(\Psi)\le C\E_h(u).
\end{equation}
Indeed, write $\nabla u=R\,g[u]^{1/2}$ with $R^\top R=\mathrm{Id}_2$ and compare $\nabla\Psi$ with the
rotation whose columns are $Re_1,Re_2,Re_1\times Re_2$.
Since $u$ is short, $|\nabla u-R|\le|s[u]|$, $|n-Re_1\times Re_2|=1-(\det g[u])^{1/2}\le 2|s[u]|$
and $|\nabla n|\le2|\nabla^2u|$.

\para{The energy bounds.}
Take $u=u_{\ell,\sigma}$ as in~\eqref{eq:scaled}, with
$\ell=\eta r_0/16$ and $\sigma=\Lambda h/\ell\le1$, where $\Lambda\ge1$
will be fixed below. By~\eqref{eq:kl} and~\eqref{eq:energyboth},
\[
 \E_h^{\rm 3d}(\Psi)\le C(M)\,\frac{h^2}{\eta^2}
 \left(\Lambda^2+1+\log\frac{\ell}{\Lambda h}\right).
\]
Since $|n|\le1$ and $|u|\le\eta r_0/2$ on $\ov D$ by~\eqref{eq:space},
the image of $\Psi$ is contained in $B_{\eta r_0}$ for $h<\eta r_0/2$.

\para{The pointwise bound.}
We use the waves~\eqref{initial} in both cases. In~{\rm(i)} we choose
$b>0$ small and $k$ so that $P(1)=1-b^2$, hence $\alpha=1$.
This is possible since $P(1)$ varies continuously from $0$ to $1$ as
$k$ increases from $0$ to $1$. In~{\rm(ii)} we fix $k$ as in the proof
of Lemma~\ref{lem:data} and then take $b$ arbitrarily small subject to
the restrictions there. We choose $N$ large enough for~\eqref{eq:start}
to hold with the absolute constant required by the iteration.

Let $(F,V)$ be the resulting exact pair. By~\eqref{eq:tolerance}, if
$\sigma\|\nabla^2 F_0\|_{L^\infty(Q)}\le b$, then the essential oscillation
of $\nabla F$ on each disk of radius $\sigma$ is at most $Cb$.
Since $Y_3=F$, we obtain from~\eqref{variance} and the bound
$m_\sigma\le CM/\sigma$ in the proof of Lemma~\ref{lem:disk}
\[
 |s[u]|\le Cb^2,\qquad h|\nabla^2u|\le \frac{C(M)h}{\ell\sigma}
 =\frac{C(M)}{\Lambda},
\]
where the first constant is absolute. Choosing first $b$ small, then $N$
as above and finally $\Lambda$ large gives $\dist(\nabla\Psi,SO(3))\le\delta$
by~\eqref{eq:kl}. The parameters depend only on $\delta$ in~{\rm(i)}
and on $\eta,\delta$ in~{\rm(ii)}. Thus both conditions on $\sigma$
hold in the stated ranges of $h$ and the energy estimate gives the desired bounds.

\para{Embedding.}
In~{\rm(ii)} take $\Lambda$ so large that
$2h\|\nabla^2u\|_{L^\infty(\R^2)}\le(m/M)^2$.
By the proof of Lemma~\ref{lem:disk}{\rm(ii)} at $2h$, $u$ is a
physical disk of thickness $4h$.
Since $\delta<1$, $\nabla\Psi$ is invertible, and it remains to show that $\Psi$ is injective.
Let $\Psi(x,s)=\Psi(y,t)$ with $|s\,n(x)|\ge|t\,n(y)|$, and set $a=u(y)-u(x)$.
Taking squares in $a-s\,n(x)=-t\,n(y)$ gives
\[
 |a|^2\le 2s\,n(x)\cdot a\le 2h\,|\nu[u](x)\cdot a|\le\tfrac12|a|^2 ,
\]
where the last inequality is~\eqref{physical} with $2h$ in place of $h$.
Hence $a=0$, so that $x=y$ and $s=t$.
\hfill$\square$

\section*{Acknowledgements}
SC was partially supported by Deutsche Forschungsgemeinschaft (DFG) through project \mbox{CRC~1720 -- 539309657}.
FM was partially supported by the National Science Foundation under award \mbox{No.~DMS-2247544}.

\ifdefined\UseProjectBibliography
\printbibliography
\else

\fi
\end{document}